\documentclass{amsart}
\usepackage[all]{xy}
\usepackage{enumerate}
\usepackage{mathrsfs}
\usepackage{amssymb}
\usepackage{graphicx}
\numberwithin{equation}{subsection}
\usepackage{tikz-cd}

\newcommand{\nc}{\newcommand}
\nc\rnc{\renewcommand}

\theoremstyle{plain}
\newtheorem{theorem}{Theorem}[section]
\newtheorem{lemma}[theorem]{Lemma}
\newtheorem{corollary}[theorem]{Corollary}
\newtheorem{proposition}[theorem]{Proposition}
\newtheorem{conjecture}[theorem]{Conjecture}
\theoremstyle{definition}

\theoremstyle{remark}
\newtheorem{remark}[theorem]{Remark}

\newcommand\Aut{\operatorname{Aut}}
\newcommand\Out{\operatorname{Out}}
\newcommand\Inn{\operatorname{Inn}}
\newcommand\GL{\operatorname{GL}}
\newcommand\Hom{\operatorname{Hom}}
\newcommand\Tor{\operatorname{Tor}}
\newcommand\Ext{\operatorname{Ext}}
\newcommand\gr{\mathbf{gr}}
\newcommand\op{\operatorname{op}}
\renewcommand\a{\mathfrak{a}}
\renewcommand\k{\Bbbk}
\newcommand\kMod{\k\textbf{-}\mathrm{Mod}}

\newcommand\grMod{\gr\textbf{-}\mathrm{Mod}}
\newcommand\kgrMod{\k\gr\textbf{-}\mathrm{Mod}}
\newcommand\kgrop{\k\mathbf{gr}^{\operatorname{op}}}
\newcommand\kgropMod{\kgrop\textbf{-}\mathrm{Mod}}

\newcommand\Lie{\mathcal{L}ie}
\newcommand\catLie{\mathcal{C}at_{\mathcal{L}ie}}
\newcommand\catLieMod{\catLie\textbf{-}\mathrm{Mod}}
\newcommand\catAss{\mathcal{C}at_{\mathcal{A}ss^{\mathrm{u}}}}
\newcommand\Com{\mathcal{C}om^{\mathrm{u}}}
\newcommand\catCom{\mathcal{C}at_{\mathcal{C}om^{\mathrm{u}}}}
\newcommand\catLieopMod{(\catLie)^{\op}\textbf{-}\mathrm{Mod}}
\newcommand\catLieC{\mathcal{C}at_{\mathcal{L}ie^{\mathrm{C}}}}
\newcommand\catLieCMod{\catLieC\textbf{-}\mathrm{Mod}}

\newcommand\A{\mathbf{A}}
\newcommand\AMod{\A\textbf{-}\mathrm{Mod}}

\renewcommand\S{\mathbb{S}}
\newcommand\gpS{\mathfrak{S}}
\newcommand\sgn{\mathrm{sgn}}
\newcommand\alt{\mathrm{alt}}

\newcommand\id{\operatorname{id}}

\newcommand\Sym{\operatorname{Sym}}

\newcommand\SopMod{\S^{\op}\textbf{-}\mathrm{Mod}}

\newcommand\C{\mathcal{C}}
\newcommand\CMod{\C\textbf{-}\mathrm{Mod}}
\newcommand\CopMod{\C^{\op}\textbf{-}\mathrm{Mod}}

\newcommand\Ch{\mathbf{Ch}}
\newcommand\Ob{\operatorname{Ob}}
\newcommand\cok{\operatorname{cok}}

\newcommand\tr{\widetilde{\operatorname{tr}}}

\newcommand\Q{\mathbb{Q}}
\newcommand\Z{\mathbb{Z}}

\newcommand{\adj}[4]{
\begin{tikzcd}[ampersand replacement=\&]
#1\arrow[r, shift left=1ex, "#3"{name=top}] \& #2\arrow[l, shift left=.5ex, "#4"{name=bottom}]
\arrow[phantom, from=top, to=bottom, , "\scriptscriptstyle\boldsymbol{\top}" rotate=180]
\end{tikzcd}
}

\newcommand\centre[1]{\begin{array}{c} #1 \end{array}}

\title[Stable homology of $\Aut(F_n)$ with coefficients in Jacobi diagrams]{The stable homology of the automorphism groups of free groups with coefficients in the spaces of Jacobi diagrams} 
\date{December 23, 2026 (First version: December 7, 2026)}
\author{Mai Katada}
\address{Graduate School of Mathematical Sciences, University of Tokyo, Tokyo 153-8914, Japan}
\email{mkatada@ms.u-tokyo.ac.jp}

\begin{document}

\begin{abstract}
We give an explicit chain complex computing the stable homology of $\operatorname{Aut}(F_n)$ with coefficients in locally finite, polynomial contravariant functors on the category of finitely generated free groups. 
As an application, we study the coefficients $A_d(n)$, the space of Jacobi diagrams of degree $d$ on $n$ oriented arcs. 
For $d\le 1$, the $\operatorname{Aut}(F_n)$-action on $A_d(n)$ factors through $\operatorname{GL}(n,\mathbb{Z})$, while for $d\ge 2$ it does not for sufficiently large $n$.
We prove that for $d\ge 1$, the stable homology vanishes in homological degrees $\le 2$ and $\ge 2d+1$, and determine it for $d\le 4$. We also give a lower bound for the dimension of the stable homology, which in particular proves the non-vanishing of the third stable homology for $d\ge 2$.
\end{abstract}

\maketitle

\section{Introduction}

Let $\Aut(F_n)$ be the automorphism group of the free group $F_n$ of rank $n$.
The homology of $\Aut(F_n)$ has attracted considerable attention.
Hatcher and Vogtmann \cite{Hatcher--VogtmannCerf, Hatcher--Vogtmann} established homological stability for $\Aut(F_n)$,
and Galatius \cite{Galatius} proved that the stable rational homology of $\Aut(F_n)$ is trivial.

By work of Randal-Williams and Wahl \cite{Randal-Williams--Wahl}, homological stability for $\Aut(F_n)$ holds for arbitrary coefficient systems of finite degree.
Coefficient systems of finite degree generalize polynomial functors on the category $\gr$ of finitely generated free groups: any polynomial functor on $\gr$, whether covariant or contravariant, defines a coefficient system of the same degree as the polynomial degree.
The stable homology of $\Aut(F_n)$ with coefficients induced by polynomial functors can be computed by using functor homology: in the case of reduced polynomial covariant functors, the stable homology is trivial \cite{Djament--Vespa}, and in the case of reduced polynomial contravariant functors, the stable homology is determined by Tor-groups over the category $\grMod$ of $\gr$-modules \cite{Djament}.

The canonical group homomorphism from $\Aut(F_n)$ to the general linear group $\GL(n,\Z)$ induces $\Aut(F_n)$-modules from $\GL(n,\Z)$-representations.
In particular, we have $\Aut(F_n)$-modules induced from algebraic $\GL(n,\Z)$-representations, which are sub-quotient representations of tensor products of some copies of the standard representation and its dual representation.
Through the work of a number of authors, the stable homology of $\Aut(F_n)$ with such coefficients has been completely determined \cite{Satoh2006, Satoh2007, Satoh2013, Vespa, Djament--Vespa, Kawazumi--Vespa, Randal-Williams, Lindell}.

To the best of our knowledge, the coefficient induced from the ring of Fricke characters, which was studied by Satoh \cite{SatohJohnson}, provides the only known example for which the stable (co)homology of $\Aut(F_n)$ is non-trivial and the action of $\Aut(F_n)$ does not factor through $\GL(n,\Z)$.

The aim of this paper is to study the homology of $\Aut(F_n)$ with coefficients in the $\k$-vector space $A_d(n)$ of Jacobi diagrams of degree $d$ on $n$ oriented arcs, where $\k$ is a field of characteristic $0$.
The spaces $A_d(n)$ form a contravariant functor $A_d$ on $\gr$, which is defined by using the composition of morphisms of the category $\A$ of Jacobi diagrams in handlebodies, which was introduced by Habiro and Massuyeau \cite{Habiro--Massuyeau}. 
Since the functor $A_d$ is polynomial \cite{Katada1}, the homology of $\Aut(F_n)$ with coefficients in $A_d(n)$ stabilizes.
For $d=0$, $A_0\cong \k$ is constant, and
for $d=1$, $A_1(n)\cong \Sym^2(H^1(F_n,\k))$ is the dual of a polynomial $\GL(n,\Z)$-representation.
However, for $d\ge 2$, the $\Aut(F_n)$-action on $A_d(n)$ does not factor through $\GL(n,\Z)$ for sufficiently large $n$.
Since the $\Aut(F_n)$-module $A_d(n)$ has a composition series with finitely many composition factors, which are duals of irreducible polynomial $\GL(n,\Z)$-representations,
it follows that the stable homology of $\Aut(F_n)$ with coefficients in $A_d(n)$ has finite dimension in each homological degree.

This paper presents two main results:
the vanishing of the stable homology of $\Aut(F_n)$ with coefficients in $A_d(n)$ in high or low homological degrees, and the determination of the stable homology for $d\le 4$.

\begin{theorem}[Cf. Propositions~\ref{H0AutAd}, \ref{HhighAutAd}, \ref{H1AutAd} and~\ref{H2AutAd}]\label{introthm1}
    Let $d\ge 1$.
    For $0\le i\le 2$ or $i\ge 2d+1$, we have 
    \begin{gather*}
         \varinjlim_{n} H_i(\Aut(F_n),A_d(n))=0.
    \end{gather*}
\end{theorem}

\begin{theorem}[Cf. Theorems~\ref{TheoremHAutA2}, \ref{TheoremHAutA3} and~\ref{TheoremHAutA4}]\label{introthm2}
    We have
    \begin{gather*}
    \begin{split}
        \varinjlim_{n} H_i(\Aut(F_n),A_2(n))
        &\cong \begin{cases}
            \k & (i=3)\\
            0 &  (\text{otherwise}),
        \end{cases}\\
        \varinjlim_{n} H_i(\Aut(F_n),A_3(n))
        &\cong \begin{cases}
            \k & (i=3,5)\\
            0 &  (\text{otherwise}),
        \end{cases}\\
        \varinjlim_{n}H_{i}(\Aut(F_n),A_4(n))
        &\cong \begin{cases}
            \k & (i=3,5,7)\\
            0 & (\text{otherwise}).
        \end{cases}
    \end{split}
    \end{gather*}
\end{theorem}

In order to compute the stable homology, we combine the result of Djament \cite{Djament} with the result of Powell \cite{Powellanalytic}.
Over $\k$, the stable homology of $\Aut(F_n)$ with coefficients in polynomial functors from the opposite category $\gr^{\op}$ of $\gr$ to the category $\kMod$ of $\k$-vector spaces is isomorphic to the direct sum of Tor-groups over $\grMod$. (See Theorem~\ref{theoremDjament}.)
Via the equivalence of categories constructed by Powell \cite{Powellanalytic} (see Theorem~\ref{theoremPowell}), Tor-groups over $\grMod$ are replaced with Tor-groups over the category $\catLieMod$ of modules of the $\k$-linear PROP $\catLie$ associated to the Lie operad. 
Then the stable homology is governed by Tor-groups over $\catLieMod$. (See Proposition~\ref{PropStablehomologyofAutFn}.)

For the computation of the Tor-groups over $\catLieMod$, we construct an explicit projective resolution $C^t_{\bullet}$ of the $(\catLie)^{\op}$-module $S_{1^t}[t]^{\vee}$ for $t\ge 1$, where $S_{1^t}[t]^{\vee}$ is the dual of the $\catLie$-module $S_{1^t}[t]$, which is the sign representation of the symmetric group $\gpS_t$ concentrated on $t$.
For $t=1$, $C^1_{\bullet}$ is the Koszul complex of the Koszul  operad $\Lie$.

The chain complex to compute the stable homology of $\Aut(F_n)$ with coefficients in $A_d(n)$ is given in \eqref{ctAdr}.
By using the results of previous works of the author \cite{Katada1, Katada2}, we determine the stable homology for small $d$.

Furthermore, we obtain a lower bound for the dimension of the stable homology of $\Aut(F_n)$ with coefficients in $A_d(n)$.
Let $V=\bigoplus_{i\ge 1}\bigoplus_{d\ge 0}V_{i,d}$ be the bigraded vector space of the $\gpS_i$-anti-invariant parts of the spaces of connected open Jacobi diagrams of degree $d$ with $i$ labeled univalent vertices.
Here, $\bigoplus_{d\ge 0}V_{3,d}$ can be identified with the Vogel algebra $\Lambda$ studied in \cite{Vogel}.
Let $\Sym^{>0}(V)=\bigoplus_{i\ge 1}\bigoplus_{d\ge 0} \Sym^{>0}(V)_{i,d}$ be the (non-unital) graded-symmetric algebra freely generated by $V$,
where $i$ serves as the degree of $\Sym^{>0}(V)$ and the degree $d$ of the diagrams serves as the weight. (See Section \ref{subsectiont=1}.)
Then we have a canonical linear isomorphism from $\Sym^{>0}(V)$ to a Tor-group, which is a direct summand of $\varinjlim_{n}H_{*}(\Aut(F_n),A(n))=\bigoplus_{i\ge 0}\bigoplus_{d\ge 0}\varinjlim_{n}H_{i}(\Aut(F_n),A_d(n))$.
(See Proposition~\ref{LambdaTort=1}.)

\begin{theorem}[Cf. Corollary~\ref{non-trivialityofH*AutAd}]\label{introthm3}
    We have an injective morphism of bigraded vector spaces
    $$\Sym^{>0}(V)\hookrightarrow \varinjlim_{n}H_{*}(\Aut(F_n),A(n)).$$
    In particular, for $d\ge 2$, we have $$\varinjlim_{n}H_3(\Aut(F_n),A_d(n))\neq 0.$$
\end{theorem}

Note here that the morphism in Theorem~\ref{introthm3} is not surjective; for example, we have $\Sym^{>0}(V)_{5,3}=0$ but $\varinjlim_{n} H_5(\Aut(F_n),A_3(n))\cong \k$.

The rest of this paper is organized as follows.
In Section \ref{sectionPreliminaries}, we recall the results of Djament and Powell and obtain the description of the stable twisted homology of $\Aut(F_n)$ in terms of Tor-groups over $\catLieMod$.
In Section \ref{sectionprojectiveresolution}, we construct a projective resolution $C^t_{\bullet}$ in an explicit way.
Then in Section \ref{sectionHAutAd}, we study the stable homology of $\Aut(F_n)$ with coefficients in $A_d(n)$ and deduce the main results.
In Appendix \ref{appendixn=2}, we study the case of $n=2$, outside the stable range.

\subsection*{Acknowledgments}
The author would like to thank Kazuo Habiro for valuable suggestions, and Minkyu Kim and Christine Vespa for their interest in this project and helpful comments.
The author is supported by JSPS KAKENHI Grant Number 24K16916.

\section{Preliminaries}\label{sectionPreliminaries}

In what follows, we work over a field $\k$ of characteristic $0$.
Let $\kMod$ denote the category of $\k$-vector spaces and $\k$-linear maps.
Here, we recall the results of Djament \cite{Djament} and Powell \cite{Powellanalytic} to construct chain complexes to compute the stable twisted homology of $\Aut(F_n)$.

\subsection{Djament's description of the stable twisted homology of $\Aut(F_n)$}

For $n\ge 0$, let $F_n$ be the free group of rank $n$.
Let $\gr$ be the category of finitely generated free groups, and $\gr^{\op}$ the opposite category of $\gr$.
In what follows, the objects of $\gr$ and $\gr^{\op}$ will be identified with non-negative integers.
Let $\a:\gr\to \kMod$ be the abelianization functor tensored with $\k$. 

Here we briefly recall the definition of the polynomial functors on $\gr^{\op}$.
See \cite[Section 3.2]{Hartl--Pirashvili--Vespa} for details.
Let $G:\gr^{\op}\to \kMod$ be a functor.
For $n\ge 1$, the $n$-th cross-effect of $G$ is a functor $\tr_n G:(\gr^{\op})^{\times n}\to \kMod$ defined for $m_1,\cdots, m_n\in \Ob(\gr^{\op})$ by
\begin{gather*}
\begin{split}
    &\tr_n G(m_1,\cdots,m_n)\\
    &\quad =\ker \left(G(m_1+\cdots + m_n)\xrightarrow{(G(i^n_{\hat{1}}),\cdots, G(i^n_{\hat{n}}))^{t}} \bigoplus_{k=1}^{n} G(m_1+\cdots +\widehat{m_k}+\cdots + m_n)\right), 
\end{split}
\end{gather*}
where $i^n_{\hat{k}}$ is the composition 
$$i^n_{\hat{k}}: m_1+\cdots+\widehat{m_k}+\cdots+m_n\cong m_1+\cdots+0+\cdots+m_n\to m_1+\cdots+m_n$$
of morphisms in $\gr$.
A functor $G:\gr^{\op}\to \kMod$ is said to be \emph{polynomial} of degree $d$ if $\tr_{d+1} G=0$ and $\tr_{d} G\neq 0$.

Djament \cite{Djament} gave the following description of the stable homology of $\Aut(F_n)$ with coefficients given by polynomial functors on $\gr^{\op}$.

\begin{theorem}[{Djament \cite[Th\'{e}or\`{e}me 3]{Djament}}]\label{theoremDjament}
    Let $G:\gr^{\op}\to\kMod$ be a polynomial functor.
    Then there exists a natural isomorphism 
    \begin{gather*}
        \varinjlim_{n} H_i(\Aut(F_n),G(n))\cong \bigoplus_{\substack{r,t\ge 0\\r+t=i}}\Tor_r^{\gr}(G,\Lambda^t\a).
    \end{gather*}
\end{theorem}

\subsection{Powell's equivalence of categories}

Let $\k\gr^{\op}$ denote the $\k$-linearization of the category $\gr^{\op}$.
Let $\kgropMod$ be the category of $\k\gr^{\op}$-modules, which are $\k$-linear functors from $\k\gr^{\op}$ to $\kMod$.
By a $\gr^{\op}$-module, we mean a functor from $\gr^{\op}$ to $\kMod$.
We identify $\gr^{\op}$-modules with $\kgrop$-modules via $\k$-linearization.
Let $\kgropMod^{\omega}$ be the full subcategory of $\kgropMod$ whose objects correspond to \emph{analytic functors} on $\gr^{\op}$, where a functor is analytic if it is the colimit of its \emph{polynomial subfunctors}.
(See \cite{Powellanalytic} for details.)

Let $\catLie$ denote the $\k$-linear PROP associated to the Lie operad $\Lie$.
Let $\catLieMod$ be the category of $\catLie$-modules, which are $\k$-linear functors from $\catLie$ to $\kMod$.

\begin{theorem}[Powell {\cite[Theorem 9.19]{Powellanalytic}}]\label{theoremPowell}
We have an equivalence of categories
\begin{gather*}
    \catLieMod \simeq \kgropMod^{\omega},
\end{gather*}
which is induced by the hom-tensor adjunction
\begin{gather*}
 {}_{\Delta}\catAss\otimes_{\catLie} - : \adj{\catLieMod}{\kgropMod}{}{} : \Hom_{\kgropMod}({}_{\Delta}\catAss,-).
\end{gather*}
\end{theorem}

Here, ${}_{\Delta}\catAss$ is a $(\kgrop, \catLie)$-bimodule constructed by Powell in \cite[Section 9]{Powellanalytic}.
Readers are also referred to another description of this bimodule given in \cite[Proposition 1.1]{katadaAmod}.

We write $\alpha:= {}_{\Delta}\catAss\otimes_{\catLie} -$ and  $\beta:=\Hom_{\kgropMod}({}_{\Delta}\catAss,-)$ in what follows.

\begin{remark}
    Let $S_{1^t}$ be the sign representation of the symmetric group $\gpS_t$. 
    Let $S_{1^t}[t]$ denote the $\catLie$-module concentrated on $t$.
    Then we have 
    \begin{gather*}
        \alpha(S_{1^t}[t])\cong \Lambda^{t}(\a^{\#}),
    \end{gather*}
    where $\a^{\#}:\gr^{\op}\to \kMod$ is the dual of the abelianization functor $\a$.
    In other words, we have $\beta(\Lambda^{t}(\a^{\#}))\cong S_{1^t}[t]$.
\end{remark}

\begin{remark}\label{rempolybeta} 
    Let $G:\gr^{\op}\to \kMod$ be a polynomial functor of degree $d$.
    Then the functor $\beta(G):\catLie\to \kMod$ satisfies $\beta(G)(d)\neq 0$ and $\beta(G)(n)=0$ for $n\ge d+1$.
    (See the introduction of \cite{Powellanalytic}.)
\end{remark}

Let $\C$ be either $\gr^{\op}$ or $\catLie$.
We say that a functor $G:\C\to \kMod$ is \emph{locally finite} if $G(n)$ is finite-dimensional for each $n\ge 0$, and $G$ is \emph{finite} if moreover, $G(n)\neq 0$ for only finitely many $n$.

\begin{lemma}\label{lemfinbeta}
    Let $G:\gr^{\op}\to \kMod$ be a functor.
    If $G$ is locally finite, then $\beta(G)$ is locally finite.
    If moreover, $G$ is polynomial, then $\beta(G)$ is finite.
\end{lemma}
\begin{proof}
    Since for each $n$, the $\k\gr^{\op}$-module ${}_{\Delta}\catAss(n,-)$ is finitely generated and $G$ is locally finite, $\beta(G)(n)=\Hom_{\kgropMod}({}_{\Delta}\catAss(n,-),G)$ is finite-dimensional.
    The second statement follows from Remark~\ref{rempolybeta}.
\end{proof}

\subsection{Stable twisted homology of $\Aut(F_n)$ and Tor-groups in $\catLieMod$}

By combining the results of Djament and Powell recalled in the above subsections, we obtain the following description of the stable twisted homology of $\Aut(F_n)$ in terms of the Tor-groups over $\catLieMod$.
Let $(-)^{\vee}:\catLieMod\to \catLieopMod$ denote the duality functor.

\begin{proposition}\label{PropStablehomologyofAutFn}
Let $G:\gr^{\op}\to \kMod$ be a locally finite, polynomial functor.
Then we have a natural isomorphism
\begin{gather*}
        \varinjlim_{n} H_i(\Aut(F_n),G(n))\cong \bigoplus_{\substack{r,t\ge 0\\r+t=i}}\Tor_r^{\catLie}(S_{1^t}[t]^{\vee},\beta(G)).
\end{gather*}    
\end{proposition}

We need the following lemmas to prove Proposition~\ref{PropStablehomologyofAutFn}. 

The hom-tensor adjunction induces the following lemma; see \cite[Lemme 3.1]{Djament} for example.

\begin{lemma}[Cf. Djament {\cite[Lemme 3.1]{Djament}}]\label{lemmaTorExt}
    Let $\C$ be a small category and $\C^{\op}$ the opposite category of $\C$.
    Let $\CMod$ (resp. $\CopMod$) be the category of functors from $\C$ (resp. $\C^{\op}$) to $\kMod$.
    Let $(-)^{\vee}:\CopMod\to \CMod$ denote the duality functor.
    Then for $G\in \CopMod$ and $F\in \CMod$ and for each $r\ge 0$, there is a natural $\k$-linear isomorphism
    \begin{gather*}
        (\Tor^\C_r(G,F))^{\#}\cong \Ext_{\CMod}^r(F,G^{\vee}).
    \end{gather*}
\end{lemma} 

\begin{remark}\label{remTorExt}
    The statement of Lemma~\ref{lemmaTorExt} also holds for $\k$-linear categories. More precisely, we can replace a small category $\C$ with a small $\k$-linear category provided that $\CMod$ (resp. $\CopMod$) denotes the category of $\k$-linear functors from $\C$ (resp. $\C^{\op}$) to $\kMod$. 
\end{remark}

\begin{lemma}\label{homF-acyclic}
    Let $t,k\ge 0$.
    Let 
    $F^t:=\Hom_{\kgropMod}(-, \Lambda^t (\a^{\#})): \kgropMod\to \kMod$
    be a contravariant functor.
    Then the $\kgrop$-module $\alpha(\catLie(k,-))\cong {}_{\Delta}\catAss(k,-)$ is $F^t$-acyclic.
    That is, for $r>0$, we have 
    \begin{gather*}
        \Ext^r_{\kgropMod}(\alpha(\catLie(k,-)), \Lambda^t (\a^{\#}))=0.
    \end{gather*}
\end{lemma}

\begin{proof}
    It follows from Lemma~\ref{lemmaTorExt} that we have
    \begin{gather*}
    \begin{split}
         \Ext^r_{\kgropMod}(\alpha(\catLie(k,-)), \Lambda^t (\a^{\#}))
         &\cong \Tor^{\gr^{\op}}_r(\Lambda^t \a,\alpha(\catLie(k,-)))^{\#} \\
         &\cong \Tor^{\gr}_r(\alpha(\catLie(k,-)),\Lambda^t \a)^{\#} \\
         &\cong  \Ext^r_{\kgrMod}(\Lambda^t \a, \alpha(\catLie(k,-))^{\vee}).
    \end{split}
    \end{gather*}
    Since $\Lambda^t \a$ and $\alpha(\catLie(k,-))^{\vee}$ are polynomial functors of degree $t$ and $k$, respectively,
    by \cite[Théorème 1]{Djament--Pirashvili--Vespa}, we have
    \begin{gather*}
    \Ext_{\kgrMod}^r(\Lambda^t \a,\alpha(\catLie(k,-))^{\vee})\cong \Ext_{\mathcal{F}_N(\gr;\k)}^r(\Lambda^t \a,\alpha(\catLie(k,-))^{\vee}),    
    \end{gather*}
    where $\mathcal{F}_N(\gr;\k)\subset \kgrMod$ is the subcategory of polynomial functors of degree $\le N:=\max(t,k)$.
    Since $\catLie(k,-)$ is projective, by Theorem~\ref{theoremPowell}, $\alpha(\catLie(k,-))$ is projective in $\kgropMod^{\omega}$, and so is in the full subcategory of polynomial functors of degree $\le N$.
    Therefore, $\alpha(\catLie(k,-))^{\vee}$ is injective in $\mathcal{F}_N(\gr;\k)$, and thus we have for $r>0$,
    \begin{gather*}
        \Ext_{\mathcal{F}_N(\gr;\k)}^r(\Lambda^t \a,\alpha(\catLie(k,-))^{\vee})=0,
    \end{gather*}
    which completes the proof.
\end{proof}

\begin{lemma}\label{extgropandextgropomega}
    Let $G:\gr^{\op}\to \kMod$ be a polynomial functor.
    Then we have 
    \begin{gather*}
        \Ext_{\kgropMod}^r(G,\Lambda^t (\a^{\#}))\cong \Ext_{\kgropMod^{\omega}}^r(G, \Lambda^t (\a^{\#})).  
    \end{gather*}
\end{lemma}

\begin{proof}
We claim that the functor $\alpha={}_{\Delta}\catAss\otimes_{\catLie} -$ is exact.
Indeed, by \cite[Remark 9.21]{Powellanalytic}, for a $\catLie$-module $M$, we have \begin{gather*}
    \alpha(M)={}_{\Delta}\catAss\otimes_{\catLie}M\cong \bigoplus_{k\ge 0} \catCom(k,-)\otimes_{\k[\gpS_k]} M(k),
\end{gather*}
where $\catCom$ denotes the $\k$-linear PROP associated to the operad $\Com$.
Therefore, since $\k[\gpS_k]$ is semisimple, $\alpha$ is exact.

Let $P_{\bullet}$ be a projective resolution of $\beta(G)$ in $\catLieMod$.
Since $\alpha$ is exact, $\alpha(P_{\bullet})$ is a resolution of $\alpha\beta(G)$ in $\kgropMod^{\omega}$.
Hence, by Theorem~\ref{theoremPowell}, $\alpha(P_{\bullet})$ is a projective resolution of $G$ in $\kgropMod^{\omega}$.
Note that $\alpha(P_{\bullet})$ is a (not always projective) resolution of $G$ in $\kgropMod$.
Since $P_j$ is projective, $P_j$ is a direct summand of a direct sum of the $\catLie$-modules $\catLie(k,-)$'s.
Therefore, $\alpha(P_j)$ is a direct summand of a direct sum of $\alpha(\catLie(k,-))$'s, and thus by Lemma~\ref{homF-acyclic}, the resolution $\alpha(P_{\bullet})$ is $F^t$-acyclic.
Therefore, by a dimension-shifting argument, we have
\begin{gather*}
    \Ext_{\kgropMod}^r (G,\Lambda^t (\a^{\#}))\cong H^r(\Hom_{\kgropMod}(\alpha(P_{\bullet}),\Lambda^t (\a^{\#}))).
\end{gather*}
Since $\kgropMod^{\omega}$ is a full subcategory of $\kgropMod$, and since $\alpha(P_{\bullet})$ is a projective resolution of $G$ in $\kgropMod^{\omega}$, we obtain
\begin{gather*}
\begin{split}
    H^r(\Hom_{\kgropMod}(\alpha(P_{\bullet}),\Lambda^t (\a^{\#})))&\cong H^r(\Hom_{\kgropMod^{\omega}}(\alpha(P_{\bullet}),\Lambda^t (\a^{\#})))\\
    &\cong\Ext_{\kgropMod^{\omega}}^r (G,\Lambda^t (\a^{\#})),
\end{split}
\end{gather*}
which completes the proof.
\end{proof}

\begin{remark}
    The proofs of Lemmas \ref{homF-acyclic} and \ref{extgropandextgropomega} can also be applied to locally finite, polynomial functors instead of $\Lambda^t (\a^{\#})$.
\end{remark}

\begin{proof}[Proof of Proposition~\ref{PropStablehomologyofAutFn}]

By Theorem~\ref{theoremDjament}, it suffices to prove that for each $r,t\ge 0$ with $r+t=i$, we have
\begin{gather}\label{TorgrTorCatLie}
    \Tor^{\gr}_r (G,\Lambda^t \a)\cong \Tor^{\catLie}_r (S_{1^t}[t]^{\vee},\beta(G)).
\end{gather}

We have 
\begin{gather*}
    \begin{split}
         \Tor^{\gr}_r (G,\Lambda^t \a)^{\#}
         &\cong \Tor^{\gr^{\op}}_r (\Lambda^t \a,G)^{\#}\\
         &\cong \Ext_{\kgropMod}^r(G, \Lambda^t (\a^{\#})) \quad (\text{by Lemma~\ref{lemmaTorExt}})\\
         &\cong \Ext_{\kgropMod^{\omega}}^r(G, \Lambda^t (\a^{\#})) \quad (\text{by Lemma~\ref{extgropandextgropomega}})\\
         &\cong \Ext_{\catLieMod}^r(\beta(G), S_{1^t}[t]) \quad (\text{by Theorem~\ref{theoremPowell}})\\
         &\cong \Tor_r^{\catLie}(S_{1^t}[t]^{\vee},\beta(G))^{\#}  \quad (\text{by Lemma~\ref{lemmaTorExt}}).
    \end{split}
\end{gather*}

Since $G$ is locally finite and polynomial, by Lemma~\ref{lemfinbeta}, $\beta(G)$ is finite.
  Therefore, for the projective resolution $C^t_{\bullet}$ of $S_{1^t}[t]^{\vee}$ in the category of $(\catLie)^{\op}$-modules that we construct in Section \ref{sectionprojectiveresolution} below, each $C^t_{r}\otimes_{\catLie}\beta(G)$ is finite-dimensional, and thus $\Tor_r^{\catLie}(S_{1^t}[t]^{\vee},\beta(G))$ is finite-dimensional.
  Therefore, we obtain \eqref{TorgrTorCatLie},
  which completes the proof.
\end{proof}

\section{A projective resolution $C^t_{\bullet}$}\label{sectionprojectiveresolution}

Here we describe a projective resolution $C^t_{\bullet}$ of the $(\catLie)^{\op}$-module $S_{1^t}[t]^{\vee}$ for $t\ge 0$.
Let $\catLieopMod$ be the category of $(\catLie)^{\op}$-modules.

\subsection{Notations}

For $r\ge 1$, set $\alt_r:=\frac{1}{r!}\sum_{\sigma\in \gpS_r}\sgn(\sigma)\sigma\in \k[\gpS_r]$.
We use the following graphical notation
\begin{gather*}
    \alt_r=\centre{
\begingroup%
  \makeatletter%
  \providecommand\color[2][]{%
    \errmessage{(Inkscape) Color is used for the text in Inkscape, but the package 'color.sty' is not loaded}%
    \renewcommand\color[2][]{}%
  }%
  \providecommand\transparent[1]{%
    \errmessage{(Inkscape) Transparency is used (non-zero) for the text in Inkscape, but the package 'transparent.sty' is not loaded}%
    \renewcommand\transparent[1]{}%
  }%
  \providecommand\rotatebox[2]{#2}%
  \newcommand*\fsize{\dimexpr\f@size pt\relax}%
  \newcommand*\lineheight[1]{\fontsize{\fsize}{#1\fsize}\selectfont}%
  \ifx\svgwidth\undefined%
    \setlength{\unitlength}{28.34645669bp}%
    \ifx\svgscale\undefined%
      \relax%
    \else%
      \setlength{\unitlength}{\unitlength * \real{\svgscale}}%
    \fi%
  \else%
    \setlength{\unitlength}{\svgwidth}%
  \fi%
  \global\let\svgwidth\undefined%
  \global\let\svgscale\undefined%
  \makeatother%
  \begin{picture}(1,0.9)%
    \lineheight{1}%
    \setlength\tabcolsep{0pt}%
    \put(0,0){\includegraphics[width=\unitlength,page=1]{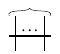}}%
    \put(0.45152425,0.80565513){\makebox(0,0)[lt]{\lineheight{1.25}\smash{\begin{tabular}[t]{l}$r$\end{tabular}}}}%
  \end{picture}%
\endgroup%
}.
\end{gather*}

For $r,p\ge 1$, let $\gpS_r\wr \gpS_p:=\gpS_r^p\rtimes \gpS_p$ denote the wreath product, which is considered to be a subgroup of $\gpS_{rp}$.
Let $(\sigma_1,\cdots, \sigma_p;\rho)$ be an element of $\gpS_r\wr \gpS_p$ with $\sigma_1,\cdots,\sigma_p\in \gpS_r$, $\rho\in \gpS_p$.
Set 
$$S(r;p):=\frac{1}{p!}\sum_{\rho\in \gpS_p} \sgn(\rho)^r(\id_r,\cdots,\id_r;\rho)\in \k[\gpS_r\wr \gpS_p],$$
which is depicted by
\begin{gather*}
    S(r;p)=\centre{
\begingroup%
  \makeatletter%
  \providecommand\color[2][]{%
    \errmessage{(Inkscape) Color is used for the text in Inkscape, but the package 'color.sty' is not loaded}%
    \renewcommand\color[2][]{}%
  }%
  \providecommand\transparent[1]{%
    \errmessage{(Inkscape) Transparency is used (non-zero) for the text in Inkscape, but the package 'transparent.sty' is not loaded}%
    \renewcommand\transparent[1]{}%
  }%
  \providecommand\rotatebox[2]{#2}%
  \newcommand*\fsize{\dimexpr\f@size pt\relax}%
  \newcommand*\lineheight[1]{\fontsize{\fsize}{#1\fsize}\selectfont}%
  \ifx\svgwidth\undefined%
    \setlength{\unitlength}{56.69291339bp}%
    \ifx\svgscale\undefined%
      \relax%
    \else%
      \setlength{\unitlength}{\unitlength * \real{\svgscale}}%
    \fi%
  \else%
    \setlength{\unitlength}{\svgwidth}%
  \fi%
  \global\let\svgwidth\undefined%
  \global\let\svgscale\undefined%
  \makeatother%
  \begin{picture}(1,0.625)%
    \lineheight{1}%
    \setlength\tabcolsep{0pt}%
    \put(0,0){\includegraphics[width=\unitlength,page=1]{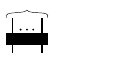}}%
    \put(0.20269711,0.56280008){\makebox(0,0)[lt]{\lineheight{1.25}\smash{\begin{tabular}[t]{l}$r$\end{tabular}}}}%
    \put(0,0){\includegraphics[width=\unitlength,page=2]{Srp.pdf}}%
    \put(0.70269712,0.56280008){\makebox(0,0)[lt]{\lineheight{1.25}\smash{\begin{tabular}[t]{l}$r$\end{tabular}}}}%
    \put(0,0){\includegraphics[width=\unitlength,page=3]{Srp.pdf}}%
    \put(0.44222582,0.01262082){\makebox(0,0)[lt]{\lineheight{1.25}\smash{\begin{tabular}[t]{l}$p$\end{tabular}}}}%
    \put(0,0){\includegraphics[width=\unitlength,page=4]{Srp.pdf}}%
  \end{picture}%
\endgroup%
}.
\end{gather*}
We use the following graphical notation
\begin{gather*}
    \centre{
\begingroup%
  \makeatletter%
  \providecommand\color[2][]{%
    \errmessage{(Inkscape) Color is used for the text in Inkscape, but the package 'color.sty' is not loaded}%
    \renewcommand\color[2][]{}%
  }%
  \providecommand\transparent[1]{%
    \errmessage{(Inkscape) Transparency is used (non-zero) for the text in Inkscape, but the package 'transparent.sty' is not loaded}%
    \renewcommand\transparent[1]{}%
  }%
  \providecommand\rotatebox[2]{#2}%
  \newcommand*\fsize{\dimexpr\f@size pt\relax}%
  \newcommand*\lineheight[1]{\fontsize{\fsize}{#1\fsize}\selectfont}%
  \ifx\svgwidth\undefined%
    \setlength{\unitlength}{127.55905512bp}%
    \ifx\svgscale\undefined%
      \relax%
    \else%
      \setlength{\unitlength}{\unitlength * \real{\svgscale}}%
    \fi%
  \else%
    \setlength{\unitlength}{\svgwidth}%
  \fi%
  \global\let\svgwidth\undefined%
  \global\let\svgscale\undefined%
  \makeatother%
  \begin{picture}(1,0.27777778)%
    \lineheight{1}%
    \setlength\tabcolsep{0pt}%
    \put(0,0){\includegraphics[width=\unitlength,page=1]{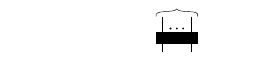}}%
    \put(0.65409644,0.25436361){\makebox(0,0)[lt]{\lineheight{1.25}\smash{\begin{tabular}[t]{l}$r$\end{tabular}}}}%
    \put(0,0){\includegraphics[width=\unitlength,page=2]{SrSp.pdf}}%
    \put(0.87631876,0.25436361){\makebox(0,0)[lt]{\lineheight{1.25}\smash{\begin{tabular}[t]{l}$r$\end{tabular}}}}%
    \put(0,0){\includegraphics[width=\unitlength,page=3]{SrSp.pdf}}%
    \put(0.76055365,0.00983951){\makebox(0,0)[lt]{\lineheight{1.25}\smash{\begin{tabular}[t]{l}$p$\end{tabular}}}}%
    \put(0,0){\includegraphics[width=\unitlength,page=4]{SrSp.pdf}}%
    \put(0.48859312,0.13391231){\makebox(0,0)[lt]{\lineheight{1.25}\smash{\begin{tabular}[t]{l}$=$\end{tabular}}}}%
    \put(0,0){\includegraphics[width=\unitlength,page=5]{SrSp.pdf}}%
    \put(0.12842213,0.25292157){\makebox(0,0)[lt]{\lineheight{1.25}\smash{\begin{tabular}[t]{l}$r$\end{tabular}}}}%
    \put(0,0){\includegraphics[width=\unitlength,page=6]{SrSp.pdf}}%
    \put(0.3506444,0.25292157){\makebox(0,0)[lt]{\lineheight{1.25}\smash{\begin{tabular}[t]{l}$r$\end{tabular}}}}%
    \put(0,0){\includegraphics[width=\unitlength,page=7]{SrSp.pdf}}%
    \put(0.23487934,0.00839747){\makebox(0,0)[lt]{\lineheight{1.25}\smash{\begin{tabular}[t]{l}$p$\end{tabular}}}}%
    \put(0,0){\includegraphics[width=\unitlength,page=8]{SrSp.pdf}}%
  \end{picture}%
\endgroup%
} \in \k[\gpS_{rp}].
\end{gather*}

The generator of $\catLie(2,1)\cong \k$ is depicted by $\centre{
\begingroup%
  \makeatletter%
  \providecommand\color[2][]{%
    \errmessage{(Inkscape) Color is used for the text in Inkscape, but the package 'color.sty' is not loaded}%
    \renewcommand\color[2][]{}%
  }%
  \providecommand\transparent[1]{%
    \errmessage{(Inkscape) Transparency is used (non-zero) for the text in Inkscape, but the package 'transparent.sty' is not loaded}%
    \renewcommand\transparent[1]{}%
  }%
  \providecommand\rotatebox[2]{#2}%
  \newcommand*\fsize{\dimexpr\f@size pt\relax}%
  \newcommand*\lineheight[1]{\fontsize{\fsize}{#1\fsize}\selectfont}%
  \ifx\svgwidth\undefined%
    \setlength{\unitlength}{17.00787402bp}%
    \ifx\svgscale\undefined%
      \relax%
    \else%
      \setlength{\unitlength}{\unitlength * \real{\svgscale}}%
    \fi%
  \else%
    \setlength{\unitlength}{\svgwidth}%
  \fi%
  \global\let\svgwidth\undefined%
  \global\let\svgscale\undefined%
  \makeatother%
  \begin{picture}(1,2)%
    \lineheight{1}%
    \setlength\tabcolsep{0pt}%
    \put(0,0){\includegraphics[width=\unitlength,page=1]{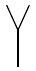}}%
  \end{picture}%
\endgroup%
}.$ Then the following identities can be checked easily.

\begin{lemma}\label{lemmaidentities}
    We have the following identities.
    \begin{enumerate}
        \item  For $r\ge s\ge 1$, $0\le u\le r-s$, we have
        \begin{gather*}
                  \alt_r\circ (\id_{u}\otimes \alt_s\otimes \id_{r-s-u})=\alt_r=(\id_{u}\otimes \alt_s\otimes \id_{r-s-u})\circ \alt_r.
        \end{gather*}
        \item We have 
        \begin{gather*}
                  \centre{
\begingroup%
  \makeatletter%
  \providecommand\color[2][]{%
    \errmessage{(Inkscape) Color is used for the text in Inkscape, but the package 'color.sty' is not loaded}%
    \renewcommand\color[2][]{}%
  }%
  \providecommand\transparent[1]{%
    \errmessage{(Inkscape) Transparency is used (non-zero) for the text in Inkscape, but the package 'transparent.sty' is not loaded}%
    \renewcommand\transparent[1]{}%
  }%
  \providecommand\rotatebox[2]{#2}%
  \newcommand*\fsize{\dimexpr\f@size pt\relax}%
  \newcommand*\lineheight[1]{\fontsize{\fsize}{#1\fsize}\selectfont}%
  \ifx\svgwidth\undefined%
    \setlength{\unitlength}{25.51181102bp}%
    \ifx\svgscale\undefined%
      \relax%
    \else%
      \setlength{\unitlength}{\unitlength * \real{\svgscale}}%
    \fi%
  \else%
    \setlength{\unitlength}{\svgwidth}%
  \fi%
  \global\let\svgwidth\undefined%
  \global\let\svgscale\undefined%
  \makeatother%
  \begin{picture}(1,1.33333333)%
    \lineheight{1}%
    \setlength\tabcolsep{0pt}%
    \put(0,0){\includegraphics[width=\unitlength,page=1]{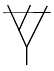}}%
  \end{picture}%
\endgroup%
}=0\quad (\text{Jacobi identity}).
        \end{gather*} 
        \item For $r\ge 3$, we have 
        \begin{gather*}
            \centre{
\begingroup%
  \makeatletter%
  \providecommand\color[2][]{%
    \errmessage{(Inkscape) Color is used for the text in Inkscape, but the package 'color.sty' is not loaded}%
    \renewcommand\color[2][]{}%
  }%
  \providecommand\transparent[1]{%
    \errmessage{(Inkscape) Transparency is used (non-zero) for the text in Inkscape, but the package 'transparent.sty' is not loaded}%
    \renewcommand\transparent[1]{}%
  }%
  \providecommand\rotatebox[2]{#2}%
  \newcommand*\fsize{\dimexpr\f@size pt\relax}%
  \newcommand*\lineheight[1]{\fontsize{\fsize}{#1\fsize}\selectfont}%
  \ifx\svgwidth\undefined%
    \setlength{\unitlength}{56.69291339bp}%
    \ifx\svgscale\undefined%
      \relax%
    \else%
      \setlength{\unitlength}{\unitlength * \real{\svgscale}}%
    \fi%
  \else%
    \setlength{\unitlength}{\svgwidth}%
  \fi%
  \global\let\svgwidth\undefined%
  \global\let\svgscale\undefined%
  \makeatother%
  \begin{picture}(1,1)%
    \lineheight{1}%
    \setlength\tabcolsep{0pt}%
    \put(0,0){\includegraphics[width=\unitlength,page=1]{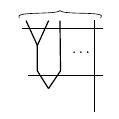}}%
    \put(0.48185004,0.93986762){\makebox(0,0)[lt]{\lineheight{1.25}\smash{\begin{tabular}[t]{l}$r$\\\end{tabular}}}}%
    \put(0,0){\includegraphics[width=\unitlength,page=2]{Jacobir.pdf}}%
  \end{picture}%
\endgroup%
}=0.
        \end{gather*}
    \end{enumerate}
\end{lemma}

\subsection{The Day convolution}

Let $\S$ be the $\k$-linear category with objects non-negative integers and hom-spaces $\S(m,n)=\k[\gpS_n]$ if $m=n$ and otherwise $\S(m,n)=0$.
Let $\S^{\op}$ be the opposite category of $\S$.
For $\S^{\op}$-modules $A$ and $B$, the Day convolution $A\boxtimes_{\S^{\op}}B$ is the $\S^{\op}$-module defined by the coend
\begin{gather*}
    (A\boxtimes_{\S^{\op}}B)(n)=\int^{p,q\in \S^{\op}}\S^{\op}(p+q,n)\otimes A(p)\otimes B(q).
\end{gather*}

Let $A$ and $B$ be $(\catLie)^{\op}$-modules.
The Day convolution $A\boxtimes B$ of $A$ and $B$ is the $(\catLie)^{\op}$-module defined by the coend
\begin{gather*}
    (A\boxtimes B)(n)=\int^{p,q\in (\catLie)^{\op}}(\catLie)^{\op}(p+q,n)\otimes A(p)\otimes B(q).
\end{gather*}
Let 
\begin{gather*}
   U: \catLieopMod\to \SopMod
\end{gather*}
be the forgetful functor induced by the inclusion $\S\hookrightarrow \catLie$.
Then we have
\begin{gather}\label{UcatLieSop}
    U(A\boxtimes B)\cong U(A)\boxtimes_{\S^{\op}} U(B).
\end{gather}
The Day convolution induces a monoidal structure on $\catLieopMod$, where the monoidal unit $I$ is the $(\catLie)^{\op}$-module $\catLie(-,0)$, that is, we have $I(0)\cong\k$, $I(n)=0$ for $n\neq 0$.

\begin{lemma}\label{lembiexactness}
    The tensor product 
    $$-\boxtimes -:\catLieopMod\times \catLieopMod\to \catLieopMod$$
    is exact in each variable.
\end{lemma}
\begin{proof}
    Since for $(\catLie)^{\op}$-modules $B_1,B_2,B_3$, a sequence $0\to B_1\to B_2\to B_3\to 0$ is exact if and only if $0\to U(B_1)\to U(B_2)\to U(B_3)\to 0$ is exact, by \eqref{UcatLieSop}, the statement follows from the exactness of the Day convolution for $\S^{\op}$-modules.
\end{proof}

\subsection{Chain complexes in $\catLieopMod$}

Let $\Ch(\catLieopMod)$ be the category of chain complexes and chain maps in $\catLieopMod$.
We endow $\Ch(\catLieopMod)$ with the monoidal structure that is induced by the Day convolution of $(\catLie)^{\op}$-modules.
More precisely, for $A_{\bullet}, B_{\bullet}\in \Ob(\Ch(\catLieopMod))$, the tensor product 
$A_{\bullet}\boxtimes B_{\bullet}$ is the chain complex in $\catLieopMod$ whose chain group is 
\begin{gather*}
   (A_{\bullet}\boxtimes B_{\bullet})_r=\bigoplus_{s+t=r}(A_{s}\boxtimes B_{t})
\end{gather*}
and whose differential is 
$$d=d_A\boxtimes\id_{B}\pm \id_A\boxtimes d_B,$$
where we use the Koszul sign convention.
The monoidal unit is the chain complex $I_{\bullet}$ in $\catLieopMod$ such that $I_0=I$, $I_r=0$ for $r\neq 0$.

Thanks to Lemma~\ref{lembiexactness}, we have the K\"unneth theorem.

\begin{lemma}[K\"unneth theorem]\label{theoremkunnet}
For chain complexes $A_{\bullet}$ and $B_{\bullet}$ in $\catLieopMod$, for each $r\ge 0$, we have a canonical isomorphism of $(\catLie)^{\op}$-modules
\begin{gather*}
    \bigoplus_{s+t=r}H_{s}(A_{\bullet})\boxtimes H_{t}(B_{\bullet})\xrightarrow{\cong} H_{r}(A_{\bullet}\boxtimes B_{\bullet}).
\end{gather*}
\end{lemma}

\begin{proof}
    We have a short exact sequence in $\Ch(\catLieopMod)$
    \begin{gather*}
        0\to Z(A_{\bullet})\to A_{\bullet}\to B(A_{\bullet})[-1]\to 0,
    \end{gather*}
    where $Z(A_{\bullet})$ denotes the chain complex of cycles and $B(A_{\bullet})[-1]$ the chain complex of boundaries with degree shifted by $-1$.
    It follows from Lemma~\ref{lembiexactness} that the functor $-\boxtimes B_{\bullet}$ is exact, and thus we obtain a short exact sequence in $\Ch(\catLieopMod)$
    \begin{gather}
        0\to Z(A_{\bullet})\boxtimes B_{\bullet}\to A_{\bullet}\boxtimes B_{\bullet}\to B(A_{\bullet})[-1]\boxtimes B_{\bullet}\to 0,
    \end{gather}
    which induces a homology long exact sequence
    \begin{gather}\label{longexactseq}
    \begin{split}
        \cdots&\to H_*(Z(A_{\bullet})\boxtimes B_{\bullet})\to H_*(A_{\bullet}\boxtimes B_{\bullet})\to H_*(B(A_{\bullet})[-1]\boxtimes B_{\bullet})\\
        &\xrightarrow{\partial} H_{*-1}(Z(A_{\bullet})\boxtimes B_{\bullet})\to \cdots.
    \end{split}
    \end{gather}
    Here, we have 
    \begin{gather*}
        H_*(Z(A_{\bullet})\boxtimes B_{\bullet})\cong Z(A_{\bullet})\boxtimes H_*(B_{\bullet})
    \end{gather*}
    since the differential of the complex $Z(A_{\bullet})$ vanishes and  $Z(A_{\bullet})\boxtimes-$ is exact.
    We also have 
    \begin{gather*}
        H_*(B(A_{\bullet})[-1]\boxtimes B_{\bullet})\cong B(A_{\bullet})_{\bullet-1}\boxtimes H_*(B_{\bullet}).
    \end{gather*}
    Then the boundary map $\partial$ is induced by the inclusion map $B(A_{\bullet})\hookrightarrow Z(A_{\bullet})$, and thus we have $\ker \partial=0$.
    Since $-\boxtimes H_*(B_{\bullet})$ is exact, we have $\cok \partial\cong H_*(A_{\bullet})\boxtimes H_*(B_{\bullet})$.
    Therefore, by \eqref{longexactseq}, we obtain the desired isomorphism.
\end{proof}

\subsection{The case of $t=0$}
For $t=0$, the $(\catLie)^{\op}$-module $S_{1^0}[0]^{\vee}$ is isomorphic to the monoidal unit $I=\catLie(-,0)$ of $\catLieopMod$, which is a projective $(\catLie)^{\op}$-module.
Therefore, we have
\begin{gather}\label{Tor0_r}
\Tor_r^{\catLie}(S_{1^0}[0]^{\vee},\beta(G))\cong 
\begin{cases}
    \beta(G)(0) & (r=0)\\
    0 & (\text{otherwise}).
\end{cases}
\end{gather}
By combining this result with Proposition~\ref{PropStablehomologyofAutFn}, we obtain the following.

\begin{proposition}
    For a locally finite, polynomial functor $G:\gr^{\op}\to \kMod$, we have 
    \begin{gather*}
        \varinjlim_{n} H_0(\Aut(F_n),G(n))\cong \beta(G)(0).
    \end{gather*}
\end{proposition}

\subsection{The case of $t=1$: the Koszul complex of $\Lie$}\label{secKoszul}

For $t=1$, the projective resolution $C_{\bullet}$ of $S_{1}[1]^{\vee}$ is given by the Koszul complex of the Koszul operad $\Lie$.
We refer the reader to \cite[Chapters 7, 8 and 13]{Loday--Vallette} for Koszul complexes and Koszul operads.
More precisely, the chain group $C_r$ with $r\ge 0$ is
\begin{gather*}
    C_{r}=S_{1^{r+1}}\otimes_{\k[\gpS_{r+1}]}\catLie(-,r+1),
\end{gather*}
which is identified with the $(\catLie)^{\op}$-submodule of $\catLie(-,r+1)$ generated by $\alt_{r+1}\in \k[\gpS_{r+1}]\cong \catLie(r+1,r+1)$,
and the differential $d_{r}:C_{r}\to C_{r-1}$ is given by the composition with the morphism of $\catLie(r+1,r)$ that is depicted by
\begin{gather*}
    \centre{
\begingroup%
  \makeatletter%
  \providecommand\color[2][]{%
    \errmessage{(Inkscape) Color is used for the text in Inkscape, but the package 'color.sty' is not loaded}%
    \renewcommand\color[2][]{}%
  }%
  \providecommand\transparent[1]{%
    \errmessage{(Inkscape) Transparency is used (non-zero) for the text in Inkscape, but the package 'transparent.sty' is not loaded}%
    \renewcommand\transparent[1]{}%
  }%
  \providecommand\rotatebox[2]{#2}%
  \newcommand*\fsize{\dimexpr\f@size pt\relax}%
  \newcommand*\lineheight[1]{\fontsize{\fsize}{#1\fsize}\selectfont}%
  \ifx\svgwidth\undefined%
    \setlength{\unitlength}{56.69291339bp}%
    \ifx\svgscale\undefined%
      \relax%
    \else%
      \setlength{\unitlength}{\unitlength * \real{\svgscale}}%
    \fi%
  \else%
    \setlength{\unitlength}{\svgwidth}%
  \fi%
  \global\let\svgwidth\undefined%
  \global\let\svgscale\undefined%
  \makeatother%
  \begin{picture}(1,0.75)%
    \lineheight{1}%
    \setlength\tabcolsep{0pt}%
    \put(0,0){\includegraphics[width=\unitlength,page=1]{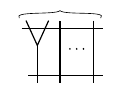}}%
    \put(0.35141891,0.68986762){\makebox(0,0)[lt]{\lineheight{1.25}\smash{\begin{tabular}[t]{l}$r+1$\\\end{tabular}}}}%
  \end{picture}%
\endgroup%
}.
\end{gather*}
The last few terms of the complex $C_{\bullet}$ are
\begin{gather*}
    \cdots \to S_{1^3}\otimes_{\k[\gpS_3]}\catLie(-,3)\xrightarrow{\scalebox{0.5}{$\centre{
\begingroup%
  \makeatletter%
  \providecommand\color[2][]{%
    \errmessage{(Inkscape) Color is used for the text in Inkscape, but the package 'color.sty' is not loaded}%
    \renewcommand\color[2][]{}%
  }%
  \providecommand\transparent[1]{%
    \errmessage{(Inkscape) Transparency is used (non-zero) for the text in Inkscape, but the package 'transparent.sty' is not loaded}%
    \renewcommand\transparent[1]{}%
  }%
  \providecommand\rotatebox[2]{#2}%
  \newcommand*\fsize{\dimexpr\f@size pt\relax}%
  \newcommand*\lineheight[1]{\fontsize{\fsize}{#1\fsize}\selectfont}%
  \ifx\svgwidth\undefined%
    \setlength{\unitlength}{25.51181102bp}%
    \ifx\svgscale\undefined%
      \relax%
    \else%
      \setlength{\unitlength}{\unitlength * \real{\svgscale}}%
    \fi%
  \else%
    \setlength{\unitlength}{\svgwidth}%
  \fi%
  \global\let\svgwidth\undefined%
  \global\let\svgscale\undefined%
  \makeatother%
  \begin{picture}(1,1.33333333)%
    \lineheight{1}%
    \setlength\tabcolsep{0pt}%
    \put(0,0){\includegraphics[width=\unitlength,page=1]{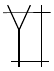}}%
  \end{picture}%
\endgroup%
}$}} S_{1^2}\otimes_{\k[\gpS_2]}\catLie(-,2)\xrightarrow{\scalebox{0.5}{$\centre{}$}}\catLie(-,1)\to 0.
\end{gather*}
The identity $d_{r-1}\circ d_{r}=0$ can be checked by Lemma~\ref{lemmaidentities} (3).

\begin{lemma}\label{lemmaKoszulcomplex}
    The Koszul complex $C_{\bullet}$ is a projective resolution of $S_{1}[1]^{\vee}$ in $\catLieopMod$.
\end{lemma}

\begin{proof}
    Since the operad $\Lie$ is Koszul, the augmented complex $C_{\bullet}\to S_{1}[1]^{\vee}$ is exact.
    By the Yoneda lemma, for each $r\ge 0$, $\catLie(-,r+1)=(\catLie)^{\op}(r+1,-)$ is a projective $(\catLie)^{\op}$-module.
    Since 
    $S_{1^{r+1}}\otimes_{\k[\gpS_{r+1}]}-$ preserves projectives, the chain group $C_{r}=S_{1^{r+1}}\otimes_{\k[\gpS_{r+1}]}\catLie(-,r+1)$ is projective.
\end{proof}

\subsection{A projective resolution of $S_{1^t}[t]^{\vee}$}\label{subsectionprojrest}

Here we describe a projective resolution of $S_{1^t}[t]^{\vee}$ in $\catLieopMod$ for $t\ge 1$ induced by the Koszul complex $C_{\bullet}$.

Let us fix some notation from representation theory of symmetric groups. We refer the reader to \cite{Fulton--Harris} for further details.
Let $\lambda$ be a partition of $t$. We write $\lambda\vdash t$.
Let $S_{\lambda}$ denote the \emph{Specht module} corresponding to $\lambda$, which is an irreducible representation of $\gpS_{t}$.
For example, $S_{1^t}$ is the sign representation, and $S_t$ is the $1$-dimensional trivial representation.
For $\lambda\vdash t,\mu\vdash s$, we have the \emph{exterior tensor product} $S_{\lambda}\boxtimes S_{\mu}$, which is regarded as a representation of $\gpS_{t+s}$.
The Littlewood--Richardson rule enables us to calculate an irreducible decomposition of the exterior tensor product.
More precisely, we have an irreducible decomposition
\begin{gather*}
    S_{\lambda}\boxtimes S_{\mu}\cong \bigoplus_{\nu\vdash t+s}S_{\nu}^{\oplus LR^{\nu}_{\lambda,\mu}},
\end{gather*}
where $LR^{\nu}_{\lambda,\mu}$ is the Littlewood--Richardson coefficient.
We also have the \emph{plethysm} $S_{\lambda}\circ S_{\mu}$, which is a representation of $\gpS_{ts}$.
In general, it is difficult to compute an irreducible decomposition of the plethysm.

For $t\ge 1$, let $C^t_{\bullet}:=\Lambda^t (C_{\bullet})$ be the $t$-th graded-exterior tensor power of the projective resolution $C_{\bullet}$ that we observed in Section \ref{secKoszul}.
That is, we have
\begin{gather*}
   C^t_{r}=\Lambda^t (C_{\bullet})_r\cong\bigoplus_{\mathbf{m}\in \mathrm{M}^t_r}S_{\mathbf{m}}\otimes_{\k[\gpS_{r+t}]}\catLie(-,r+t),
\end{gather*}
where
$$\mathrm{M}^t_r=\{\mathbf{m}=\{m_j\}_{j\ge 1}\mid \sum_{j\ge 1}m_j=t, \quad \sum_{j\ge 1}j m_j=r+t \},$$
and for $\mathbf{m}=\{m_j\}_{j\ge 1}\in \mathrm{M}^t_r$, $S_{\mathbf{m}}$ is the representation of $\gpS_{r+t}$ defined by
\begin{gather*}
    S_{\mathbf{m}}=\left(\mathop{\text{\Large$\boxtimes$}}_{j\ge 1}(S_{1^{m_{2j-1}}}\circ S_{1^{2j-1}})\right)\boxtimes \left(\mathop{\text{\Large$\boxtimes$}}_{j\ge 1}(S_{m_{2j}}\circ S_{1^{2j}})\right).
\end{gather*}
The last few terms of the complex $C^t_{\bullet}$ are
\begin{gather*}
\begin{split}
     \cdots &\to ((S_{1^3}\boxtimes S_{1^{t-1}})\oplus((S_{2}\circ S_{1^2})\boxtimes S_{1^{t-2}})) \otimes_{\k[\gpS_{t+2}]}\catLie(-,t+2)\\
     &\xrightarrow{d^t_2} (S_{1^2}\boxtimes S_{1^{t-1}})\otimes_{\k[\gpS_{t+1}]}\catLie(-,t+1)\xrightarrow{d^t_1} S_{1^t}\otimes_{\k[\gpS_{t}]}\catLie(-,t)\to 0,
\end{split}
\end{gather*}
where 
\begin{gather*}
      d^t_1=\scalebox{0.8}{$\centre{
\begingroup%
  \makeatletter%
  \providecommand\color[2][]{%
    \errmessage{(Inkscape) Color is used for the text in Inkscape, but the package 'color.sty' is not loaded}%
    \renewcommand\color[2][]{}%
  }%
  \providecommand\transparent[1]{%
    \errmessage{(Inkscape) Transparency is used (non-zero) for the text in Inkscape, but the package 'transparent.sty' is not loaded}%
    \renewcommand\transparent[1]{}%
  }%
  \providecommand\rotatebox[2]{#2}%
  \newcommand*\fsize{\dimexpr\f@size pt\relax}%
  \newcommand*\lineheight[1]{\fontsize{\fsize}{#1\fsize}\selectfont}%
  \ifx\svgwidth\undefined%
    \setlength{\unitlength}{56.69291339bp}%
    \ifx\svgscale\undefined%
      \relax%
    \else%
      \setlength{\unitlength}{\unitlength * \real{\svgscale}}%
    \fi%
  \else%
    \setlength{\unitlength}{\svgwidth}%
  \fi%
  \global\let\svgwidth\undefined%
  \global\let\svgscale\undefined%
  \makeatother%
  \begin{picture}(1,0.75)%
    \lineheight{1}%
    \setlength\tabcolsep{0pt}%
    \put(0,0){\includegraphics[width=\unitlength,page=1]{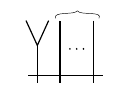}}%
    \put(0.49979278,0.68225637){\makebox(0,0)[lt]{\lineheight{1.25}\smash{\begin{tabular}[t]{l}$t-1$\\\end{tabular}}}}%
  \end{picture}%
\endgroup%
}$}
\end{gather*}
and the restrictions of $d^t_2$ to $(S_{1^3}\boxtimes S_{1^{t-1}})\otimes_{\k[\gpS_{t+2}]}\catLie(-,t+2)$ and $((S_{2}\circ S_{1^2})\boxtimes S_{1^{t-2}})\otimes_{\k[\gpS_{t+2}]}\catLie(-,t+2)$ are 
\begin{gather*}
\scalebox{0.8}{$\centre{
\begingroup%
  \makeatletter%
  \providecommand\color[2][]{%
    \errmessage{(Inkscape) Color is used for the text in Inkscape, but the package 'color.sty' is not loaded}%
    \renewcommand\color[2][]{}%
  }%
  \providecommand\transparent[1]{%
    \errmessage{(Inkscape) Transparency is used (non-zero) for the text in Inkscape, but the package 'transparent.sty' is not loaded}%
    \renewcommand\transparent[1]{}%
  }%
  \providecommand\rotatebox[2]{#2}%
  \newcommand*\fsize{\dimexpr\f@size pt\relax}%
  \newcommand*\lineheight[1]{\fontsize{\fsize}{#1\fsize}\selectfont}%
  \ifx\svgwidth\undefined%
    \setlength{\unitlength}{56.69291339bp}%
    \ifx\svgscale\undefined%
      \relax%
    \else%
      \setlength{\unitlength}{\unitlength * \real{\svgscale}}%
    \fi%
  \else%
    \setlength{\unitlength}{\svgwidth}%
  \fi%
  \global\let\svgwidth\undefined%
  \global\let\svgscale\undefined%
  \makeatother%
  \begin{picture}(1,0.75)%
    \lineheight{1}%
    \setlength\tabcolsep{0pt}%
    \put(0,0){\includegraphics[width=\unitlength,page=1]{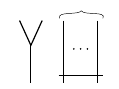}}%
    \put(0.49659053,0.68183347){\makebox(0,0)[lt]{\lineheight{1.25}\smash{\begin{tabular}[t]{l}$t-1$\\\end{tabular}}}}%
    \put(0,0){\includegraphics[width=\unitlength,page=2]{d_t_2.pdf}}%
  \end{picture}%
\endgroup%
}$},\quad 2\scalebox{0.8}{$\centre{
\begingroup%
  \makeatletter%
  \providecommand\color[2][]{%
    \errmessage{(Inkscape) Color is used for the text in Inkscape, but the package 'color.sty' is not loaded}%
    \renewcommand\color[2][]{}%
  }%
  \providecommand\transparent[1]{%
    \errmessage{(Inkscape) Transparency is used (non-zero) for the text in Inkscape, but the package 'transparent.sty' is not loaded}%
    \renewcommand\transparent[1]{}%
  }%
  \providecommand\rotatebox[2]{#2}%
  \newcommand*\fsize{\dimexpr\f@size pt\relax}%
  \newcommand*\lineheight[1]{\fontsize{\fsize}{#1\fsize}\selectfont}%
  \ifx\svgwidth\undefined%
    \setlength{\unitlength}{56.69291339bp}%
    \ifx\svgscale\undefined%
      \relax%
    \else%
      \setlength{\unitlength}{\unitlength * \real{\svgscale}}%
    \fi%
  \else%
    \setlength{\unitlength}{\svgwidth}%
  \fi%
  \global\let\svgwidth\undefined%
  \global\let\svgscale\undefined%
  \makeatother%
  \begin{picture}(1,0.75)%
    \lineheight{1}%
    \setlength\tabcolsep{0pt}%
    \put(0,0){\includegraphics[width=\unitlength,page=1]{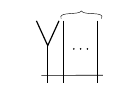}}%
    \put(0.49659053,0.68183347){\makebox(0,0)[lt]{\lineheight{1.25}\smash{\begin{tabular}[t]{l}$t-2$\\\end{tabular}}}}%
    \put(0,0){\includegraphics[width=\unitlength,page=2]{d_t_22.pdf}}%
  \end{picture}%
\endgroup%
}$},
\end{gather*}
respectively.

\begin{proposition}
    For $t\ge 1$, the chain complex $C^t_{\bullet}$ is a projective resolution of $S_{1^t}[t]^{\vee}$ in $\catLieopMod$.
\end{proposition}
\begin{proof}
    In a way similar to Lemma~\ref{lemmaKoszulcomplex}, each summand $S_{\mathbf{m}}\otimes_{\k[\gpS_{r+t}]}\catLie(-,r+t)$ is projective.
    Therefore, the direct sum $C^t_r$ is also projective.

    By Lemma~\ref{lemmaKoszulcomplex}, we have $H_*(C_{\bullet})\cong S_{1}[1]^{\vee}$, where $S_{1}[1]^{\vee}$ is regarded as a chain complex concentrated in degree $0$.
    Therefore, it follows from Lemma~\ref{theoremkunnet} that
    \begin{gather*}
        H_*(C^t_{\bullet})=H_*(\Lambda^t (C_{\bullet}))\cong \Lambda^t (H_*(C_{\bullet}))\cong \Lambda^t (S_{1}[1]^{\vee})\cong S_{1^t}[t]^{\vee}.
    \end{gather*}
    This implies that the chain complex $C^t_{\bullet}$ is a resolution of $S_{1^t}[t]^{\vee}$, which completes the proof.
\end{proof}

\subsection{A chain complex to compute $\Tor_r^{\catLie}(S_{1^t}[t]^{\vee},\beta(G))$}

Let $G: \gr^{\op}\to \kMod$ be a locally finite, polynomial functor.
The projective resolution $C^t_{\bullet}$ of $S_{1^t}[t]^{\vee}$ that we constructed in Section \ref{subsectionprojrest} induces a chain complex $C^t(G)_{\bullet}$  in $\kMod$ whose homology computes $\Tor_r^{\catLie}(S_{1^t}[t]^{\vee},\beta(G))$.
The chain group $C^t(G)_{r}$ is 
\begin{gather}\label{Thechaingroup}
  C^t(G)_{r}= C^t_r\otimes_{\catLie} \beta(G)
  \cong \bigoplus_{\mathbf{m}\in \mathrm{M}^t_r}S_{\mathbf{m}}\otimes_{\k[\gpS_{r+t}]}\beta(G)(r+t).
\end{gather}

By using this chain complex, we can easily compute the stable homology with coefficients in $G=(\a^{\#})^{\otimes q}$ with $q\ge 0$, which recovers the result of \cite{Djament, Vespa} and \cite{Randal-Williams}.

For $q\ge 0$, let $P(q)$ be the set of set partitions of $\{1,\dots,q\}$, and $\k[P(q)]$ be the permutation module on $P(q)$.
For example, we have
\[P(3)=\{\{\{1\},\{2\},\{3\}\}, \{\{1,2\},\{3\}\}, \{\{1,3\},\{2\}\}, \{\{2,3\},\{1\}\},\{\{1,2,3\}\}\},\]
and the permutation module $\k[P(3)]$ is isomorphic to $S_{3}^{\oplus 3}\oplus S_{21}$.

\begin{proposition}
    Let $H^*=H^1(F_n,\k)\cong \a^{\#}(n)$.
    Let $q\ge 0$.
    We have
    \[
     \varinjlim_{n} H_i(\Aut(F_n),(H^*)^{\otimes q})\cong \begin{cases}
         \k[P(q)]\otimes_{\k} S_{1^q} & (i=q)\\
         0 & (i\neq q).
     \end{cases}
    \]
\end{proposition}

\begin{proof}
Since we have $\beta((\a^{\#})^{\otimes q})\cong \k[\gpS_q][q]$, it follows from \eqref{Tor0_r} that we have
\[
\Tor_r^{\catLie}(S_{1^0}[0]^{\vee},\k[\gpS_ q][q])\cong 
\begin{cases}
    \k & (q=r=0)\\
    0 &  (\text{otherwise}),
\end{cases}
\]
and it follows from \eqref{Thechaingroup} that we have for $t\ge 1$,
\[
C^t((\a^{\#})^{\otimes q})_r\cong \bigoplus_{\mathbf{m}\in \mathrm{M}^t_r}S_{\mathbf{m}}\otimes_{\k[\gpS_{r+t}]}\k[\gpS_q][q](r+t)\cong
\begin{cases}
    \bigoplus_{\mathbf{m}\in \mathrm{M}^t_r}S_{\mathbf{m}} & (r+t=q)\\
    0 & (\text{otherwise}),
\end{cases}
\]
which implies that we have for $t\ge 1$,
\[
\Tor_r^{\catLie}(S_{1^t}[t]^{\vee},\k[\gpS_ q][q])\cong 
\begin{cases}
     \bigoplus_{\mathbf{m}\in \mathrm{M}^t_r}S_{\mathbf{m}} & (r+t=q)\\
    0 &  (\text{otherwise}).
\end{cases}
\]

Therefore, by Proposition~\ref{PropStablehomologyofAutFn}, 
we have for $q=0$,
\[
\varinjlim_{n} H_i(\Aut(F_n),(H^*)^{\otimes 0})\cong 
\begin{cases}
    \k & (i=0)\\
    0 & (i\neq 0),
\end{cases}
\]
and for $q\ge 1$,
    \begin{gather*}
        \varinjlim_{n} H_i(\Aut(F_n),(H^*)^{\otimes q})
        \cong 
        \begin{cases}
            \bigoplus_{\substack{r\ge 0,t\ge 1\\r+t=i}}
        \bigoplus_{\mathbf{m}\in \mathrm{M}^t_r}S_{\mathbf{m}} & (i=q)\\
        0 & (i\neq q).
        \end{cases}
\end{gather*}  
Since $\mathbf{m}\in \mathrm{M}^t_r$ corresponds to a partition of $q$ with $m_j$ $j$'s, it can be seen that we have as $\gpS_q$-modules, $S_{\mathbf{m}}\cong \k[P_\mathbf{m}(q)]\otimes_{\k} S_{1^q}$, where
$\k[P_\mathbf{m}(q)]$ denotes the permutation module on the set of set partitions of $\{1,\dots, q\}$ with $m_j$ blocks of size $j$. This completes the proof.
\end{proof}

\section{The stable homology of $\Aut(F_n)$ with coefficients in $A_d(n)$}\label{sectionHAutAd}

Here we study the stable homology of $\Aut(F_n)$ with coefficients in the spaces $A_d(n)$ of Jacobi diagrams.
We refer the reader to \cite{Katada1,Katada2,katadaAmod} for further details on the structures of the spaces $A_d(n)$ of Jacobi diagrams.

\subsection{The functor $A_d$}

Let $\A$ be the category of Jacobi diagrams in handlebodies introduced by Habiro and Massuyeau \cite{Habiro--Massuyeau}.
Then the category $\A$ is graded by the degree of Jacobi diagrams, and the degree $0$ part $\A_0$ identifies with the category $\kgrop$.
Let $\AMod$ be the category of $\A$-modules, which are $\k$-linear functors from $\A$ to $\kMod$.
The inclusion functor $\kgrop\hookrightarrow \A$ induces a forgetful functor $U:\AMod\to \kgropMod$.

For $d\ge 0$, let 
$$A_d:\gr^{\op}\to \kMod$$
be the functor corresponding to the $\kgrop$-module $U(\A(0,-))_d$.
More precisely, for each $n\ge 0$, $A_d(n)$ is the $\k$-vector space spanned by Jacobi diagrams of degree $d$ on $n$ oriented arcs, and for each morphism $f:n\to m$ in $\gr^{\op}$, $A_d(f)$ is the $\k$-linear map defined by using the composition of morphisms in the category $\A$.
The functor $A_d$ is studied in \cite{Katada1, Katada2} by the author.
In particular, it is proved that $A_d$ is polynomial of degree $2d$.
Therefore, the homology of $\Aut(F_n)$ with coefficients in $A_d(n)$ stabilizes.

Let $\catLieC$ denote the $\k$-linear PROP for Casimir Lie algebras that is introduced by Hinich and Vaintrob in \cite{Hinich--Vaintrob}.
The category $\catLieC$ is graded by the number of Casimir elements, and the degree $0$ part identifies with the category $\catLie$.
Let $\catLieCMod$ be the category of $\catLieC$-modules, which are $\k$-linear functors from $\catLieC$ to $\kMod$.
The inclusion functor $\catLie\hookrightarrow\catLieC$ induces a forgetful functor $U^L:\catLieCMod\to \catLieMod$.
In \cite{katadaAmod}, the author generalized the functor $\beta$ to a functor $\tilde{\beta}:\AMod\to \catLieCMod$, which satisfies
\begin{gather*}
    \beta \circ U\cong U^L\circ \tilde{\beta}:\AMod\to \catLieMod.
\end{gather*}
Hence, we have
\begin{gather*}
    \beta(A_d)=\beta( U(\A(0,-)))_d\cong U^L(\tilde{\beta}(\A(0,-)))_d\cong U^L(\catLieC(0,-))_d,
\end{gather*}
where $\catLieC(0,n)_d$ is the degree $d$ part of the hom-space $\catLieC(0,n)$ of $\catLieC$.
The space $\catLieC(0,n)_d$ identifies with the $\k$-vector space $J_d(n)$ that is spanned by open Jacobi diagrams of degree $d$ with $n$ univalent vertices colored by $\{1,2,\cdots, n\}$, each of whose connected components has at least one univalent vertex, modulo the AS and IHX relations.
Note that we have $J_d(n)=0$ unless $0\le n\le 2d$, and $J_d(1)=0$ by the AS and IHX relations, and that the dimension of $J_d(n)$ is finite for each $n,d\ge 0$.

\subsection{The vanishing of the stable homology in high or low degrees}

  By Proposition~\ref{PropStablehomologyofAutFn}, we have
    \begin{gather}\label{HandTorforAd}
         \varinjlim_{n} H_i(\Aut(F_n),A_d(n))\cong \bigoplus_{\substack{r,t\ge 0\\r+t=i}}\Tor_r^{\catLie}(S_{1^t}[t]^{\vee},\beta(A_d)).
    \end{gather}
    Since we have $J_d(0)=0$ for $d\ge 1$, it follows from \eqref{Tor0_r} that
\begin{gather}\label{Tor0Ad}
    \Tor_*^{\catLie}(S_{1^0}[0]^{\vee},\beta(A_d))=0.
\end{gather}
Hence, we obtain the vanishing of the stable homology in degree $0$.
\begin{proposition}\label{H0AutAd}
    Let $d\ge 1$. We have
    \begin{gather*}
    \varinjlim_{n} H_0(\Aut(F_n),A_d(n))=0.
    \end{gather*}
\end{proposition}

 \begin{remark}
     For $d=0$, we have $\varinjlim_{n} H_0(\Aut(F_n),A_0(n))\cong \k$ since $A_0\cong \k$ is the constant functor.
 \end{remark}
 
 For $t\ge 1$, the chain group \eqref{Thechaingroup} for $\Tor_r^{\catLie}(S_{1^t}[t]^{\vee},\beta(A_d))$ is
\begin{gather}\label{ctAdr}
  C^t(A_d)_{r}
  \cong \bigoplus_{\mathbf{m}\in \mathrm{M}^t_r}S_{\mathbf{m}}\otimes_{\k[\gpS_{r+t}]}J_d(r+t).
\end{gather}
Since $\dim_{\k}J_d(n)<\infty$ for each $n,d\ge 0$, we have $\dim_{\k}C^t(A_d)_{r} <\infty$ for each $t\ge 1,\;d,r\ge 0$, and thus by \eqref{HandTorforAd}, we obtain
\begin{gather*}
   \dim_{\k} \varinjlim_{n} H_i(\Aut(F_n),A_d(n))<\infty
\end{gather*}
for each $i,d\ge 0$.

Since we have $J_d(n)=0$ unless $n\le 2d$, it follows that $C^t(A_d)_{r}=0$ unless $r+t\le 2d$.
Therefore, we obtain the vanishing of the stable homology in high degrees.

\begin{proposition}\label{HhighAutAd}
    For $i\ge 2d+1$, we have 
    \begin{gather*}
         \varinjlim_{n} H_i(\Aut(F_n),A_d(n))=0.
    \end{gather*}
\end{proposition}

This fact can also be seen by the computation of the stable cohomology of $\Aut(F_n)$ with coefficients in the tensor products of $H_1(F_n,\Q)$ by Djament \cite{Djament}, Vespa \cite{Vespa} and Randal-Williams \cite{Randal-Williams}.

 Since we have $J_d(1)=0$, we also obtain the vanishing of the stable first homology, which partially recovers the result of \cite[Proposition 5.4]{Habiro--Katada}.

\begin{proposition}\label{H1AutAd}
We have
\begin{gather*}
    \varinjlim_{n}H_1(\Aut(F_n),A_d(n))=0.
    \end{gather*}
\end{proposition}

In order to study the case of $i=2$, we recall the result of Vogel \cite{Vogel}. See also \cite[Lemma 12.26]{Lescop} for the proof of this result.

\begin{lemma}[{Vogel \cite[Corollary 4.2]{Vogel}}]\label{lemVogel}
    The action of $\gpS_2$ on $J_d(2)$ is trivial. That is, $J_d(2)$ is a direct sum of some copies of the trivial representation $S_2$ of $\gpS_2$.
\end{lemma}

\begin{proposition}\label{H2AutAd}
    We have 
    \begin{gather*}
    \varinjlim_{n}H_2(\Aut(F_n),A_d(n))=0.
    \end{gather*}
\end{proposition}

\begin{proof}
    It follows from Lemma~\ref{lemVogel} that we have
    \begin{gather*}
    C^1(A_d)_{1}\cong C^2(A_d)_0
  \cong S_{1^2}\otimes_{\k[\gpS_{2}]}J_d(2)=0.
    \end{gather*}
    Therefore, we have $\Tor_r^{\catLie}(S_{1^t}[t]^{\vee},\beta(A_d))=0$ for $r,t\ge 0$ with $r+t=2$, and the statement follows from \eqref{HandTorforAd}.
\end{proof}

It follows from Propositions~\ref{H0AutAd}, \ref{HhighAutAd}, \ref{H1AutAd} and~\ref{H2AutAd} that the stable homology $\varinjlim_{n}H_{i}(\Aut(F_n),A_d(n))$ vanishes unless $3\le i\le 2d$.
We conjecture that the stable homology vanishes also in degree $2d$.

\begin{conjecture}\label{H2dAutAd}
    For $d\ge 1$, we have  
    \begin{gather*}
    \varinjlim_{n}H_{2d}(\Aut(F_n),A_d(n))=0.
    \end{gather*}
\end{conjecture}

By Proposition~\ref{H2AutAd}, Conjecture~\ref{H2dAutAd} holds for $d=1$.
As we observe in Sections~\ref{subsectiond=2}–\ref{subsectiond=4} below, Conjecture~\ref{H2dAutAd} also holds for $d=2,3,4$.

\subsection{The case of $d=2$}\label{subsectiond=2}
The stable homology of $\Aut(F_n)$ with coefficients in $A_2(n)$ is computed as follows.

\begin{theorem}\label{TheoremHAutA2}
    We have
    \begin{gather*}
        \varinjlim_{n} H_i(\Aut(F_n),A_2(n))\cong \begin{cases}
            \k & (i=3)\\
            0 &  (\text{otherwise}).
        \end{cases}
    \end{gather*}
\end{theorem}

\begin{proof}
    We have the following direct sum decomposition
    \begin{gather*}
        J_2=J_2 P\oplus J_2 Q,
    \end{gather*}
    where $J_2 P$ is a $\catLie$-module concentrated on $4$ such that $J_2 P(4)\cong S_{4}$ is generated by the element $\centre{
\begingroup%
  \makeatletter%
  \providecommand\color[2][]{%
    \errmessage{(Inkscape) Color is used for the text in Inkscape, but the package 'color.sty' is not loaded}%
    \renewcommand\color[2][]{}%
  }%
  \providecommand\transparent[1]{%
    \errmessage{(Inkscape) Transparency is used (non-zero) for the text in Inkscape, but the package 'transparent.sty' is not loaded}%
    \renewcommand\transparent[1]{}%
  }%
  \providecommand\rotatebox[2]{#2}%
  \newcommand*\fsize{\dimexpr\f@size pt\relax}%
  \newcommand*\lineheight[1]{\fontsize{\fsize}{#1\fsize}\selectfont}%
  \ifx\svgwidth\undefined%
    \setlength{\unitlength}{31.18110236bp}%
    \ifx\svgscale\undefined%
      \relax%
    \else%
      \setlength{\unitlength}{\unitlength * \real{\svgscale}}%
    \fi%
  \else%
    \setlength{\unitlength}{\svgwidth}%
  \fi%
  \global\let\svgwidth\undefined%
  \global\let\svgscale\undefined%
  \makeatother%
  \begin{picture}(1,0.54545455)%
    \lineheight{1}%
    \setlength\tabcolsep{0pt}%
    \put(0,0){\includegraphics[width=\unitlength,page=1]{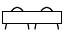}}%
    \put(0.2544278,0.21250452){\makebox(0,0)[lt]{\lineheight{1.25}\smash{\begin{tabular}[t]{l}\footnotesize{sym}\end{tabular}}}}%
  \end{picture}%
\endgroup%
}$, where sym corresponds to $\sum_{\sigma\in \gpS_4}\sigma$,
    and $J_2 Q$ is a $\catLie$-module such that 
    $J_2 Q(4)\cong S_{2^2}$ is generated by $\centre{
\begingroup%
  \makeatletter%
  \providecommand\color[2][]{%
    \errmessage{(Inkscape) Color is used for the text in Inkscape, but the package 'color.sty' is not loaded}%
    \renewcommand\color[2][]{}%
  }%
  \providecommand\transparent[1]{%
    \errmessage{(Inkscape) Transparency is used (non-zero) for the text in Inkscape, but the package 'transparent.sty' is not loaded}%
    \renewcommand\transparent[1]{}%
  }%
  \providecommand\rotatebox[2]{#2}%
  \newcommand*\fsize{\dimexpr\f@size pt\relax}%
  \newcommand*\lineheight[1]{\fontsize{\fsize}{#1\fsize}\selectfont}%
  \ifx\svgwidth\undefined%
    \setlength{\unitlength}{31.18110236bp}%
    \ifx\svgscale\undefined%
      \relax%
    \else%
      \setlength{\unitlength}{\unitlength * \real{\svgscale}}%
    \fi%
  \else%
    \setlength{\unitlength}{\svgwidth}%
  \fi%
  \global\let\svgwidth\undefined%
  \global\let\svgscale\undefined%
  \makeatother%
  \begin{picture}(1,0.54545455)%
    \lineheight{1}%
    \setlength\tabcolsep{0pt}%
    \put(0,0){\includegraphics[width=\unitlength,page=1]{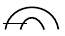}}%
  \end{picture}%
\endgroup%
}$,
    $J_2 Q(3)\cong S_{1^3}$ is generated by $\centre{
\begingroup%
  \makeatletter%
  \providecommand\color[2][]{%
    \errmessage{(Inkscape) Color is used for the text in Inkscape, but the package 'color.sty' is not loaded}%
    \renewcommand\color[2][]{}%
  }%
  \providecommand\transparent[1]{%
    \errmessage{(Inkscape) Transparency is used (non-zero) for the text in Inkscape, but the package 'transparent.sty' is not loaded}%
    \renewcommand\transparent[1]{}%
  }%
  \providecommand\rotatebox[2]{#2}%
  \newcommand*\fsize{\dimexpr\f@size pt\relax}%
  \newcommand*\lineheight[1]{\fontsize{\fsize}{#1\fsize}\selectfont}%
  \ifx\svgwidth\undefined%
    \setlength{\unitlength}{31.18110236bp}%
    \ifx\svgscale\undefined%
      \relax%
    \else%
      \setlength{\unitlength}{\unitlength * \real{\svgscale}}%
    \fi%
  \else%
    \setlength{\unitlength}{\svgwidth}%
  \fi%
  \global\let\svgwidth\undefined%
  \global\let\svgscale\undefined%
  \makeatother%
  \begin{picture}(1,0.54545455)%
    \lineheight{1}%
    \setlength\tabcolsep{0pt}%
    \put(0,0){\includegraphics[width=\unitlength,page=1]{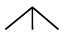}}%
  \end{picture}%
\endgroup%
}$,
    $J_2 Q(2)\cong S_2$ is generated by $\centre{
\begingroup%
  \makeatletter%
  \providecommand\color[2][]{%
    \errmessage{(Inkscape) Color is used for the text in Inkscape, but the package 'color.sty' is not loaded}%
    \renewcommand\color[2][]{}%
  }%
  \providecommand\transparent[1]{%
    \errmessage{(Inkscape) Transparency is used (non-zero) for the text in Inkscape, but the package 'transparent.sty' is not loaded}%
    \renewcommand\transparent[1]{}%
  }%
  \providecommand\rotatebox[2]{#2}%
  \newcommand*\fsize{\dimexpr\f@size pt\relax}%
  \newcommand*\lineheight[1]{\fontsize{\fsize}{#1\fsize}\selectfont}%
  \ifx\svgwidth\undefined%
    \setlength{\unitlength}{31.18110236bp}%
    \ifx\svgscale\undefined%
      \relax%
    \else%
      \setlength{\unitlength}{\unitlength * \real{\svgscale}}%
    \fi%
  \else%
    \setlength{\unitlength}{\svgwidth}%
  \fi%
  \global\let\svgwidth\undefined%
  \global\let\svgscale\undefined%
  \makeatother%
  \begin{picture}(1,0.54545455)%
    \lineheight{1}%
    \setlength\tabcolsep{0pt}%
    \put(0,0){\includegraphics[width=\unitlength,page=1]{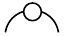}}%
  \end{picture}%
\endgroup%
}$, 
    and $J_2 Q(n)=0$ for $n\neq 2,3,4$.
    This fact can be verified by the study of the $\Aut(F_n)$-module structure of $A_2(n)$ in \cite[Proposition 7.5, Theorem 7.9]{Katada1}.

    For $t=1$, the chain group $C^1(A_2)_{r}$ is $C^1(A_2)_{2}\cong S_{1^3}\otimes_{\k[\gpS_3]}J_2(3)\cong \k$ and $C^1(A_2)_{r}\cong 0$ for $r\neq 2$.
    Therefore, we have
    \begin{gather}\label{Tor1A2}
        \Tor_r^{\catLie}(S_{1}[1]^{\vee},\beta(A_2))\cong
        \begin{cases}
            \k & (r=2)\\
            0 & (\text{otherwise}).
        \end{cases}
    \end{gather}
    
    For $t=2$, the non-trivial part of the complex $C^2(A_2)_{\bullet}$ is
    \begin{gather*}
        C^2(A_2)_2\xrightarrow{d^2_2}C^2(A_2)_1\xrightarrow{d^2_1}0,
    \end{gather*}
    where 
    \begin{gather*}
    \begin{split}
        C^2(A_2)_2&\cong((S_{1^3}\boxtimes S_1)\oplus (S_{2}\circ S_{1^2}))\otimes_{\k[\gpS_4]}J_2(4)\cong 0\oplus \k,\\
        C^2(A_2)_1&\cong
        (S_{1^2}\boxtimes S_{1}) \otimes_{\k[\gpS_3]}J_2(3)\cong \k,        
    \end{split}
    \end{gather*}
    and the differential 
    \begin{gather*}
       d^2_2: (S_{2}\circ S_{1^2})\otimes_{\k[\gpS_4]}J_2(4)\to (S_{1^2}\boxtimes S_{1}) \otimes_{\k[\gpS_3]}J_2(3)
    \end{gather*}
    is non-trivial since we have
    \begin{gather*}
        \centre{
\begingroup%
  \makeatletter%
  \providecommand\color[2][]{%
    \errmessage{(Inkscape) Color is used for the text in Inkscape, but the package 'color.sty' is not loaded}%
    \renewcommand\color[2][]{}%
  }%
  \providecommand\transparent[1]{%
    \errmessage{(Inkscape) Transparency is used (non-zero) for the text in Inkscape, but the package 'transparent.sty' is not loaded}%
    \renewcommand\transparent[1]{}%
  }%
  \providecommand\rotatebox[2]{#2}%
  \newcommand*\fsize{\dimexpr\f@size pt\relax}%
  \newcommand*\lineheight[1]{\fontsize{\fsize}{#1\fsize}\selectfont}%
  \ifx\svgwidth\undefined%
    \setlength{\unitlength}{170.07874016bp}%
    \ifx\svgscale\undefined%
      \relax%
    \else%
      \setlength{\unitlength}{\unitlength * \real{\svgscale}}%
    \fi%
  \else%
    \setlength{\unitlength}{\svgwidth}%
  \fi%
  \global\let\svgwidth\undefined%
  \global\let\svgscale\undefined%
  \makeatother%
  \begin{picture}(1,0.25)%
    \lineheight{1}%
    \setlength\tabcolsep{0pt}%
    \put(0,0){\includegraphics[width=\unitlength,page=1]{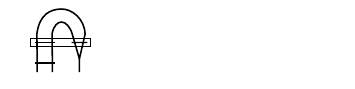}}%
    \put(0.26855729,0.12145638){\makebox(0,0)[lt]{\lineheight{1.25}\smash{\begin{tabular}[t]{l}$=$\\\end{tabular}}}}%
    \put(0,0){\includegraphics[width=\unitlength,page=2]{dC_2_2toC_2_1.pdf}}%
    \put(0.5037982,0.11709316){\makebox(0,0)[lt]{\lineheight{1.25}\smash{\begin{tabular}[t]{l}$+$\\\end{tabular}}}}%
    \put(0,0){\includegraphics[width=\unitlength,page=3]{dC_2_2toC_2_1.pdf}}%
    \put(0.7169782,0.11679635){\makebox(0,0)[lt]{\lineheight{1.25}\smash{\begin{tabular}[t]{l}$=2$\\\end{tabular}}}}%
    \put(0,0){\includegraphics[width=\unitlength,page=4]{dC_2_2toC_2_1.pdf}}%
    \put(0.92761495,0.11523511){\makebox(0,0)[lt]{\lineheight{1.25}\smash{\begin{tabular}[t]{l}$\neq 0$\\\end{tabular}}}}%
    \put(0.01766158,0.11795532){\makebox(0,0)[lt]{\lineheight{1.25}\smash{\begin{tabular}[t]{l}$2$\end{tabular}}}}%
  \end{picture}%
\endgroup%
}.
    \end{gather*}
    Therefore, we have
    \begin{gather}\label{Tor2A2}
         \Tor_*^{\catLie}(S_{1^2}[2]^{\vee},\beta(A_2))=0.
    \end{gather}

     For $t=3$, the non-trivial part of the complex $C^3(A_2)_{\bullet}$ is
     \begin{gather*}
             C^3(A_2)_1\xrightarrow{d^3_1}C^3(A_2)_0,
     \end{gather*}
     where
     \begin{gather*}
          \begin{split}
             C^3(A_2)_1&\cong(S_{1^2}\boxtimes S_{1^2})\otimes_{\k[\gpS_4]}J_2(4)\cong \k,\\
             C^3(A_2)_0&\cong S_{1^3}\otimes_{\k[\gpS_3]}J_2(3)\cong \k,
         \end{split}
     \end{gather*}
   and the differential $d^3_1$ is non-trivial since we have
    \begin{gather*}
        \centre{
\begingroup%
  \makeatletter%
  \providecommand\color[2][]{%
    \errmessage{(Inkscape) Color is used for the text in Inkscape, but the package 'color.sty' is not loaded}%
    \renewcommand\color[2][]{}%
  }%
  \providecommand\transparent[1]{%
    \errmessage{(Inkscape) Transparency is used (non-zero) for the text in Inkscape, but the package 'transparent.sty' is not loaded}%
    \renewcommand\transparent[1]{}%
  }%
  \providecommand\rotatebox[2]{#2}%
  \newcommand*\fsize{\dimexpr\f@size pt\relax}%
  \newcommand*\lineheight[1]{\fontsize{\fsize}{#1\fsize}\selectfont}%
  \ifx\svgwidth\undefined%
    \setlength{\unitlength}{85.03937008bp}%
    \ifx\svgscale\undefined%
      \relax%
    \else%
      \setlength{\unitlength}{\unitlength * \real{\svgscale}}%
    \fi%
  \else%
    \setlength{\unitlength}{\svgwidth}%
  \fi%
  \global\let\svgwidth\undefined%
  \global\let\svgscale\undefined%
  \makeatother%
  \begin{picture}(1,0.5)%
    \lineheight{1}%
    \setlength\tabcolsep{0pt}%
    \put(0.39820862,0.21754745){\makebox(0,0)[lt]{\lineheight{1.25}\smash{\begin{tabular}[t]{l}$=$\\\end{tabular}}}}%
    \put(0,0){\includegraphics[width=\unitlength,page=1]{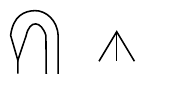}}%
    \put(0.78856323,0.23047023){\makebox(0,0)[lt]{\lineheight{1.25}\smash{\begin{tabular}[t]{l}$\neq 0$\\\end{tabular}}}}%
    \put(0,0){\includegraphics[width=\unitlength,page=2]{dC_3_1toC_3_0.pdf}}%
  \end{picture}%
\endgroup%
}.
    \end{gather*}
    Therefore, we have
    \begin{gather}\label{Tor3A2}
        \Tor_*^{\catLie}(S_{1^3}[3]^{\vee},\beta(A_2))=0.
    \end{gather}

   For $t=4$, the chain groups are trivial. Hence, the statement follows from \eqref{HandTorforAd}, \eqref{Tor0Ad}, \eqref{Tor1A2}, \eqref{Tor2A2} and \eqref{Tor3A2}.
\end{proof}

\subsection{The case of $d=3$}\label{subsectiond=3}
The stable homology of $\Aut(F_n)$ with coefficients in $A_3(n)$ is computed as follows.

\begin{theorem}\label{TheoremHAutA3}
    We have
    \begin{gather*}
        \varinjlim_{n} H_i(\Aut(F_n),A_3(n))\cong \begin{cases}
            \k & (i=3,5)\\
            0 &  (\text{otherwise}).
        \end{cases}
    \end{gather*}
\end{theorem}

\begin{proof}
    The argument is similar to that of the proof of Theorem~\ref{TheoremHAutA2}.

    We have the following direct sum decomposition 
    \begin{gather*}
        J_3=J_3 P\oplus J_3 Q,
    \end{gather*}
    where $J_3 P$ is a $\catLie$-module concentrated on $6$ such that $J_3 P(6)\cong S_6$ is generated by $\centre{
\begingroup%
  \makeatletter%
  \providecommand\color[2][]{%
    \errmessage{(Inkscape) Color is used for the text in Inkscape, but the package 'color.sty' is not loaded}%
    \renewcommand\color[2][]{}%
  }%
  \providecommand\transparent[1]{%
    \errmessage{(Inkscape) Transparency is used (non-zero) for the text in Inkscape, but the package 'transparent.sty' is not loaded}%
    \renewcommand\transparent[1]{}%
  }%
  \providecommand\rotatebox[2]{#2}%
  \newcommand*\fsize{\dimexpr\f@size pt\relax}%
  \newcommand*\lineheight[1]{\fontsize{\fsize}{#1\fsize}\selectfont}%
  \ifx\svgwidth\undefined%
    \setlength{\unitlength}{46.77165354bp}%
    \ifx\svgscale\undefined%
      \relax%
    \else%
      \setlength{\unitlength}{\unitlength * \real{\svgscale}}%
    \fi%
  \else%
    \setlength{\unitlength}{\svgwidth}%
  \fi%
  \global\let\svgwidth\undefined%
  \global\let\svgscale\undefined%
  \makeatother%
  \begin{picture}(1,0.36363636)%
    \lineheight{1}%
    \setlength\tabcolsep{0pt}%
    \put(0,0){\includegraphics[width=\unitlength,page=1]{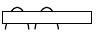}}%
    \put(0.31406596,0.14560915){\makebox(0,0)[lt]{\lineheight{1.25}\smash{\begin{tabular}[t]{l}\footnotesize{sym}\end{tabular}}}}%
    \put(0,0){\includegraphics[width=\unitlength,page=2]{J3P6.pdf}}%
  \end{picture}%
\endgroup%
}$, where sym corresponds to $\sum_{\sigma\in \gpS_6}\sigma$,
    and $J_3 Q$ is a $\catLie$-module such that $J_3 Q(6)\cong S_{42}\oplus S_{2^3}$ is generated by $\centre{
\begingroup%
  \makeatletter%
  \providecommand\color[2][]{%
    \errmessage{(Inkscape) Color is used for the text in Inkscape, but the package 'color.sty' is not loaded}%
    \renewcommand\color[2][]{}%
  }%
  \providecommand\transparent[1]{%
    \errmessage{(Inkscape) Transparency is used (non-zero) for the text in Inkscape, but the package 'transparent.sty' is not loaded}%
    \renewcommand\transparent[1]{}%
  }%
  \providecommand\rotatebox[2]{#2}%
  \newcommand*\fsize{\dimexpr\f@size pt\relax}%
  \newcommand*\lineheight[1]{\fontsize{\fsize}{#1\fsize}\selectfont}%
  \ifx\svgwidth\undefined%
    \setlength{\unitlength}{46.77165354bp}%
    \ifx\svgscale\undefined%
      \relax%
    \else%
      \setlength{\unitlength}{\unitlength * \real{\svgscale}}%
    \fi%
  \else%
    \setlength{\unitlength}{\svgwidth}%
  \fi%
  \global\let\svgwidth\undefined%
  \global\let\svgscale\undefined%
  \makeatother%
  \begin{picture}(1,0.36363636)%
    \lineheight{1}%
    \setlength\tabcolsep{0pt}%
    \put(0,0){\includegraphics[width=\unitlength,page=1]{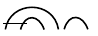}}%
  \end{picture}%
\endgroup%
}$,
    $J_3 Q(5)\cong S_{31^2}\oplus S_{21^3}$ is generated by $\centre{
\begingroup%
  \makeatletter%
  \providecommand\color[2][]{%
    \errmessage{(Inkscape) Color is used for the text in Inkscape, but the package 'color.sty' is not loaded}%
    \renewcommand\color[2][]{}%
  }%
  \providecommand\transparent[1]{%
    \errmessage{(Inkscape) Transparency is used (non-zero) for the text in Inkscape, but the package 'transparent.sty' is not loaded}%
    \renewcommand\transparent[1]{}%
  }%
  \providecommand\rotatebox[2]{#2}%
  \newcommand*\fsize{\dimexpr\f@size pt\relax}%
  \newcommand*\lineheight[1]{\fontsize{\fsize}{#1\fsize}\selectfont}%
  \ifx\svgwidth\undefined%
    \setlength{\unitlength}{46.77165354bp}%
    \ifx\svgscale\undefined%
      \relax%
    \else%
      \setlength{\unitlength}{\unitlength * \real{\svgscale}}%
    \fi%
  \else%
    \setlength{\unitlength}{\svgwidth}%
  \fi%
  \global\let\svgwidth\undefined%
  \global\let\svgscale\undefined%
  \makeatother%
  \begin{picture}(1,0.36363636)%
    \lineheight{1}%
    \setlength\tabcolsep{0pt}%
    \put(0,0){\includegraphics[width=\unitlength,page=1]{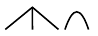}}%
  \end{picture}%
\endgroup%
}$,
    $J_3 Q(4)\cong S_{4}\oplus S_{31}\oplus S_{2^2}^{\oplus 2}$ is generated by $\centre{
\begingroup%
  \makeatletter%
  \providecommand\color[2][]{%
    \errmessage{(Inkscape) Color is used for the text in Inkscape, but the package 'color.sty' is not loaded}%
    \renewcommand\color[2][]{}%
  }%
  \providecommand\transparent[1]{%
    \errmessage{(Inkscape) Transparency is used (non-zero) for the text in Inkscape, but the package 'transparent.sty' is not loaded}%
    \renewcommand\transparent[1]{}%
  }%
  \providecommand\rotatebox[2]{#2}%
  \newcommand*\fsize{\dimexpr\f@size pt\relax}%
  \newcommand*\lineheight[1]{\fontsize{\fsize}{#1\fsize}\selectfont}%
  \ifx\svgwidth\undefined%
    \setlength{\unitlength}{45.35433071bp}%
    \ifx\svgscale\undefined%
      \relax%
    \else%
      \setlength{\unitlength}{\unitlength * \real{\svgscale}}%
    \fi%
  \else%
    \setlength{\unitlength}{\svgwidth}%
  \fi%
  \global\let\svgwidth\undefined%
  \global\let\svgscale\undefined%
  \makeatother%
  \begin{picture}(1,0.375)%
    \lineheight{1}%
    \setlength\tabcolsep{0pt}%
    \put(0,0){\includegraphics[width=\unitlength,page=1]{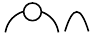}}%
  \end{picture}%
\endgroup%
}$ and $\centre{
\begingroup%
  \makeatletter%
  \providecommand\color[2][]{%
    \errmessage{(Inkscape) Color is used for the text in Inkscape, but the package 'color.sty' is not loaded}%
    \renewcommand\color[2][]{}%
  }%
  \providecommand\transparent[1]{%
    \errmessage{(Inkscape) Transparency is used (non-zero) for the text in Inkscape, but the package 'transparent.sty' is not loaded}%
    \renewcommand\transparent[1]{}%
  }%
  \providecommand\rotatebox[2]{#2}%
  \newcommand*\fsize{\dimexpr\f@size pt\relax}%
  \newcommand*\lineheight[1]{\fontsize{\fsize}{#1\fsize}\selectfont}%
  \ifx\svgwidth\undefined%
    \setlength{\unitlength}{36.8503937bp}%
    \ifx\svgscale\undefined%
      \relax%
    \else%
      \setlength{\unitlength}{\unitlength * \real{\svgscale}}%
    \fi%
  \else%
    \setlength{\unitlength}{\svgwidth}%
  \fi%
  \global\let\svgwidth\undefined%
  \global\let\svgscale\undefined%
  \makeatother%
  \begin{picture}(1,0.46153846)%
    \lineheight{1}%
    \setlength\tabcolsep{0pt}%
    \put(0,0){\includegraphics[width=\unitlength,page=1]{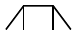}}%
  \end{picture}%
\endgroup%
}$,
    $J_3 Q(3)\cong S_{1^3}$ is generated by $\centre{
\begingroup%
  \makeatletter%
  \providecommand\color[2][]{%
    \errmessage{(Inkscape) Color is used for the text in Inkscape, but the package 'color.sty' is not loaded}%
    \renewcommand\color[2][]{}%
  }%
  \providecommand\transparent[1]{%
    \errmessage{(Inkscape) Transparency is used (non-zero) for the text in Inkscape, but the package 'transparent.sty' is not loaded}%
    \renewcommand\transparent[1]{}%
  }%
  \providecommand\rotatebox[2]{#2}%
  \newcommand*\fsize{\dimexpr\f@size pt\relax}%
  \newcommand*\lineheight[1]{\fontsize{\fsize}{#1\fsize}\selectfont}%
  \ifx\svgwidth\undefined%
    \setlength{\unitlength}{31.18110236bp}%
    \ifx\svgscale\undefined%
      \relax%
    \else%
      \setlength{\unitlength}{\unitlength * \real{\svgscale}}%
    \fi%
  \else%
    \setlength{\unitlength}{\svgwidth}%
  \fi%
  \global\let\svgwidth\undefined%
  \global\let\svgscale\undefined%
  \makeatother%
  \begin{picture}(1,0.54545455)%
    \lineheight{1}%
    \setlength\tabcolsep{0pt}%
    \put(0,0){\includegraphics[width=\unitlength,page=1]{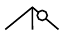}}%
  \end{picture}%
\endgroup%
}$,
    $J_3 Q(2)\cong S_2$ is generated by $\centre{
\begingroup%
  \makeatletter%
  \providecommand\color[2][]{%
    \errmessage{(Inkscape) Color is used for the text in Inkscape, but the package 'color.sty' is not loaded}%
    \renewcommand\color[2][]{}%
  }%
  \providecommand\transparent[1]{%
    \errmessage{(Inkscape) Transparency is used (non-zero) for the text in Inkscape, but the package 'transparent.sty' is not loaded}%
    \renewcommand\transparent[1]{}%
  }%
  \providecommand\rotatebox[2]{#2}%
  \newcommand*\fsize{\dimexpr\f@size pt\relax}%
  \newcommand*\lineheight[1]{\fontsize{\fsize}{#1\fsize}\selectfont}%
  \ifx\svgwidth\undefined%
    \setlength{\unitlength}{31.18110236bp}%
    \ifx\svgscale\undefined%
      \relax%
    \else%
      \setlength{\unitlength}{\unitlength * \real{\svgscale}}%
    \fi%
  \else%
    \setlength{\unitlength}{\svgwidth}%
  \fi%
  \global\let\svgwidth\undefined%
  \global\let\svgscale\undefined%
  \makeatother%
  \begin{picture}(1,0.54545455)%
    \lineheight{1}%
    \setlength\tabcolsep{0pt}%
    \put(0,0){\includegraphics[width=\unitlength,page=1]{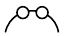}}%
  \end{picture}%
\endgroup%
}$
    and $J_3 Q(n)=0$ unless $2\le n\le 6$.
    This fact can be verified by the study of the $\Aut(F_n)$-module structure of $A_3(n)$ in \cite[Section 8.4]{Katada2}.

    For $t=1$, the chain group $C^1(A_3)_r$ is $C^1(A_3)_2\cong S_{1^3}\otimes_{\k[\gpS_3]}J_3(3)\cong \k$ and $C^1(A_3)_r\cong 0$ for $r\neq 2$. Therefore, we have 
    \begin{gather}\label{Tor1A3}
        \Tor_r^{\catLie}(S_{1}[1]^{\vee},\beta(A_3))\cong
        \begin{cases}
            \k & (r=2)\\
            0 & (\text{otherwise}).
        \end{cases}
    \end{gather}

    For $t=2$, the non-trivial part of the complex $C^2(A_3)_{\bullet}$ is
    \begin{gather*}
        C^2(A_3)_3\xrightarrow{d^2_3}C^2(A_3)_2\xrightarrow{d^2_2}C^2(A_3)_1\xrightarrow{d^2_1}0,
    \end{gather*}
    where 
    \begin{gather*}
       \begin{split}
           C^2(A_3)_3&\cong((S_{1^4}\boxtimes S_1)\oplus (S_{1^3}\boxtimes S_{1^2}))\otimes_{\k[\gpS_5]}J_3(5)\cong \k\oplus \k,\\
           C^2(A_3)_2&\cong(S_{2}\circ S_{1^2})\otimes_{\k[\gpS_4]}J_3(4)\cong \k^{\oplus 2},\\
           C^2(A_3)_1&\cong(S_{1^2}\boxtimes S_{1}) \otimes_{\k[\gpS_3]}J_3(3)\cong \k.
       \end{split} 
    \end{gather*}
    Hence, the complex $C^2(A_3)_{\bullet}$ is the direct sum of the subcomplex 
    $$0\to (S_{1^4}\boxtimes S_1)\otimes_{\k[\gpS_5]}J_3(5)\to 0$$
    and the subcomplex
    \begin{gather*}
        (S_{1^3}\boxtimes S_{1^2})\otimes_{\k[\gpS_5]}J_3(5)
        \xrightarrow{d^2_3}  (S_{2}\circ S_{1^2})\otimes_{\k[\gpS_4]}J_3(4)
        \xrightarrow{d^2_2} (S_{1^2}\boxtimes S_{1}) \otimes_{\k[\gpS_3]}J_3(3),
    \end{gather*}
    which is acyclic since we have
    \begin{gather*}
        \centre{
\begingroup%
  \makeatletter%
  \providecommand\color[2][]{%
    \errmessage{(Inkscape) Color is used for the text in Inkscape, but the package 'color.sty' is not loaded}%
    \renewcommand\color[2][]{}%
  }%
  \providecommand\transparent[1]{%
    \errmessage{(Inkscape) Transparency is used (non-zero) for the text in Inkscape, but the package 'transparent.sty' is not loaded}%
    \renewcommand\transparent[1]{}%
  }%
  \providecommand\rotatebox[2]{#2}%
  \newcommand*\fsize{\dimexpr\f@size pt\relax}%
  \newcommand*\lineheight[1]{\fontsize{\fsize}{#1\fsize}\selectfont}%
  \ifx\svgwidth\undefined%
    \setlength{\unitlength}{147.4015748bp}%
    \ifx\svgscale\undefined%
      \relax%
    \else%
      \setlength{\unitlength}{\unitlength * \real{\svgscale}}%
    \fi%
  \else%
    \setlength{\unitlength}{\svgwidth}%
  \fi%
  \global\let\svgwidth\undefined%
  \global\let\svgscale\undefined%
  \makeatother%
  \begin{picture}(1,0.28846154)%
    \lineheight{1}%
    \setlength\tabcolsep{0pt}%
    \put(0.25635987,0.10298936){\makebox(0,0)[lt]{\lineheight{1.25}\smash{\begin{tabular}[t]{l}$=\frac{1}{3}$\\\end{tabular}}}}%
    \put(0.65171543,0.09807381){\makebox(0,0)[lt]{\lineheight{1.25}\smash{\begin{tabular}[t]{l}$+\frac{1}{3}$\\\end{tabular}}}}%
    \put(0,0){\includegraphics[width=\unitlength,page=1]{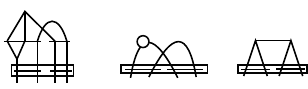}}%
  \end{picture}%
\endgroup%
}
    \end{gather*}
    and 
    \begin{gather*}
        \centre{
\begingroup%
  \makeatletter%
  \providecommand\color[2][]{%
    \errmessage{(Inkscape) Color is used for the text in Inkscape, but the package 'color.sty' is not loaded}%
    \renewcommand\color[2][]{}%
  }%
  \providecommand\transparent[1]{%
    \errmessage{(Inkscape) Transparency is used (non-zero) for the text in Inkscape, but the package 'transparent.sty' is not loaded}%
    \renewcommand\transparent[1]{}%
  }%
  \providecommand\rotatebox[2]{#2}%
  \newcommand*\fsize{\dimexpr\f@size pt\relax}%
  \newcommand*\lineheight[1]{\fontsize{\fsize}{#1\fsize}\selectfont}%
  \ifx\svgwidth\undefined%
    \setlength{\unitlength}{107.71653543bp}%
    \ifx\svgscale\undefined%
      \relax%
    \else%
      \setlength{\unitlength}{\unitlength * \real{\svgscale}}%
    \fi%
  \else%
    \setlength{\unitlength}{\svgwidth}%
  \fi%
  \global\let\svgwidth\undefined%
  \global\let\svgscale\undefined%
  \makeatother%
  \begin{picture}(1,0.36842105)%
    \lineheight{1}%
    \setlength\tabcolsep{0pt}%
    \put(0,0){\includegraphics[width=\unitlength,page=1]{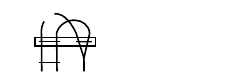}}%
    \put(0.05263158,0.16962528){\makebox(0,0)[lt]{\lineheight{1.25}\smash{\begin{tabular}[t]{l}$2 \quad\quad\quad\quad=-2$\\\end{tabular}}}}%
    \put(0,0){\includegraphics[width=\unitlength,page=2]{3d_2_2.pdf}}%
  \end{picture}%
\endgroup%
},\quad \centre{
\begingroup%
  \makeatletter%
  \providecommand\color[2][]{%
    \errmessage{(Inkscape) Color is used for the text in Inkscape, but the package 'color.sty' is not loaded}%
    \renewcommand\color[2][]{}%
  }%
  \providecommand\transparent[1]{%
    \errmessage{(Inkscape) Transparency is used (non-zero) for the text in Inkscape, but the package 'transparent.sty' is not loaded}%
    \renewcommand\transparent[1]{}%
  }%
  \providecommand\rotatebox[2]{#2}%
  \newcommand*\fsize{\dimexpr\f@size pt\relax}%
  \newcommand*\lineheight[1]{\fontsize{\fsize}{#1\fsize}\selectfont}%
  \ifx\svgwidth\undefined%
    \setlength{\unitlength}{113.38582677bp}%
    \ifx\svgscale\undefined%
      \relax%
    \else%
      \setlength{\unitlength}{\unitlength * \real{\svgscale}}%
    \fi%
  \else%
    \setlength{\unitlength}{\svgwidth}%
  \fi%
  \global\let\svgwidth\undefined%
  \global\let\svgscale\undefined%
  \makeatother%
  \begin{picture}(1,0.375)%
    \lineheight{1}%
    \setlength\tabcolsep{0pt}%
    \put(0,0){\includegraphics[width=\unitlength,page=1]{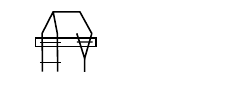}}%
    \put(0.02233004,0.18209689){\makebox(0,0)[lt]{\lineheight{1.25}\smash{\begin{tabular}[t]{l}$2 \quad\quad\quad\quad=2$\\\end{tabular}}}}%
    \put(0,0){\includegraphics[width=\unitlength,page=2]{3d_2_22.pdf}}%
  \end{picture}%
\endgroup%
}.
    \end{gather*}
    
    Therefore, we have
    \begin{gather}\label{Tor2A3}
         \Tor_r^{\catLie}(S_{1^2}[2]^{\vee},\beta(A_3))\cong\begin{cases}
             \k & (r=3)\\
             0 & (\text{otherwise}).
         \end{cases}
    \end{gather}
    
    For $t=3$,
    the non-trivial part of the complex $C^3(A_3)_{\bullet}$ is
    \begin{gather*}
        C^3(A_3)_3\xrightarrow{d^3_3}C^3(A_3)_2\xrightarrow{d^3_2}C^3(A_3)_1\xrightarrow{d^3_1}C^3(A_3)_0, 
    \end{gather*}
    where 
    \begin{gather*}
    \begin{split}
        C^3(A_3)_3&\cong(S_{1^3}\boxtimes S_{1^2}\boxtimes S_{1})\otimes_{\k[\gpS_6]}J_3(6)\cong \k,\\
        C^3(A_3)_2&\cong((S_{1^3}\boxtimes S_{1^2})\oplus ((S_{2}\circ S_{1^2}) \boxtimes S_{1}))\otimes_{\k[\gpS_5]}J_3(5)\cong \k\oplus \k,\\
        C^3(A_3)_1&\cong(S_{1^2}\boxtimes S_{1^2})\otimes_{\k[\gpS_4]}J_3(4)\cong \k^{\oplus 2},\\  
        C^3(A_3)_0&\cong S_{1^3} \otimes_{\k[\gpS_3]}J_3(3)\cong \k.
    \end{split}
    \end{gather*}
    The differentials $d^3_r$ with $r=1,2,3$ are non-trivial since we have
    \begin{gather*}
        \centre{
\begingroup%
  \makeatletter%
  \providecommand\color[2][]{%
    \errmessage{(Inkscape) Color is used for the text in Inkscape, but the package 'color.sty' is not loaded}%
    \renewcommand\color[2][]{}%
  }%
  \providecommand\transparent[1]{%
    \errmessage{(Inkscape) Transparency is used (non-zero) for the text in Inkscape, but the package 'transparent.sty' is not loaded}%
    \renewcommand\transparent[1]{}%
  }%
  \providecommand\rotatebox[2]{#2}%
  \newcommand*\fsize{\dimexpr\f@size pt\relax}%
  \newcommand*\lineheight[1]{\fontsize{\fsize}{#1\fsize}\selectfont}%
  \ifx\svgwidth\undefined%
    \setlength{\unitlength}{93.54330709bp}%
    \ifx\svgscale\undefined%
      \relax%
    \else%
      \setlength{\unitlength}{\unitlength * \real{\svgscale}}%
    \fi%
  \else%
    \setlength{\unitlength}{\svgwidth}%
  \fi%
  \global\let\svgwidth\undefined%
  \global\let\svgscale\undefined%
  \makeatother%
  \begin{picture}(1,0.45454545)%
    \lineheight{1}%
    \setlength\tabcolsep{0pt}%
    \put(0.02706673,0.16011744){\makebox(0,0)[lt]{\lineheight{1.25}\smash{\begin{tabular}[t]{l}$- \quad \quad\quad=-$\\\end{tabular}}}}%
    \put(0,0){\includegraphics[width=\unitlength,page=1]{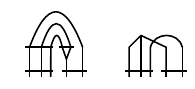}}%
  \end{picture}%
\endgroup%
},\quad
        \centre{
\begingroup%
  \makeatletter%
  \providecommand\color[2][]{%
    \errmessage{(Inkscape) Color is used for the text in Inkscape, but the package 'color.sty' is not loaded}%
    \renewcommand\color[2][]{}%
  }%
  \providecommand\transparent[1]{%
    \errmessage{(Inkscape) Transparency is used (non-zero) for the text in Inkscape, but the package 'transparent.sty' is not loaded}%
    \renewcommand\transparent[1]{}%
  }%
  \providecommand\rotatebox[2]{#2}%
  \newcommand*\fsize{\dimexpr\f@size pt\relax}%
  \newcommand*\lineheight[1]{\fontsize{\fsize}{#1\fsize}\selectfont}%
  \ifx\svgwidth\undefined%
    \setlength{\unitlength}{85.03937008bp}%
    \ifx\svgscale\undefined%
      \relax%
    \else%
      \setlength{\unitlength}{\unitlength * \real{\svgscale}}%
    \fi%
  \else%
    \setlength{\unitlength}{\svgwidth}%
  \fi%
  \global\let\svgwidth\undefined%
  \global\let\svgscale\undefined%
  \makeatother%
  \begin{picture}(1,0.5)%
    \lineheight{1}%
    \setlength\tabcolsep{0pt}%
    \put(0.39644009,0.20900316){\makebox(0,0)[lt]{\lineheight{1.25}\smash{\begin{tabular}[t]{l}$=\frac{1}{3}$\\\end{tabular}}}}%
    \put(0,0){\includegraphics[width=\unitlength,page=1]{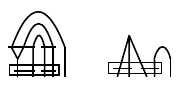}}%
  \end{picture}%
\endgroup%
},\\
        \centre{
\begingroup%
  \makeatletter%
  \providecommand\color[2][]{%
    \errmessage{(Inkscape) Color is used for the text in Inkscape, but the package 'color.sty' is not loaded}%
    \renewcommand\color[2][]{}%
  }%
  \providecommand\transparent[1]{%
    \errmessage{(Inkscape) Transparency is used (non-zero) for the text in Inkscape, but the package 'transparent.sty' is not loaded}%
    \renewcommand\transparent[1]{}%
  }%
  \providecommand\rotatebox[2]{#2}%
  \newcommand*\fsize{\dimexpr\f@size pt\relax}%
  \newcommand*\lineheight[1]{\fontsize{\fsize}{#1\fsize}\selectfont}%
  \ifx\svgwidth\undefined%
    \setlength{\unitlength}{147.4015748bp}%
    \ifx\svgscale\undefined%
      \relax%
    \else%
      \setlength{\unitlength}{\unitlength * \real{\svgscale}}%
    \fi%
  \else%
    \setlength{\unitlength}{\svgwidth}%
  \fi%
  \global\let\svgwidth\undefined%
  \global\let\svgscale\undefined%
  \makeatother%
  \begin{picture}(1,0.28846154)%
    \lineheight{1}%
    \setlength\tabcolsep{0pt}%
    \put(0.25635987,0.10298936){\makebox(0,0)[lt]{\lineheight{1.25}\smash{\begin{tabular}[t]{l}$=\frac{1}{3}$\\\end{tabular}}}}%
    \put(0.65171543,0.09807381){\makebox(0,0)[lt]{\lineheight{1.25}\smash{\begin{tabular}[t]{l}$+\frac{1}{3}$\\\end{tabular}}}}%
    \put(0,0){\includegraphics[width=\unitlength,page=1]{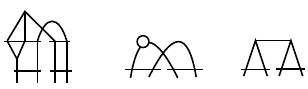}}%
  \end{picture}%
\endgroup%
},\quad \centre{
\begingroup%
  \makeatletter%
  \providecommand\color[2][]{%
    \errmessage{(Inkscape) Color is used for the text in Inkscape, but the package 'color.sty' is not loaded}%
    \renewcommand\color[2][]{}%
  }%
  \providecommand\transparent[1]{%
    \errmessage{(Inkscape) Transparency is used (non-zero) for the text in Inkscape, but the package 'transparent.sty' is not loaded}%
    \renewcommand\transparent[1]{}%
  }%
  \providecommand\rotatebox[2]{#2}%
  \newcommand*\fsize{\dimexpr\f@size pt\relax}%
  \newcommand*\lineheight[1]{\fontsize{\fsize}{#1\fsize}\selectfont}%
  \ifx\svgwidth\undefined%
    \setlength{\unitlength}{155.9083449bp}%
    \ifx\svgscale\undefined%
      \relax%
    \else%
      \setlength{\unitlength}{\unitlength * \real{\svgscale}}%
    \fi%
  \else%
    \setlength{\unitlength}{\svgwidth}%
  \fi%
  \global\let\svgwidth\undefined%
  \global\let\svgscale\undefined%
  \makeatother%
  \begin{picture}(1,0.27272232)%
    \lineheight{1}%
    \setlength\tabcolsep{0pt}%
    \put(0.05418005,0.09606872){\makebox(0,0)[lt]{\lineheight{1.25}\smash{\begin{tabular}[t]{l}$2\quad\quad\quad\quad=\quad\quad\quad\quad+$\\\end{tabular}}}}%
    \put(0,0){\includegraphics[width=\unitlength,page=1]{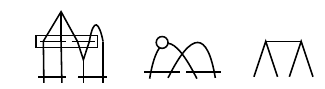}}%
  \end{picture}%
\endgroup%
},\\
        \centre{
\begingroup%
  \makeatletter%
  \providecommand\color[2][]{%
    \errmessage{(Inkscape) Color is used for the text in Inkscape, but the package 'color.sty' is not loaded}%
    \renewcommand\color[2][]{}%
  }%
  \providecommand\transparent[1]{%
    \errmessage{(Inkscape) Transparency is used (non-zero) for the text in Inkscape, but the package 'transparent.sty' is not loaded}%
    \renewcommand\transparent[1]{}%
  }%
  \providecommand\rotatebox[2]{#2}%
  \newcommand*\fsize{\dimexpr\f@size pt\relax}%
  \newcommand*\lineheight[1]{\fontsize{\fsize}{#1\fsize}\selectfont}%
  \ifx\svgwidth\undefined%
    \setlength{\unitlength}{79.37007874bp}%
    \ifx\svgscale\undefined%
      \relax%
    \else%
      \setlength{\unitlength}{\unitlength * \real{\svgscale}}%
    \fi%
  \else%
    \setlength{\unitlength}{\svgwidth}%
  \fi%
  \global\let\svgwidth\undefined%
  \global\let\svgscale\undefined%
  \makeatother%
  \begin{picture}(1,0.53571429)%
    \lineheight{1}%
    \setlength\tabcolsep{0pt}%
    \put(0,0){\includegraphics[width=\unitlength,page=1]{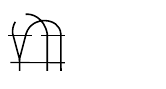}}%
    \put(0.42857143,0.26269451){\makebox(0,0)[lt]{\lineheight{1.25}\smash{\begin{tabular}[t]{l}$=-$\\\end{tabular}}}}%
    \put(0,0){\includegraphics[width=\unitlength,page=2]{3d_3_1.pdf}}%
  \end{picture}%
\endgroup%
}, \quad
        \centre{
\begingroup%
  \makeatletter%
  \providecommand\color[2][]{%
    \errmessage{(Inkscape) Color is used for the text in Inkscape, but the package 'color.sty' is not loaded}%
    \renewcommand\color[2][]{}%
  }%
  \providecommand\transparent[1]{%
    \errmessage{(Inkscape) Transparency is used (non-zero) for the text in Inkscape, but the package 'transparent.sty' is not loaded}%
    \renewcommand\transparent[1]{}%
  }%
  \providecommand\rotatebox[2]{#2}%
  \newcommand*\fsize{\dimexpr\f@size pt\relax}%
  \newcommand*\lineheight[1]{\fontsize{\fsize}{#1\fsize}\selectfont}%
  \ifx\svgwidth\undefined%
    \setlength{\unitlength}{79.37007874bp}%
    \ifx\svgscale\undefined%
      \relax%
    \else%
      \setlength{\unitlength}{\unitlength * \real{\svgscale}}%
    \fi%
  \else%
    \setlength{\unitlength}{\svgwidth}%
  \fi%
  \global\let\svgwidth\undefined%
  \global\let\svgscale\undefined%
  \makeatother%
  \begin{picture}(1,0.53571429)%
    \lineheight{1}%
    \setlength\tabcolsep{0pt}%
    \put(0,0){\includegraphics[width=\unitlength,page=1]{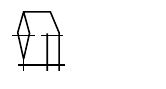}}%
    \put(0.42857143,0.26269451){\makebox(0,0)[lt]{\lineheight{1.25}\smash{\begin{tabular}[t]{l}$=$\\\end{tabular}}}}%
    \put(0,0){\includegraphics[width=\unitlength,page=2]{3d_3_12.pdf}}%
  \end{picture}%
\endgroup%
},
    \end{gather*}
    and therefore, we obtain
    \begin{gather}\label{Tor3A3}
         \Tor_*^{\catLie}(S_{1^3}[3]^{\vee},\beta(A_3))=0.
    \end{gather}
    
    For $t=4$, the non-trivial part of the complex $C^4(A_3)_{\bullet}$ is
    \begin{gather*}
        C^4(A_3)_2\xrightarrow{d^4_2}C^4(A_3)_1\to 0,
    \end{gather*}
    where
    \begin{gather*}
    \begin{split}
        C^4(A_3)_2&\cong(S_{1^3}\boxtimes S_{1^3})\otimes_{\k[\gpS_6]}J_3(6)\cong \k,\\
        C^4(A_3)_1&\cong(S_{1^2}\boxtimes S_{1^3})\otimes_{\k[\gpS_5]}J_3(5)\cong \k,
    \end{split}
    \end{gather*}
    and the differential is non-trivial since we have
    \begin{gather*}
        \centre{
\begingroup%
  \makeatletter%
  \providecommand\color[2][]{%
    \errmessage{(Inkscape) Color is used for the text in Inkscape, but the package 'color.sty' is not loaded}%
    \renewcommand\color[2][]{}%
  }%
  \providecommand\transparent[1]{%
    \errmessage{(Inkscape) Transparency is used (non-zero) for the text in Inkscape, but the package 'transparent.sty' is not loaded}%
    \renewcommand\transparent[1]{}%
  }%
  \providecommand\rotatebox[2]{#2}%
  \newcommand*\fsize{\dimexpr\f@size pt\relax}%
  \newcommand*\lineheight[1]{\fontsize{\fsize}{#1\fsize}\selectfont}%
  \ifx\svgwidth\undefined%
    \setlength{\unitlength}{85.03937008bp}%
    \ifx\svgscale\undefined%
      \relax%
    \else%
      \setlength{\unitlength}{\unitlength * \real{\svgscale}}%
    \fi%
  \else%
    \setlength{\unitlength}{\svgwidth}%
  \fi%
  \global\let\svgwidth\undefined%
  \global\let\svgscale\undefined%
  \makeatother%
  \begin{picture}(1,0.5)%
    \lineheight{1}%
    \setlength\tabcolsep{0pt}%
    \put(0.45565799,0.22987309){\makebox(0,0)[lt]{\lineheight{1.25}\smash{\begin{tabular}[t]{l}$=$\\\end{tabular}}}}%
    \put(0,0){\includegraphics[width=\unitlength,page=1]{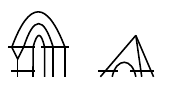}}%
  \end{picture}%
\endgroup%
}.
    \end{gather*}
    Therefore, we have
     \begin{gather}\label{Tor4A3}
        \Tor_*^{\catLie}(S_{1^4}[4]^{\vee},\beta(A_3))=0.
    \end{gather}

    For $t=5,6$, the chain groups are trivial, and thus the statement follows from \eqref{HandTorforAd}, \eqref{Tor0Ad}, \eqref{Tor1A3}, \eqref{Tor2A3}, \eqref{Tor3A3} and \eqref{Tor4A3}.
\end{proof}

\subsection{The case of $d=4$}\label{subsectiond=4}

In a way similar to the cases of $d=2,3$, we can compute the stable homology of $\Aut(F_n)$ with coefficients in $A_4(n)$ as follows.

\begin{theorem}\label{TheoremHAutA4}
    We have 
    \begin{gather*}
        \varinjlim_{n}H_{i}(\Aut(F_n),A_4(n))\cong \begin{cases}
            \k & (i=3,5,7)\\
            0 & (\text{otherwise}).
        \end{cases}
    \end{gather*}
\end{theorem}

\begin{proof}
    The argument is similar to that of the proofs of Theorems~\ref{TheoremHAutA2} and~\ref{TheoremHAutA3}.
    We have the following direct sum decomposition 
    \begin{gather*}
        J_4=J_4 P\oplus J_4 Q
    \end{gather*}
    (see \cite[Section 8]{Katada2}).
    Here, $J_4 P$ is a $\catLie$-module concentrated on $8$ such that $J_4 P(8)\cong S_8$ is generated by 
    $\centre{
\begingroup%
  \makeatletter%
  \providecommand\color[2][]{%
    \errmessage{(Inkscape) Color is used for the text in Inkscape, but the package 'color.sty' is not loaded}%
    \renewcommand\color[2][]{}%
  }%
  \providecommand\transparent[1]{%
    \errmessage{(Inkscape) Transparency is used (non-zero) for the text in Inkscape, but the package 'transparent.sty' is not loaded}%
    \renewcommand\transparent[1]{}%
  }%
  \providecommand\rotatebox[2]{#2}%
  \newcommand*\fsize{\dimexpr\f@size pt\relax}%
  \newcommand*\lineheight[1]{\fontsize{\fsize}{#1\fsize}\selectfont}%
  \ifx\svgwidth\undefined%
    \setlength{\unitlength}{59.52755906bp}%
    \ifx\svgscale\undefined%
      \relax%
    \else%
      \setlength{\unitlength}{\unitlength * \real{\svgscale}}%
    \fi%
  \else%
    \setlength{\unitlength}{\svgwidth}%
  \fi%
  \global\let\svgwidth\undefined%
  \global\let\svgscale\undefined%
  \makeatother%
  \begin{picture}(1,0.28571429)%
    \lineheight{1}%
    \setlength\tabcolsep{0pt}%
    \put(0,0){\includegraphics[width=\unitlength,page=1]{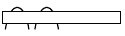}}%
    \put(0.37948904,0.1101193){\makebox(0,0)[lt]{\lineheight{1.25}\smash{\begin{tabular}[t]{l}\footnotesize{sym}\end{tabular}}}}%
    \put(0,0){\includegraphics[width=\unitlength,page=2]{J4P8.pdf}}%
  \end{picture}%
\endgroup%
}$, where sym corresponds to $\sum_{\sigma\in \gpS_8}\sigma$.
    The $\catLie$-module $J_4 Q$ is complicated;
    $J_4 Q(8)\cong S_{62}\oplus S_{4^2}\oplus S_{42^2}\oplus S_{2^4}$ is generated by 
    $\centre{
\begingroup%
  \makeatletter%
  \providecommand\color[2][]{%
    \errmessage{(Inkscape) Color is used for the text in Inkscape, but the package 'color.sty' is not loaded}%
    \renewcommand\color[2][]{}%
  }%
  \providecommand\transparent[1]{%
    \errmessage{(Inkscape) Transparency is used (non-zero) for the text in Inkscape, but the package 'transparent.sty' is not loaded}%
    \renewcommand\transparent[1]{}%
  }%
  \providecommand\rotatebox[2]{#2}%
  \newcommand*\fsize{\dimexpr\f@size pt\relax}%
  \newcommand*\lineheight[1]{\fontsize{\fsize}{#1\fsize}\selectfont}%
  \ifx\svgwidth\undefined%
    \setlength{\unitlength}{58.11023622bp}%
    \ifx\svgscale\undefined%
      \relax%
    \else%
      \setlength{\unitlength}{\unitlength * \real{\svgscale}}%
    \fi%
  \else%
    \setlength{\unitlength}{\svgwidth}%
  \fi%
  \global\let\svgwidth\undefined%
  \global\let\svgscale\undefined%
  \makeatother%
  \begin{picture}(1,0.29268293)%
    \lineheight{1}%
    \setlength\tabcolsep{0pt}%
    \put(0,0){\includegraphics[width=\unitlength,page=1]{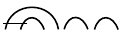}}%
  \end{picture}%
\endgroup%
}$,
    $J_4 Q(7)\cong S_{51^2}\oplus S_{41^3}\oplus S_{3^2 1}\oplus S_{321^2}\oplus S_{2^2 1^3}$ is generated by 
    $\centre{
\begingroup%
  \makeatletter%
  \providecommand\color[2][]{%
    \errmessage{(Inkscape) Color is used for the text in Inkscape, but the package 'color.sty' is not loaded}%
    \renewcommand\color[2][]{}%
  }%
  \providecommand\transparent[1]{%
    \errmessage{(Inkscape) Transparency is used (non-zero) for the text in Inkscape, but the package 'transparent.sty' is not loaded}%
    \renewcommand\transparent[1]{}%
  }%
  \providecommand\rotatebox[2]{#2}%
  \newcommand*\fsize{\dimexpr\f@size pt\relax}%
  \newcommand*\lineheight[1]{\fontsize{\fsize}{#1\fsize}\selectfont}%
  \ifx\svgwidth\undefined%
    \setlength{\unitlength}{58.11023622bp}%
    \ifx\svgscale\undefined%
      \relax%
    \else%
      \setlength{\unitlength}{\unitlength * \real{\svgscale}}%
    \fi%
  \else%
    \setlength{\unitlength}{\svgwidth}%
  \fi%
  \global\let\svgwidth\undefined%
  \global\let\svgscale\undefined%
  \makeatother%
  \begin{picture}(1,0.29268293)%
    \lineheight{1}%
    \setlength\tabcolsep{0pt}%
    \put(0,0){\includegraphics[width=\unitlength,page=1]{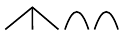}}%
  \end{picture}%
\endgroup%
}$,
    $J_4 Q(6)\cong S_{6}\oplus S_{51}\oplus (S_{42})^{\oplus 3}\oplus (S_{321})^{\oplus 2}\oplus (S_{2^3})^{\oplus 3}\oplus S_{2 1^4}$ is generated by 
    $\centre{
\begingroup%
  \makeatletter%
  \providecommand\color[2][]{%
    \errmessage{(Inkscape) Color is used for the text in Inkscape, but the package 'color.sty' is not loaded}%
    \renewcommand\color[2][]{}%
  }%
  \providecommand\transparent[1]{%
    \errmessage{(Inkscape) Transparency is used (non-zero) for the text in Inkscape, but the package 'transparent.sty' is not loaded}%
    \renewcommand\transparent[1]{}%
  }%
  \providecommand\rotatebox[2]{#2}%
  \newcommand*\fsize{\dimexpr\f@size pt\relax}%
  \newcommand*\lineheight[1]{\fontsize{\fsize}{#1\fsize}\selectfont}%
  \ifx\svgwidth\undefined%
    \setlength{\unitlength}{58.11023622bp}%
    \ifx\svgscale\undefined%
      \relax%
    \else%
      \setlength{\unitlength}{\unitlength * \real{\svgscale}}%
    \fi%
  \else%
    \setlength{\unitlength}{\svgwidth}%
  \fi%
  \global\let\svgwidth\undefined%
  \global\let\svgscale\undefined%
  \makeatother%
  \begin{picture}(1,0.29268293)%
    \lineheight{1}%
    \setlength\tabcolsep{0pt}%
    \put(0,0){\includegraphics[width=\unitlength,page=1]{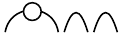}}%
  \end{picture}%
\endgroup%
}$,
    $\centre{
\begingroup%
  \makeatletter%
  \providecommand\color[2][]{%
    \errmessage{(Inkscape) Color is used for the text in Inkscape, but the package 'color.sty' is not loaded}%
    \renewcommand\color[2][]{}%
  }%
  \providecommand\transparent[1]{%
    \errmessage{(Inkscape) Transparency is used (non-zero) for the text in Inkscape, but the package 'transparent.sty' is not loaded}%
    \renewcommand\transparent[1]{}%
  }%
  \providecommand\rotatebox[2]{#2}%
  \newcommand*\fsize{\dimexpr\f@size pt\relax}%
  \newcommand*\lineheight[1]{\fontsize{\fsize}{#1\fsize}\selectfont}%
  \ifx\svgwidth\undefined%
    \setlength{\unitlength}{49.60629921bp}%
    \ifx\svgscale\undefined%
      \relax%
    \else%
      \setlength{\unitlength}{\unitlength * \real{\svgscale}}%
    \fi%
  \else%
    \setlength{\unitlength}{\svgwidth}%
  \fi%
  \global\let\svgwidth\undefined%
  \global\let\svgscale\undefined%
  \makeatother%
  \begin{picture}(1,0.34285714)%
    \lineheight{1}%
    \setlength\tabcolsep{0pt}%
    \put(0,0){\includegraphics[width=\unitlength,page=1]{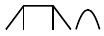}}%
  \end{picture}%
\endgroup%
}$ and 
    $\centre{
\begingroup%
  \makeatletter%
  \providecommand\color[2][]{%
    \errmessage{(Inkscape) Color is used for the text in Inkscape, but the package 'color.sty' is not loaded}%
    \renewcommand\color[2][]{}%
  }%
  \providecommand\transparent[1]{%
    \errmessage{(Inkscape) Transparency is used (non-zero) for the text in Inkscape, but the package 'transparent.sty' is not loaded}%
    \renewcommand\transparent[1]{}%
  }%
  \providecommand\rotatebox[2]{#2}%
  \newcommand*\fsize{\dimexpr\f@size pt\relax}%
  \newcommand*\lineheight[1]{\fontsize{\fsize}{#1\fsize}\selectfont}%
  \ifx\svgwidth\undefined%
    \setlength{\unitlength}{58.11023622bp}%
    \ifx\svgscale\undefined%
      \relax%
    \else%
      \setlength{\unitlength}{\unitlength * \real{\svgscale}}%
    \fi%
  \else%
    \setlength{\unitlength}{\svgwidth}%
  \fi%
  \global\let\svgwidth\undefined%
  \global\let\svgscale\undefined%
  \makeatother%
  \begin{picture}(1,0.29268293)%
    \lineheight{1}%
    \setlength\tabcolsep{0pt}%
    \put(0,0){\includegraphics[width=\unitlength,page=1]{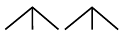}}%
  \end{picture}%
\endgroup%
}$,
    $J_4 Q(5)\cong (S_{3 1^2})^{\oplus 3} \oplus S_{2 1^3}^{\oplus 2}$ is generated by 
    $\centre{
\begingroup%
  \makeatletter%
  \providecommand\color[2][]{%
    \errmessage{(Inkscape) Color is used for the text in Inkscape, but the package 'color.sty' is not loaded}%
    \renewcommand\color[2][]{}%
  }%
  \providecommand\transparent[1]{%
    \errmessage{(Inkscape) Transparency is used (non-zero) for the text in Inkscape, but the package 'transparent.sty' is not loaded}%
    \renewcommand\transparent[1]{}%
  }%
  \providecommand\rotatebox[2]{#2}%
  \newcommand*\fsize{\dimexpr\f@size pt\relax}%
  \newcommand*\lineheight[1]{\fontsize{\fsize}{#1\fsize}\selectfont}%
  \ifx\svgwidth\undefined%
    \setlength{\unitlength}{43.93700787bp}%
    \ifx\svgscale\undefined%
      \relax%
    \else%
      \setlength{\unitlength}{\unitlength * \real{\svgscale}}%
    \fi%
  \else%
    \setlength{\unitlength}{\svgwidth}%
  \fi%
  \global\let\svgwidth\undefined%
  \global\let\svgscale\undefined%
  \makeatother%
  \begin{picture}(1,0.38709677)%
    \lineheight{1}%
    \setlength\tabcolsep{0pt}%
    \put(0,0){\includegraphics[width=\unitlength,page=1]{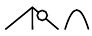}}%
  \end{picture}%
\endgroup%
}$,
    $\centre{
\begingroup%
  \makeatletter%
  \providecommand\color[2][]{%
    \errmessage{(Inkscape) Color is used for the text in Inkscape, but the package 'color.sty' is not loaded}%
    \renewcommand\color[2][]{}%
  }%
  \providecommand\transparent[1]{%
    \errmessage{(Inkscape) Transparency is used (non-zero) for the text in Inkscape, but the package 'transparent.sty' is not loaded}%
    \renewcommand\transparent[1]{}%
  }%
  \providecommand\rotatebox[2]{#2}%
  \newcommand*\fsize{\dimexpr\f@size pt\relax}%
  \newcommand*\lineheight[1]{\fontsize{\fsize}{#1\fsize}\selectfont}%
  \ifx\svgwidth\undefined%
    \setlength{\unitlength}{36.8503937bp}%
    \ifx\svgscale\undefined%
      \relax%
    \else%
      \setlength{\unitlength}{\unitlength * \real{\svgscale}}%
    \fi%
  \else%
    \setlength{\unitlength}{\svgwidth}%
  \fi%
  \global\let\svgwidth\undefined%
  \global\let\svgscale\undefined%
  \makeatother%
  \begin{picture}(1,0.46153846)%
    \lineheight{1}%
    \setlength\tabcolsep{0pt}%
    \put(0,0){\includegraphics[width=\unitlength,page=1]{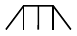}}%
  \end{picture}%
\endgroup%
}$ and 
    $\centre{
\begingroup%
  \makeatletter%
  \providecommand\color[2][]{%
    \errmessage{(Inkscape) Color is used for the text in Inkscape, but the package 'color.sty' is not loaded}%
    \renewcommand\color[2][]{}%
  }%
  \providecommand\transparent[1]{%
    \errmessage{(Inkscape) Transparency is used (non-zero) for the text in Inkscape, but the package 'transparent.sty' is not loaded}%
    \renewcommand\transparent[1]{}%
  }%
  \providecommand\rotatebox[2]{#2}%
  \newcommand*\fsize{\dimexpr\f@size pt\relax}%
  \newcommand*\lineheight[1]{\fontsize{\fsize}{#1\fsize}\selectfont}%
  \ifx\svgwidth\undefined%
    \setlength{\unitlength}{58.11023622bp}%
    \ifx\svgscale\undefined%
      \relax%
    \else%
      \setlength{\unitlength}{\unitlength * \real{\svgscale}}%
    \fi%
  \else%
    \setlength{\unitlength}{\svgwidth}%
  \fi%
  \global\let\svgwidth\undefined%
  \global\let\svgscale\undefined%
  \makeatother%
  \begin{picture}(1,0.29268293)%
    \lineheight{1}%
    \setlength\tabcolsep{0pt}%
    \put(0,0){\includegraphics[width=\unitlength,page=1]{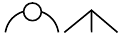}}%
  \end{picture}%
\endgroup%
}$,
    $J_4 Q(4)\cong (S_{4})^{\oplus 3} \oplus S_{3 1}\oplus (S_{2^2})^{\oplus 3}$ is generated by 
    $\centre{
\begingroup%
  \makeatletter%
  \providecommand\color[2][]{%
    \errmessage{(Inkscape) Color is used for the text in Inkscape, but the package 'color.sty' is not loaded}%
    \renewcommand\color[2][]{}%
  }%
  \providecommand\transparent[1]{%
    \errmessage{(Inkscape) Transparency is used (non-zero) for the text in Inkscape, but the package 'transparent.sty' is not loaded}%
    \renewcommand\transparent[1]{}%
  }%
  \providecommand\rotatebox[2]{#2}%
  \newcommand*\fsize{\dimexpr\f@size pt\relax}%
  \newcommand*\lineheight[1]{\fontsize{\fsize}{#1\fsize}\selectfont}%
  \ifx\svgwidth\undefined%
    \setlength{\unitlength}{36.8503937bp}%
    \ifx\svgscale\undefined%
      \relax%
    \else%
      \setlength{\unitlength}{\unitlength * \real{\svgscale}}%
    \fi%
  \else%
    \setlength{\unitlength}{\svgwidth}%
  \fi%
  \global\let\svgwidth\undefined%
  \global\let\svgscale\undefined%
  \makeatother%
  \begin{picture}(1,0.46153846)%
    \lineheight{1}%
    \setlength\tabcolsep{0pt}%
    \put(0,0){\includegraphics[width=\unitlength,page=1]{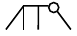}}%
  \end{picture}%
\endgroup%
}$,
    $\centre{
\begingroup%
  \makeatletter%
  \providecommand\color[2][]{%
    \errmessage{(Inkscape) Color is used for the text in Inkscape, but the package 'color.sty' is not loaded}%
    \renewcommand\color[2][]{}%
  }%
  \providecommand\transparent[1]{%
    \errmessage{(Inkscape) Transparency is used (non-zero) for the text in Inkscape, but the package 'transparent.sty' is not loaded}%
    \renewcommand\transparent[1]{}%
  }%
  \providecommand\rotatebox[2]{#2}%
  \newcommand*\fsize{\dimexpr\f@size pt\relax}%
  \newcommand*\lineheight[1]{\fontsize{\fsize}{#1\fsize}\selectfont}%
  \ifx\svgwidth\undefined%
    \setlength{\unitlength}{31.18110236bp}%
    \ifx\svgscale\undefined%
      \relax%
    \else%
      \setlength{\unitlength}{\unitlength * \real{\svgscale}}%
    \fi%
  \else%
    \setlength{\unitlength}{\svgwidth}%
  \fi%
  \global\let\svgwidth\undefined%
  \global\let\svgscale\undefined%
  \makeatother%
  \begin{picture}(1,0.63636364)%
    \lineheight{1}%
    \setlength\tabcolsep{0pt}%
    \put(0,0){\includegraphics[width=\unitlength,page=1]{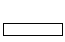}}%
    \put(0.26356409,0.12159543){\makebox(0,0)[lt]{\lineheight{1.25}\smash{\begin{tabular}[t]{l}\footnotesize{sym}\end{tabular}}}}%
    \put(0,0){\includegraphics[width=\unitlength,page=2]{J4Q42.pdf}}%
  \end{picture}%
\endgroup%
}$,
    $\centre{
\begingroup%
  \makeatletter%
  \providecommand\color[2][]{%
    \errmessage{(Inkscape) Color is used for the text in Inkscape, but the package 'color.sty' is not loaded}%
    \renewcommand\color[2][]{}%
  }%
  \providecommand\transparent[1]{%
    \errmessage{(Inkscape) Transparency is used (non-zero) for the text in Inkscape, but the package 'transparent.sty' is not loaded}%
    \renewcommand\transparent[1]{}%
  }%
  \providecommand\rotatebox[2]{#2}%
  \newcommand*\fsize{\dimexpr\f@size pt\relax}%
  \newcommand*\lineheight[1]{\fontsize{\fsize}{#1\fsize}\selectfont}%
  \ifx\svgwidth\undefined%
    \setlength{\unitlength}{42.51968504bp}%
    \ifx\svgscale\undefined%
      \relax%
    \else%
      \setlength{\unitlength}{\unitlength * \real{\svgscale}}%
    \fi%
  \else%
    \setlength{\unitlength}{\svgwidth}%
  \fi%
  \global\let\svgwidth\undefined%
  \global\let\svgscale\undefined%
  \makeatother%
  \begin{picture}(1,0.4)%
    \lineheight{1}%
    \setlength\tabcolsep{0pt}%
    \put(0,0){\includegraphics[width=\unitlength,page=1]{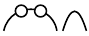}}%
  \end{picture}%
\endgroup%
}$ and 
    $\centre{
\begingroup%
  \makeatletter%
  \providecommand\color[2][]{%
    \errmessage{(Inkscape) Color is used for the text in Inkscape, but the package 'color.sty' is not loaded}%
    \renewcommand\color[2][]{}%
  }%
  \providecommand\transparent[1]{%
    \errmessage{(Inkscape) Transparency is used (non-zero) for the text in Inkscape, but the package 'transparent.sty' is not loaded}%
    \renewcommand\transparent[1]{}%
  }%
  \providecommand\rotatebox[2]{#2}%
  \newcommand*\fsize{\dimexpr\f@size pt\relax}%
  \newcommand*\lineheight[1]{\fontsize{\fsize}{#1\fsize}\selectfont}%
  \ifx\svgwidth\undefined%
    \setlength{\unitlength}{56.69291339bp}%
    \ifx\svgscale\undefined%
      \relax%
    \else%
      \setlength{\unitlength}{\unitlength * \real{\svgscale}}%
    \fi%
  \else%
    \setlength{\unitlength}{\svgwidth}%
  \fi%
  \global\let\svgwidth\undefined%
  \global\let\svgscale\undefined%
  \makeatother%
  \begin{picture}(1,0.3)%
    \lineheight{1}%
    \setlength\tabcolsep{0pt}%
    \put(0,0){\includegraphics[width=\unitlength,page=1]{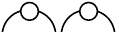}}%
  \end{picture}%
\endgroup%
}$,
    $J_4 Q(3)\cong S_{1^3}$ is generated by 
    $\centre{
\begingroup%
  \makeatletter%
  \providecommand\color[2][]{%
    \errmessage{(Inkscape) Color is used for the text in Inkscape, but the package 'color.sty' is not loaded}%
    \renewcommand\color[2][]{}%
  }%
  \providecommand\transparent[1]{%
    \errmessage{(Inkscape) Transparency is used (non-zero) for the text in Inkscape, but the package 'transparent.sty' is not loaded}%
    \renewcommand\transparent[1]{}%
  }%
  \providecommand\rotatebox[2]{#2}%
  \newcommand*\fsize{\dimexpr\f@size pt\relax}%
  \newcommand*\lineheight[1]{\fontsize{\fsize}{#1\fsize}\selectfont}%
  \ifx\svgwidth\undefined%
    \setlength{\unitlength}{31.18110236bp}%
    \ifx\svgscale\undefined%
      \relax%
    \else%
      \setlength{\unitlength}{\unitlength * \real{\svgscale}}%
    \fi%
  \else%
    \setlength{\unitlength}{\svgwidth}%
  \fi%
  \global\let\svgwidth\undefined%
  \global\let\svgscale\undefined%
  \makeatother%
  \begin{picture}(1,0.54545455)%
    \lineheight{1}%
    \setlength\tabcolsep{0pt}%
    \put(0,0){\includegraphics[width=\unitlength,page=1]{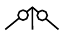}}%
  \end{picture}%
\endgroup%
}$,
    $J_4 Q(2)\cong S_{2}$ is generated by 
    $\centre{
\begingroup%
  \makeatletter%
  \providecommand\color[2][]{%
    \errmessage{(Inkscape) Color is used for the text in Inkscape, but the package 'color.sty' is not loaded}%
    \renewcommand\color[2][]{}%
  }%
  \providecommand\transparent[1]{%
    \errmessage{(Inkscape) Transparency is used (non-zero) for the text in Inkscape, but the package 'transparent.sty' is not loaded}%
    \renewcommand\transparent[1]{}%
  }%
  \providecommand\rotatebox[2]{#2}%
  \newcommand*\fsize{\dimexpr\f@size pt\relax}%
  \newcommand*\lineheight[1]{\fontsize{\fsize}{#1\fsize}\selectfont}%
  \ifx\svgwidth\undefined%
    \setlength{\unitlength}{31.18110236bp}%
    \ifx\svgscale\undefined%
      \relax%
    \else%
      \setlength{\unitlength}{\unitlength * \real{\svgscale}}%
    \fi%
  \else%
    \setlength{\unitlength}{\svgwidth}%
  \fi%
  \global\let\svgwidth\undefined%
  \global\let\svgscale\undefined%
  \makeatother%
  \begin{picture}(1,0.54545455)%
    \lineheight{1}%
    \setlength\tabcolsep{0pt}%
    \put(0,0){\includegraphics[width=\unitlength,page=1]{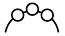}}%
  \end{picture}%
\endgroup%
}$,
    and $J_4 Q(n)=0$ unless $2\le n\le 8$.
    This can be verified by the computation of the representation structure of connected open Jacobi diagrams by Bar-Natan \cite{Bar-Natan}.

    For $t=1$, the chain group $C^1(A_4)_r$ is $C^1(A_4)_2\cong \k$ and $C^1(A_4)_r\cong 0$ for $r\neq 2$.
    Therefore, we have
     \begin{gather}\label{Tor1A4}
        \Tor_r^{\catLie}(S_{1}[1]^{\vee},\beta(A_4))\cong
        \begin{cases}
            \k & (r=2)\\
            0 & (\text{otherwise}).
        \end{cases}
    \end{gather}

    For $t=2$, the chain complex $C^2(A_4)_{\bullet}$ is
    \begin{gather*}
        \cdots\to 0\to \k\xrightarrow{d^2_6} \k^{\oplus 2}\xrightarrow{d^2_5} \k^{\oplus 2}\xrightarrow{d^2_4} \k^{\oplus 4}\xrightarrow{d^2_3} \k^{\oplus 3}\xrightarrow{d^2_2} \k\to 0,
    \end{gather*}
    where
    \begin{gather*}
        d^2_6=\begin{pmatrix}0\\2\end{pmatrix}, \quad
        d^2_5= \begin{pmatrix}-1&0\\-1/10&0
        \end{pmatrix},\quad
        d^2_4= \begin{pmatrix}0&0\\-1/10&1\\0&0\\0&0\end{pmatrix},\\
        d^2_3=\begin{pmatrix}0&0&1/3&1/3\\0&0&1/3&0\\0&0&0&1/3\end{pmatrix},\quad
        d^2_2=\begin{pmatrix}2&-2&-2\end{pmatrix}
    \end{gather*}
    with respect to the bases $\mathfrak{C}^2_r$ of $C^2(A_4)_r$ with $1\le r\le 6$.
    Here, we have
    \begin{gather*}
    \begin{split}
        \mathfrak{C}^2_6&=\{\centre{
\begingroup%
  \makeatletter%
  \providecommand\color[2][]{%
    \errmessage{(Inkscape) Color is used for the text in Inkscape, but the package 'color.sty' is not loaded}%
    \renewcommand\color[2][]{}%
  }%
  \providecommand\transparent[1]{%
    \errmessage{(Inkscape) Transparency is used (non-zero) for the text in Inkscape, but the package 'transparent.sty' is not loaded}%
    \renewcommand\transparent[1]{}%
  }%
  \providecommand\rotatebox[2]{#2}%
  \newcommand*\fsize{\dimexpr\f@size pt\relax}%
  \newcommand*\lineheight[1]{\fontsize{\fsize}{#1\fsize}\selectfont}%
  \ifx\svgwidth\undefined%
    \setlength{\unitlength}{51.02362205bp}%
    \ifx\svgscale\undefined%
      \relax%
    \else%
      \setlength{\unitlength}{\unitlength * \real{\svgscale}}%
    \fi%
  \else%
    \setlength{\unitlength}{\svgwidth}%
  \fi%
  \global\let\svgwidth\undefined%
  \global\let\svgscale\undefined%
  \makeatother%
  \begin{picture}(1,0.33333333)%
    \lineheight{1}%
    \setlength\tabcolsep{0pt}%
    \put(0,0){\includegraphics[width=\unitlength,page=1]{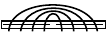}}%
  \end{picture}%
\endgroup%
}\},\\
        \mathfrak{C}^2_5&=\{\centre{
\begingroup%
  \makeatletter%
  \providecommand\color[2][]{%
    \errmessage{(Inkscape) Color is used for the text in Inkscape, but the package 'color.sty' is not loaded}%
    \renewcommand\color[2][]{}%
  }%
  \providecommand\transparent[1]{%
    \errmessage{(Inkscape) Transparency is used (non-zero) for the text in Inkscape, but the package 'transparent.sty' is not loaded}%
    \renewcommand\transparent[1]{}%
  }%
  \providecommand\rotatebox[2]{#2}%
  \newcommand*\fsize{\dimexpr\f@size pt\relax}%
  \newcommand*\lineheight[1]{\fontsize{\fsize}{#1\fsize}\selectfont}%
  \ifx\svgwidth\undefined%
    \setlength{\unitlength}{45.35433071bp}%
    \ifx\svgscale\undefined%
      \relax%
    \else%
      \setlength{\unitlength}{\unitlength * \real{\svgscale}}%
    \fi%
  \else%
    \setlength{\unitlength}{\svgwidth}%
  \fi%
  \global\let\svgwidth\undefined%
  \global\let\svgscale\undefined%
  \makeatother%
  \begin{picture}(1,0.375)%
    \lineheight{1}%
    \setlength\tabcolsep{0pt}%
    \put(0,0){\includegraphics[width=\unitlength,page=1]{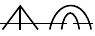}}%
  \end{picture}%
\endgroup%
}, \centre{
\begingroup%
  \makeatletter%
  \providecommand\color[2][]{%
    \errmessage{(Inkscape) Color is used for the text in Inkscape, but the package 'color.sty' is not loaded}%
    \renewcommand\color[2][]{}%
  }%
  \providecommand\transparent[1]{%
    \errmessage{(Inkscape) Transparency is used (non-zero) for the text in Inkscape, but the package 'transparent.sty' is not loaded}%
    \renewcommand\transparent[1]{}%
  }%
  \providecommand\rotatebox[2]{#2}%
  \newcommand*\fsize{\dimexpr\f@size pt\relax}%
  \newcommand*\lineheight[1]{\fontsize{\fsize}{#1\fsize}\selectfont}%
  \ifx\svgwidth\undefined%
    \setlength{\unitlength}{45.35433071bp}%
    \ifx\svgscale\undefined%
      \relax%
    \else%
      \setlength{\unitlength}{\unitlength * \real{\svgscale}}%
    \fi%
  \else%
    \setlength{\unitlength}{\svgwidth}%
  \fi%
  \global\let\svgwidth\undefined%
  \global\let\svgscale\undefined%
  \makeatother%
  \begin{picture}(1,0.375)%
    \lineheight{1}%
    \setlength\tabcolsep{0pt}%
    \put(0,0){\includegraphics[width=\unitlength,page=1]{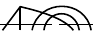}}%
  \end{picture}%
\endgroup%
}\},\\
        \mathfrak{C}^2_4&=\{\centre{
\begingroup%
  \makeatletter%
  \providecommand\color[2][]{%
    \errmessage{(Inkscape) Color is used for the text in Inkscape, but the package 'color.sty' is not loaded}%
    \renewcommand\color[2][]{}%
  }%
  \providecommand\transparent[1]{%
    \errmessage{(Inkscape) Transparency is used (non-zero) for the text in Inkscape, but the package 'transparent.sty' is not loaded}%
    \renewcommand\transparent[1]{}%
  }%
  \providecommand\rotatebox[2]{#2}%
  \newcommand*\fsize{\dimexpr\f@size pt\relax}%
  \newcommand*\lineheight[1]{\fontsize{\fsize}{#1\fsize}\selectfont}%
  \ifx\svgwidth\undefined%
    \setlength{\unitlength}{39.68503937bp}%
    \ifx\svgscale\undefined%
      \relax%
    \else%
      \setlength{\unitlength}{\unitlength * \real{\svgscale}}%
    \fi%
  \else%
    \setlength{\unitlength}{\svgwidth}%
  \fi%
  \global\let\svgwidth\undefined%
  \global\let\svgscale\undefined%
  \makeatother%
  \begin{picture}(1,0.42857143)%
    \lineheight{1}%
    \setlength\tabcolsep{0pt}%
    \put(0,0){\includegraphics[width=\unitlength,page=1]{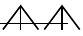}}%
  \end{picture}%
\endgroup%
}, \centre{
\begingroup%
  \makeatletter%
  \providecommand\color[2][]{%
    \errmessage{(Inkscape) Color is used for the text in Inkscape, but the package 'color.sty' is not loaded}%
    \renewcommand\color[2][]{}%
  }%
  \providecommand\transparent[1]{%
    \errmessage{(Inkscape) Transparency is used (non-zero) for the text in Inkscape, but the package 'transparent.sty' is not loaded}%
    \renewcommand\transparent[1]{}%
  }%
  \providecommand\rotatebox[2]{#2}%
  \newcommand*\fsize{\dimexpr\f@size pt\relax}%
  \newcommand*\lineheight[1]{\fontsize{\fsize}{#1\fsize}\selectfont}%
  \ifx\svgwidth\undefined%
    \setlength{\unitlength}{39.68503937bp}%
    \ifx\svgscale\undefined%
      \relax%
    \else%
      \setlength{\unitlength}{\unitlength * \real{\svgscale}}%
    \fi%
  \else%
    \setlength{\unitlength}{\svgwidth}%
  \fi%
  \global\let\svgwidth\undefined%
  \global\let\svgscale\undefined%
  \makeatother%
  \begin{picture}(1,0.42857143)%
    \lineheight{1}%
    \setlength\tabcolsep{0pt}%
    \put(0,0){\includegraphics[width=\unitlength,page=1]{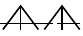}}%
  \end{picture}%
\endgroup%
}\},\\
        \mathfrak{C}^2_3&=\{\centre{
\begingroup%
  \makeatletter%
  \providecommand\color[2][]{%
    \errmessage{(Inkscape) Color is used for the text in Inkscape, but the package 'color.sty' is not loaded}%
    \renewcommand\color[2][]{}%
  }%
  \providecommand\transparent[1]{%
    \errmessage{(Inkscape) Transparency is used (non-zero) for the text in Inkscape, but the package 'transparent.sty' is not loaded}%
    \renewcommand\transparent[1]{}%
  }%
  \providecommand\rotatebox[2]{#2}%
  \newcommand*\fsize{\dimexpr\f@size pt\relax}%
  \newcommand*\lineheight[1]{\fontsize{\fsize}{#1\fsize}\selectfont}%
  \ifx\svgwidth\undefined%
    \setlength{\unitlength}{35.43307087bp}%
    \ifx\svgscale\undefined%
      \relax%
    \else%
      \setlength{\unitlength}{\unitlength * \real{\svgscale}}%
    \fi%
  \else%
    \setlength{\unitlength}{\svgwidth}%
  \fi%
  \global\let\svgwidth\undefined%
  \global\let\svgscale\undefined%
  \makeatother%
  \begin{picture}(1,0.48)%
    \lineheight{1}%
    \setlength\tabcolsep{0pt}%
    \put(0,0){\includegraphics[width=\unitlength,page=1]{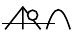}}%
  \end{picture}%
\endgroup%
}, \centre{
\begingroup%
  \makeatletter%
  \providecommand\color[2][]{%
    \errmessage{(Inkscape) Color is used for the text in Inkscape, but the package 'color.sty' is not loaded}%
    \renewcommand\color[2][]{}%
  }%
  \providecommand\transparent[1]{%
    \errmessage{(Inkscape) Transparency is used (non-zero) for the text in Inkscape, but the package 'transparent.sty' is not loaded}%
    \renewcommand\transparent[1]{}%
  }%
  \providecommand\rotatebox[2]{#2}%
  \newcommand*\fsize{\dimexpr\f@size pt\relax}%
  \newcommand*\lineheight[1]{\fontsize{\fsize}{#1\fsize}\selectfont}%
  \ifx\svgwidth\undefined%
    \setlength{\unitlength}{35.43307087bp}%
    \ifx\svgscale\undefined%
      \relax%
    \else%
      \setlength{\unitlength}{\unitlength * \real{\svgscale}}%
    \fi%
  \else%
    \setlength{\unitlength}{\svgwidth}%
  \fi%
  \global\let\svgwidth\undefined%
  \global\let\svgscale\undefined%
  \makeatother%
  \begin{picture}(1,0.48)%
    \lineheight{1}%
    \setlength\tabcolsep{0pt}%
    \put(0,0){\includegraphics[width=\unitlength,page=1]{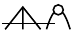}}%
  \end{picture}%
\endgroup%
},\centre{
\begingroup%
  \makeatletter%
  \providecommand\color[2][]{%
    \errmessage{(Inkscape) Color is used for the text in Inkscape, but the package 'color.sty' is not loaded}%
    \renewcommand\color[2][]{}%
  }%
  \providecommand\transparent[1]{%
    \errmessage{(Inkscape) Transparency is used (non-zero) for the text in Inkscape, but the package 'transparent.sty' is not loaded}%
    \renewcommand\transparent[1]{}%
  }%
  \providecommand\rotatebox[2]{#2}%
  \newcommand*\fsize{\dimexpr\f@size pt\relax}%
  \newcommand*\lineheight[1]{\fontsize{\fsize}{#1\fsize}\selectfont}%
  \ifx\svgwidth\undefined%
    \setlength{\unitlength}{34.01574803bp}%
    \ifx\svgscale\undefined%
      \relax%
    \else%
      \setlength{\unitlength}{\unitlength * \real{\svgscale}}%
    \fi%
  \else%
    \setlength{\unitlength}{\svgwidth}%
  \fi%
  \global\let\svgwidth\undefined%
  \global\let\svgscale\undefined%
  \makeatother%
  \begin{picture}(1,0.5)%
    \lineheight{1}%
    \setlength\tabcolsep{0pt}%
    \put(0,0){\includegraphics[width=\unitlength,page=1]{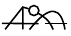}}%
  \end{picture}%
\endgroup%
}, \centre{
\begingroup%
  \makeatletter%
  \providecommand\color[2][]{%
    \errmessage{(Inkscape) Color is used for the text in Inkscape, but the package 'color.sty' is not loaded}%
    \renewcommand\color[2][]{}%
  }%
  \providecommand\transparent[1]{%
    \errmessage{(Inkscape) Transparency is used (non-zero) for the text in Inkscape, but the package 'transparent.sty' is not loaded}%
    \renewcommand\transparent[1]{}%
  }%
  \providecommand\rotatebox[2]{#2}%
  \newcommand*\fsize{\dimexpr\f@size pt\relax}%
  \newcommand*\lineheight[1]{\fontsize{\fsize}{#1\fsize}\selectfont}%
  \ifx\svgwidth\undefined%
    \setlength{\unitlength}{35.43307087bp}%
    \ifx\svgscale\undefined%
      \relax%
    \else%
      \setlength{\unitlength}{\unitlength * \real{\svgscale}}%
    \fi%
  \else%
    \setlength{\unitlength}{\svgwidth}%
  \fi%
  \global\let\svgwidth\undefined%
  \global\let\svgscale\undefined%
  \makeatother%
  \begin{picture}(1,0.48)%
    \lineheight{1}%
    \setlength\tabcolsep{0pt}%
    \put(0,0){\includegraphics[width=\unitlength,page=1]{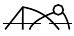}}%
  \end{picture}%
\endgroup%
}\},\\
        \mathfrak{C}^2_2&=\{\centre{}, \centre{
\begingroup%
  \makeatletter%
  \providecommand\color[2][]{%
    \errmessage{(Inkscape) Color is used for the text in Inkscape, but the package 'color.sty' is not loaded}%
    \renewcommand\color[2][]{}%
  }%
  \providecommand\transparent[1]{%
    \errmessage{(Inkscape) Transparency is used (non-zero) for the text in Inkscape, but the package 'transparent.sty' is not loaded}%
    \renewcommand\transparent[1]{}%
  }%
  \providecommand\rotatebox[2]{#2}%
  \newcommand*\fsize{\dimexpr\f@size pt\relax}%
  \newcommand*\lineheight[1]{\fontsize{\fsize}{#1\fsize}\selectfont}%
  \ifx\svgwidth\undefined%
    \setlength{\unitlength}{42.51968504bp}%
    \ifx\svgscale\undefined%
      \relax%
    \else%
      \setlength{\unitlength}{\unitlength * \real{\svgscale}}%
    \fi%
  \else%
    \setlength{\unitlength}{\svgwidth}%
  \fi%
  \global\let\svgwidth\undefined%
  \global\let\svgscale\undefined%
  \makeatother%
  \begin{picture}(1,0.4)%
    \lineheight{1}%
    \setlength\tabcolsep{0pt}%
    \put(0,0){\includegraphics[width=\unitlength,page=1]{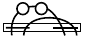}}%
  \end{picture}%
\endgroup%
}, \centre{
\begingroup%
  \makeatletter%
  \providecommand\color[2][]{%
    \errmessage{(Inkscape) Color is used for the text in Inkscape, but the package 'color.sty' is not loaded}%
    \renewcommand\color[2][]{}%
  }%
  \providecommand\transparent[1]{%
    \errmessage{(Inkscape) Transparency is used (non-zero) for the text in Inkscape, but the package 'transparent.sty' is not loaded}%
    \renewcommand\transparent[1]{}%
  }%
  \providecommand\rotatebox[2]{#2}%
  \newcommand*\fsize{\dimexpr\f@size pt\relax}%
  \newcommand*\lineheight[1]{\fontsize{\fsize}{#1\fsize}\selectfont}%
  \ifx\svgwidth\undefined%
    \setlength{\unitlength}{42.51968504bp}%
    \ifx\svgscale\undefined%
      \relax%
    \else%
      \setlength{\unitlength}{\unitlength * \real{\svgscale}}%
    \fi%
  \else%
    \setlength{\unitlength}{\svgwidth}%
  \fi%
  \global\let\svgwidth\undefined%
  \global\let\svgscale\undefined%
  \makeatother%
  \begin{picture}(1,0.4)%
    \lineheight{1}%
    \setlength\tabcolsep{0pt}%
    \put(0,0){\includegraphics[width=\unitlength,page=1]{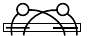}}%
  \end{picture}%
\endgroup%
}\},\\
        \mathfrak{C}^2_1&=\{\centre{}\}.
    \end{split}
    \end{gather*}
    Therefore, we have
     \begin{gather}\label{Tor2A4}
         \Tor_r^{\catLie}(S_{1^2}[2]^{\vee},\beta(A_4))\cong \begin{cases}
             \k & (r=3)\\
             0 & (\text{otherwise}).
         \end{cases}
    \end{gather}

     For $t=3$, the chain complex $C^3(A_4)_{\bullet}$ is
    \begin{gather*}
        \cdots\to 0\to \k^{\oplus 3}\xrightarrow{d^3_5} \k^{\oplus 10}\xrightarrow{d^3_4} \k^{\oplus 8}\xrightarrow{d^3_3} \k^{\oplus 4}\xrightarrow{d^3_2} \k^{\oplus 3}\xrightarrow{d^3_1} \k,
    \end{gather*}
    where
    \begin{gather*} 
    \begin{split}
        d^3_5&= \begin{pmatrix}
            0&0&0\\
            0&0&0\\
            1&0&0\\
            0&2&0\\
            1/2&0&0\\
            1/2&0&1\\
            0&0&0 \\
            0&0&-2/3\\
            0&1/3&0\\
            0&-2/3&4/3
        \end{pmatrix},\\
        d^3_4&= \begin{pmatrix}
            -1/10&1&0&0&0&0&0&0&0&0\\
            0&0&0&1/6&0&0&0&0&-1&0\\
            0&0&1/6&0&-1/3&0&0&0&0&0\\
            0&0&-1/6&0&1/3&0&0&0&0&0\\
            0&0&-1/6&-1/3&-1/3&2/3&0&-1&0&-1\\
            0&0&0&0&0&0&-2&0&0&0\\
            0&0&1/6&0&1/3&-2/3&0&-1&0&0\\
            0&0&0&1/6&0&0&0&0&-1&0
        \end{pmatrix},\\
        d^3_3&=\begin{pmatrix}
            0&0&1&1&0&0&0&0\\
            0&1&0&0&0&0&0&-1\\
            0&0&1/3&1/3&0&0&0&0\\
            0&1/3&0&0&0&0&0&-1/3
        \end{pmatrix},\\
        d^3_2&=\begin{pmatrix}
            -1/3&-1/3&1&1\\
            -1/3&0&1&0\\
            0&-1/3&0&1
        \end{pmatrix},\quad
        d^3_1= \begin{pmatrix}
            1&-1&-1
        \end{pmatrix}
    \end{split}
    \end{gather*}
    with respect to the bases $\mathfrak{C}^3_r$ of $C^3(A_4)_r$ with $0\le r\le 5$.
    Here, we have
    \begin{gather*}
    \begin{split}
        \mathfrak{C}^3_5&=\{\centre{
\begingroup%
  \makeatletter%
  \providecommand\color[2][]{%
    \errmessage{(Inkscape) Color is used for the text in Inkscape, but the package 'color.sty' is not loaded}%
    \renewcommand\color[2][]{}%
  }%
  \providecommand\transparent[1]{%
    \errmessage{(Inkscape) Transparency is used (non-zero) for the text in Inkscape, but the package 'transparent.sty' is not loaded}%
    \renewcommand\transparent[1]{}%
  }%
  \providecommand\rotatebox[2]{#2}%
  \newcommand*\fsize{\dimexpr\f@size pt\relax}%
  \newcommand*\lineheight[1]{\fontsize{\fsize}{#1\fsize}\selectfont}%
  \ifx\svgwidth\undefined%
    \setlength{\unitlength}{51.02362205bp}%
    \ifx\svgscale\undefined%
      \relax%
    \else%
      \setlength{\unitlength}{\unitlength * \real{\svgscale}}%
    \fi%
  \else%
    \setlength{\unitlength}{\svgwidth}%
  \fi%
  \global\let\svgwidth\undefined%
  \global\let\svgscale\undefined%
  \makeatother%
  \begin{picture}(1,0.33333333)%
    \lineheight{1}%
    \setlength\tabcolsep{0pt}%
    \put(0,0){\includegraphics[width=\unitlength,page=1]{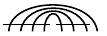}}%
  \end{picture}%
\endgroup%
}, \centre{
\begingroup%
  \makeatletter%
  \providecommand\color[2][]{%
    \errmessage{(Inkscape) Color is used for the text in Inkscape, but the package 'color.sty' is not loaded}%
    \renewcommand\color[2][]{}%
  }%
  \providecommand\transparent[1]{%
    \errmessage{(Inkscape) Transparency is used (non-zero) for the text in Inkscape, but the package 'transparent.sty' is not loaded}%
    \renewcommand\transparent[1]{}%
  }%
  \providecommand\rotatebox[2]{#2}%
  \newcommand*\fsize{\dimexpr\f@size pt\relax}%
  \newcommand*\lineheight[1]{\fontsize{\fsize}{#1\fsize}\selectfont}%
  \ifx\svgwidth\undefined%
    \setlength{\unitlength}{51.02362205bp}%
    \ifx\svgscale\undefined%
      \relax%
    \else%
      \setlength{\unitlength}{\unitlength * \real{\svgscale}}%
    \fi%
  \else%
    \setlength{\unitlength}{\svgwidth}%
  \fi%
  \global\let\svgwidth\undefined%
  \global\let\svgscale\undefined%
  \makeatother%
  \begin{picture}(1,0.33333333)%
    \lineheight{1}%
    \setlength\tabcolsep{0pt}%
    \put(0,0){\includegraphics[width=\unitlength,page=1]{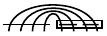}}%
  \end{picture}%
\endgroup%
}, \centre{
\begingroup%
  \makeatletter%
  \providecommand\color[2][]{%
    \errmessage{(Inkscape) Color is used for the text in Inkscape, but the package 'color.sty' is not loaded}%
    \renewcommand\color[2][]{}%
  }%
  \providecommand\transparent[1]{%
    \errmessage{(Inkscape) Transparency is used (non-zero) for the text in Inkscape, but the package 'transparent.sty' is not loaded}%
    \renewcommand\transparent[1]{}%
  }%
  \providecommand\rotatebox[2]{#2}%
  \newcommand*\fsize{\dimexpr\f@size pt\relax}%
  \newcommand*\lineheight[1]{\fontsize{\fsize}{#1\fsize}\selectfont}%
  \ifx\svgwidth\undefined%
    \setlength{\unitlength}{51.02362205bp}%
    \ifx\svgscale\undefined%
      \relax%
    \else%
      \setlength{\unitlength}{\unitlength * \real{\svgscale}}%
    \fi%
  \else%
    \setlength{\unitlength}{\svgwidth}%
  \fi%
  \global\let\svgwidth\undefined%
  \global\let\svgscale\undefined%
  \makeatother%
  \begin{picture}(1,0.33333333)%
    \lineheight{1}%
    \setlength\tabcolsep{0pt}%
    \put(0,0){\includegraphics[width=\unitlength,page=1]{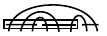}}%
  \end{picture}%
\endgroup%
}\},\\
        \mathfrak{C}^3_4&=\{\centre{
\begingroup%
  \makeatletter%
  \providecommand\color[2][]{%
    \errmessage{(Inkscape) Color is used for the text in Inkscape, but the package 'color.sty' is not loaded}%
    \renewcommand\color[2][]{}%
  }%
  \providecommand\transparent[1]{%
    \errmessage{(Inkscape) Transparency is used (non-zero) for the text in Inkscape, but the package 'transparent.sty' is not loaded}%
    \renewcommand\transparent[1]{}%
  }%
  \providecommand\rotatebox[2]{#2}%
  \newcommand*\fsize{\dimexpr\f@size pt\relax}%
  \newcommand*\lineheight[1]{\fontsize{\fsize}{#1\fsize}\selectfont}%
  \ifx\svgwidth\undefined%
    \setlength{\unitlength}{45.35433071bp}%
    \ifx\svgscale\undefined%
      \relax%
    \else%
      \setlength{\unitlength}{\unitlength * \real{\svgscale}}%
    \fi%
  \else%
    \setlength{\unitlength}{\svgwidth}%
  \fi%
  \global\let\svgwidth\undefined%
  \global\let\svgscale\undefined%
  \makeatother%
  \begin{picture}(1,0.375)%
    \lineheight{1}%
    \setlength\tabcolsep{0pt}%
    \put(0,0){\includegraphics[width=\unitlength,page=1]{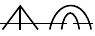}}%
  \end{picture}%
\endgroup%
},
        \centre{
\begingroup%
  \makeatletter%
  \providecommand\color[2][]{%
    \errmessage{(Inkscape) Color is used for the text in Inkscape, but the package 'color.sty' is not loaded}%
    \renewcommand\color[2][]{}%
  }%
  \providecommand\transparent[1]{%
    \errmessage{(Inkscape) Transparency is used (non-zero) for the text in Inkscape, but the package 'transparent.sty' is not loaded}%
    \renewcommand\transparent[1]{}%
  }%
  \providecommand\rotatebox[2]{#2}%
  \newcommand*\fsize{\dimexpr\f@size pt\relax}%
  \newcommand*\lineheight[1]{\fontsize{\fsize}{#1\fsize}\selectfont}%
  \ifx\svgwidth\undefined%
    \setlength{\unitlength}{45.35433071bp}%
    \ifx\svgscale\undefined%
      \relax%
    \else%
      \setlength{\unitlength}{\unitlength * \real{\svgscale}}%
    \fi%
  \else%
    \setlength{\unitlength}{\svgwidth}%
  \fi%
  \global\let\svgwidth\undefined%
  \global\let\svgscale\undefined%
  \makeatother%
  \begin{picture}(1,0.375)%
    \lineheight{1}%
    \setlength\tabcolsep{0pt}%
    \put(0,0){\includegraphics[width=\unitlength,page=1]{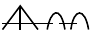}}%
  \end{picture}%
\endgroup%
},
        \centre{
\begingroup%
  \makeatletter%
  \providecommand\color[2][]{%
    \errmessage{(Inkscape) Color is used for the text in Inkscape, but the package 'color.sty' is not loaded}%
    \renewcommand\color[2][]{}%
  }%
  \providecommand\transparent[1]{%
    \errmessage{(Inkscape) Transparency is used (non-zero) for the text in Inkscape, but the package 'transparent.sty' is not loaded}%
    \renewcommand\transparent[1]{}%
  }%
  \providecommand\rotatebox[2]{#2}%
  \newcommand*\fsize{\dimexpr\f@size pt\relax}%
  \newcommand*\lineheight[1]{\fontsize{\fsize}{#1\fsize}\selectfont}%
  \ifx\svgwidth\undefined%
    \setlength{\unitlength}{45.35433071bp}%
    \ifx\svgscale\undefined%
      \relax%
    \else%
      \setlength{\unitlength}{\unitlength * \real{\svgscale}}%
    \fi%
  \else%
    \setlength{\unitlength}{\svgwidth}%
  \fi%
  \global\let\svgwidth\undefined%
  \global\let\svgscale\undefined%
  \makeatother%
  \begin{picture}(1,0.375)%
    \lineheight{1}%
    \setlength\tabcolsep{0pt}%
    \put(0,0){\includegraphics[width=\unitlength,page=1]{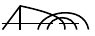}}%
  \end{picture}%
\endgroup%
},
        \centre{
\begingroup%
  \makeatletter%
  \providecommand\color[2][]{%
    \errmessage{(Inkscape) Color is used for the text in Inkscape, but the package 'color.sty' is not loaded}%
    \renewcommand\color[2][]{}%
  }%
  \providecommand\transparent[1]{%
    \errmessage{(Inkscape) Transparency is used (non-zero) for the text in Inkscape, but the package 'transparent.sty' is not loaded}%
    \renewcommand\transparent[1]{}%
  }%
  \providecommand\rotatebox[2]{#2}%
  \newcommand*\fsize{\dimexpr\f@size pt\relax}%
  \newcommand*\lineheight[1]{\fontsize{\fsize}{#1\fsize}\selectfont}%
  \ifx\svgwidth\undefined%
    \setlength{\unitlength}{45.35433071bp}%
    \ifx\svgscale\undefined%
      \relax%
    \else%
      \setlength{\unitlength}{\unitlength * \real{\svgscale}}%
    \fi%
  \else%
    \setlength{\unitlength}{\svgwidth}%
  \fi%
  \global\let\svgwidth\undefined%
  \global\let\svgscale\undefined%
  \makeatother%
  \begin{picture}(1,0.375)%
    \lineheight{1}%
    \setlength\tabcolsep{0pt}%
    \put(0,0){\includegraphics[width=\unitlength,page=1]{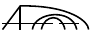}}%
  \end{picture}%
\endgroup%
},
        \centre{
\begingroup%
  \makeatletter%
  \providecommand\color[2][]{%
    \errmessage{(Inkscape) Color is used for the text in Inkscape, but the package 'color.sty' is not loaded}%
    \renewcommand\color[2][]{}%
  }%
  \providecommand\transparent[1]{%
    \errmessage{(Inkscape) Transparency is used (non-zero) for the text in Inkscape, but the package 'transparent.sty' is not loaded}%
    \renewcommand\transparent[1]{}%
  }%
  \providecommand\rotatebox[2]{#2}%
  \newcommand*\fsize{\dimexpr\f@size pt\relax}%
  \newcommand*\lineheight[1]{\fontsize{\fsize}{#1\fsize}\selectfont}%
  \ifx\svgwidth\undefined%
    \setlength{\unitlength}{45.35433071bp}%
    \ifx\svgscale\undefined%
      \relax%
    \else%
      \setlength{\unitlength}{\unitlength * \real{\svgscale}}%
    \fi%
  \else%
    \setlength{\unitlength}{\svgwidth}%
  \fi%
  \global\let\svgwidth\undefined%
  \global\let\svgscale\undefined%
  \makeatother%
  \begin{picture}(1,0.375)%
    \lineheight{1}%
    \setlength\tabcolsep{0pt}%
    \put(0,0){\includegraphics[width=\unitlength,page=1]{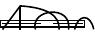}}%
  \end{picture}%
\endgroup%
},\\
        &\quad\;\;\;
        \centre{
\begingroup%
  \makeatletter%
  \providecommand\color[2][]{%
    \errmessage{(Inkscape) Color is used for the text in Inkscape, but the package 'color.sty' is not loaded}%
    \renewcommand\color[2][]{}%
  }%
  \providecommand\transparent[1]{%
    \errmessage{(Inkscape) Transparency is used (non-zero) for the text in Inkscape, but the package 'transparent.sty' is not loaded}%
    \renewcommand\transparent[1]{}%
  }%
  \providecommand\rotatebox[2]{#2}%
  \newcommand*\fsize{\dimexpr\f@size pt\relax}%
  \newcommand*\lineheight[1]{\fontsize{\fsize}{#1\fsize}\selectfont}%
  \ifx\svgwidth\undefined%
    \setlength{\unitlength}{45.35433071bp}%
    \ifx\svgscale\undefined%
      \relax%
    \else%
      \setlength{\unitlength}{\unitlength * \real{\svgscale}}%
    \fi%
  \else%
    \setlength{\unitlength}{\svgwidth}%
  \fi%
  \global\let\svgwidth\undefined%
  \global\let\svgscale\undefined%
  \makeatother%
  \begin{picture}(1,0.375)%
    \lineheight{1}%
    \setlength\tabcolsep{0pt}%
    \put(0,0){\includegraphics[width=\unitlength,page=1]{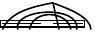}}%
  \end{picture}%
\endgroup%
},
        \centre{
\begingroup%
  \makeatletter%
  \providecommand\color[2][]{%
    \errmessage{(Inkscape) Color is used for the text in Inkscape, but the package 'color.sty' is not loaded}%
    \renewcommand\color[2][]{}%
  }%
  \providecommand\transparent[1]{%
    \errmessage{(Inkscape) Transparency is used (non-zero) for the text in Inkscape, but the package 'transparent.sty' is not loaded}%
    \renewcommand\transparent[1]{}%
  }%
  \providecommand\rotatebox[2]{#2}%
  \newcommand*\fsize{\dimexpr\f@size pt\relax}%
  \newcommand*\lineheight[1]{\fontsize{\fsize}{#1\fsize}\selectfont}%
  \ifx\svgwidth\undefined%
    \setlength{\unitlength}{45.35433071bp}%
    \ifx\svgscale\undefined%
      \relax%
    \else%
      \setlength{\unitlength}{\unitlength * \real{\svgscale}}%
    \fi%
  \else%
    \setlength{\unitlength}{\svgwidth}%
  \fi%
  \global\let\svgwidth\undefined%
  \global\let\svgscale\undefined%
  \makeatother%
  \begin{picture}(1,0.375)%
    \lineheight{1}%
    \setlength\tabcolsep{0pt}%
    \put(0,0){\includegraphics[width=\unitlength,page=1]{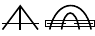}}%
  \end{picture}%
\endgroup%
},
        \centre{
\begingroup%
  \makeatletter%
  \providecommand\color[2][]{%
    \errmessage{(Inkscape) Color is used for the text in Inkscape, but the package 'color.sty' is not loaded}%
    \renewcommand\color[2][]{}%
  }%
  \providecommand\transparent[1]{%
    \errmessage{(Inkscape) Transparency is used (non-zero) for the text in Inkscape, but the package 'transparent.sty' is not loaded}%
    \renewcommand\transparent[1]{}%
  }%
  \providecommand\rotatebox[2]{#2}%
  \newcommand*\fsize{\dimexpr\f@size pt\relax}%
  \newcommand*\lineheight[1]{\fontsize{\fsize}{#1\fsize}\selectfont}%
  \ifx\svgwidth\undefined%
    \setlength{\unitlength}{45.35433071bp}%
    \ifx\svgscale\undefined%
      \relax%
    \else%
      \setlength{\unitlength}{\unitlength * \real{\svgscale}}%
    \fi%
  \else%
    \setlength{\unitlength}{\svgwidth}%
  \fi%
  \global\let\svgwidth\undefined%
  \global\let\svgscale\undefined%
  \makeatother%
  \begin{picture}(1,0.375)%
    \lineheight{1}%
    \setlength\tabcolsep{0pt}%
    \put(0,0){\includegraphics[width=\unitlength,page=1]{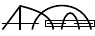}}%
  \end{picture}%
\endgroup%
},
        \centre{
\begingroup%
  \makeatletter%
  \providecommand\color[2][]{%
    \errmessage{(Inkscape) Color is used for the text in Inkscape, but the package 'color.sty' is not loaded}%
    \renewcommand\color[2][]{}%
  }%
  \providecommand\transparent[1]{%
    \errmessage{(Inkscape) Transparency is used (non-zero) for the text in Inkscape, but the package 'transparent.sty' is not loaded}%
    \renewcommand\transparent[1]{}%
  }%
  \providecommand\rotatebox[2]{#2}%
  \newcommand*\fsize{\dimexpr\f@size pt\relax}%
  \newcommand*\lineheight[1]{\fontsize{\fsize}{#1\fsize}\selectfont}%
  \ifx\svgwidth\undefined%
    \setlength{\unitlength}{45.35433071bp}%
    \ifx\svgscale\undefined%
      \relax%
    \else%
      \setlength{\unitlength}{\unitlength * \real{\svgscale}}%
    \fi%
  \else%
    \setlength{\unitlength}{\svgwidth}%
  \fi%
  \global\let\svgwidth\undefined%
  \global\let\svgscale\undefined%
  \makeatother%
  \begin{picture}(1,0.375)%
    \lineheight{1}%
    \setlength\tabcolsep{0pt}%
    \put(0,0){\includegraphics[width=\unitlength,page=1]{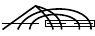}}%
  \end{picture}%
\endgroup%
},
        \centre{
\begingroup%
  \makeatletter%
  \providecommand\color[2][]{%
    \errmessage{(Inkscape) Color is used for the text in Inkscape, but the package 'color.sty' is not loaded}%
    \renewcommand\color[2][]{}%
  }%
  \providecommand\transparent[1]{%
    \errmessage{(Inkscape) Transparency is used (non-zero) for the text in Inkscape, but the package 'transparent.sty' is not loaded}%
    \renewcommand\transparent[1]{}%
  }%
  \providecommand\rotatebox[2]{#2}%
  \newcommand*\fsize{\dimexpr\f@size pt\relax}%
  \newcommand*\lineheight[1]{\fontsize{\fsize}{#1\fsize}\selectfont}%
  \ifx\svgwidth\undefined%
    \setlength{\unitlength}{45.35433071bp}%
    \ifx\svgscale\undefined%
      \relax%
    \else%
      \setlength{\unitlength}{\unitlength * \real{\svgscale}}%
    \fi%
  \else%
    \setlength{\unitlength}{\svgwidth}%
  \fi%
  \global\let\svgwidth\undefined%
  \global\let\svgscale\undefined%
  \makeatother%
  \begin{picture}(1,0.375)%
    \lineheight{1}%
    \setlength\tabcolsep{0pt}%
    \put(0,0){\includegraphics[width=\unitlength,page=1]{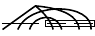}}%
  \end{picture}%
\endgroup%
}
        \} ,\\
        \mathfrak{C}^3_3&=\{
        \centre{
\begingroup%
  \makeatletter%
  \providecommand\color[2][]{%
    \errmessage{(Inkscape) Color is used for the text in Inkscape, but the package 'color.sty' is not loaded}%
    \renewcommand\color[2][]{}%
  }%
  \providecommand\transparent[1]{%
    \errmessage{(Inkscape) Transparency is used (non-zero) for the text in Inkscape, but the package 'transparent.sty' is not loaded}%
    \renewcommand\transparent[1]{}%
  }%
  \providecommand\rotatebox[2]{#2}%
  \newcommand*\fsize{\dimexpr\f@size pt\relax}%
  \newcommand*\lineheight[1]{\fontsize{\fsize}{#1\fsize}\selectfont}%
  \ifx\svgwidth\undefined%
    \setlength{\unitlength}{39.68503937bp}%
    \ifx\svgscale\undefined%
      \relax%
    \else%
      \setlength{\unitlength}{\unitlength * \real{\svgscale}}%
    \fi%
  \else%
    \setlength{\unitlength}{\svgwidth}%
  \fi%
  \global\let\svgwidth\undefined%
  \global\let\svgscale\undefined%
  \makeatother%
  \begin{picture}(1,0.42857143)%
    \lineheight{1}%
    \setlength\tabcolsep{0pt}%
    \put(0,0){\includegraphics[width=\unitlength,page=1]{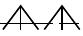}}%
  \end{picture}%
\endgroup%
},
        \centre{
\begingroup%
  \makeatletter%
  \providecommand\color[2][]{%
    \errmessage{(Inkscape) Color is used for the text in Inkscape, but the package 'color.sty' is not loaded}%
    \renewcommand\color[2][]{}%
  }%
  \providecommand\transparent[1]{%
    \errmessage{(Inkscape) Transparency is used (non-zero) for the text in Inkscape, but the package 'transparent.sty' is not loaded}%
    \renewcommand\transparent[1]{}%
  }%
  \providecommand\rotatebox[2]{#2}%
  \newcommand*\fsize{\dimexpr\f@size pt\relax}%
  \newcommand*\lineheight[1]{\fontsize{\fsize}{#1\fsize}\selectfont}%
  \ifx\svgwidth\undefined%
    \setlength{\unitlength}{35.43307087bp}%
    \ifx\svgscale\undefined%
      \relax%
    \else%
      \setlength{\unitlength}{\unitlength * \real{\svgscale}}%
    \fi%
  \else%
    \setlength{\unitlength}{\svgwidth}%
  \fi%
  \global\let\svgwidth\undefined%
  \global\let\svgscale\undefined%
  \makeatother%
  \begin{picture}(1,0.48)%
    \lineheight{1}%
    \setlength\tabcolsep{0pt}%
    \put(0,0){\includegraphics[width=\unitlength,page=1]{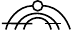}}%
  \end{picture}%
\endgroup%
},
        \centre{
\begingroup%
  \makeatletter%
  \providecommand\color[2][]{%
    \errmessage{(Inkscape) Color is used for the text in Inkscape, but the package 'color.sty' is not loaded}%
    \renewcommand\color[2][]{}%
  }%
  \providecommand\transparent[1]{%
    \errmessage{(Inkscape) Transparency is used (non-zero) for the text in Inkscape, but the package 'transparent.sty' is not loaded}%
    \renewcommand\transparent[1]{}%
  }%
  \providecommand\rotatebox[2]{#2}%
  \newcommand*\fsize{\dimexpr\f@size pt\relax}%
  \newcommand*\lineheight[1]{\fontsize{\fsize}{#1\fsize}\selectfont}%
  \ifx\svgwidth\undefined%
    \setlength{\unitlength}{35.43307087bp}%
    \ifx\svgscale\undefined%
      \relax%
    \else%
      \setlength{\unitlength}{\unitlength * \real{\svgscale}}%
    \fi%
  \else%
    \setlength{\unitlength}{\svgwidth}%
  \fi%
  \global\let\svgwidth\undefined%
  \global\let\svgscale\undefined%
  \makeatother%
  \begin{picture}(1,0.48)%
    \lineheight{1}%
    \setlength\tabcolsep{0pt}%
    \put(0,0){\includegraphics[width=\unitlength,page=1]{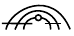}}%
  \end{picture}%
\endgroup%
},
        \centre{
\begingroup%
  \makeatletter%
  \providecommand\color[2][]{%
    \errmessage{(Inkscape) Color is used for the text in Inkscape, but the package 'color.sty' is not loaded}%
    \renewcommand\color[2][]{}%
  }%
  \providecommand\transparent[1]{%
    \errmessage{(Inkscape) Transparency is used (non-zero) for the text in Inkscape, but the package 'transparent.sty' is not loaded}%
    \renewcommand\transparent[1]{}%
  }%
  \providecommand\rotatebox[2]{#2}%
  \newcommand*\fsize{\dimexpr\f@size pt\relax}%
  \newcommand*\lineheight[1]{\fontsize{\fsize}{#1\fsize}\selectfont}%
  \ifx\svgwidth\undefined%
    \setlength{\unitlength}{39.68503937bp}%
    \ifx\svgscale\undefined%
      \relax%
    \else%
      \setlength{\unitlength}{\unitlength * \real{\svgscale}}%
    \fi%
  \else%
    \setlength{\unitlength}{\svgwidth}%
  \fi%
  \global\let\svgwidth\undefined%
  \global\let\svgscale\undefined%
  \makeatother%
  \begin{picture}(1,0.42857143)%
    \lineheight{1}%
    \setlength\tabcolsep{0pt}%
    \put(0,0){\includegraphics[width=\unitlength,page=1]{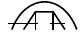}}%
  \end{picture}%
\endgroup%
},
        \centre{
\begingroup%
  \makeatletter%
  \providecommand\color[2][]{%
    \errmessage{(Inkscape) Color is used for the text in Inkscape, but the package 'color.sty' is not loaded}%
    \renewcommand\color[2][]{}%
  }%
  \providecommand\transparent[1]{%
    \errmessage{(Inkscape) Transparency is used (non-zero) for the text in Inkscape, but the package 'transparent.sty' is not loaded}%
    \renewcommand\transparent[1]{}%
  }%
  \providecommand\rotatebox[2]{#2}%
  \newcommand*\fsize{\dimexpr\f@size pt\relax}%
  \newcommand*\lineheight[1]{\fontsize{\fsize}{#1\fsize}\selectfont}%
  \ifx\svgwidth\undefined%
    \setlength{\unitlength}{39.68503937bp}%
    \ifx\svgscale\undefined%
      \relax%
    \else%
      \setlength{\unitlength}{\unitlength * \real{\svgscale}}%
    \fi%
  \else%
    \setlength{\unitlength}{\svgwidth}%
  \fi%
  \global\let\svgwidth\undefined%
  \global\let\svgscale\undefined%
  \makeatother%
  \begin{picture}(1,0.42857143)%
    \lineheight{1}%
    \setlength\tabcolsep{0pt}%
    \put(0,0){\includegraphics[width=\unitlength,page=1]{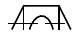}}%
  \end{picture}%
\endgroup%
},
        \\
        &\quad\;\;\;
        \centre{
\begingroup%
  \makeatletter%
  \providecommand\color[2][]{%
    \errmessage{(Inkscape) Color is used for the text in Inkscape, but the package 'color.sty' is not loaded}%
    \renewcommand\color[2][]{}%
  }%
  \providecommand\transparent[1]{%
    \errmessage{(Inkscape) Transparency is used (non-zero) for the text in Inkscape, but the package 'transparent.sty' is not loaded}%
    \renewcommand\transparent[1]{}%
  }%
  \providecommand\rotatebox[2]{#2}%
  \newcommand*\fsize{\dimexpr\f@size pt\relax}%
  \newcommand*\lineheight[1]{\fontsize{\fsize}{#1\fsize}\selectfont}%
  \ifx\svgwidth\undefined%
    \setlength{\unitlength}{39.68503937bp}%
    \ifx\svgscale\undefined%
      \relax%
    \else%
      \setlength{\unitlength}{\unitlength * \real{\svgscale}}%
    \fi%
  \else%
    \setlength{\unitlength}{\svgwidth}%
  \fi%
  \global\let\svgwidth\undefined%
  \global\let\svgscale\undefined%
  \makeatother%
  \begin{picture}(1,0.42857143)%
    \lineheight{1}%
    \setlength\tabcolsep{0pt}%
    \put(0,0){\includegraphics[width=\unitlength,page=1]{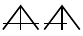}}%
  \end{picture}%
\endgroup%
},
        \centre{
\begingroup%
  \makeatletter%
  \providecommand\color[2][]{%
    \errmessage{(Inkscape) Color is used for the text in Inkscape, but the package 'color.sty' is not loaded}%
    \renewcommand\color[2][]{}%
  }%
  \providecommand\transparent[1]{%
    \errmessage{(Inkscape) Transparency is used (non-zero) for the text in Inkscape, but the package 'transparent.sty' is not loaded}%
    \renewcommand\transparent[1]{}%
  }%
  \providecommand\rotatebox[2]{#2}%
  \newcommand*\fsize{\dimexpr\f@size pt\relax}%
  \newcommand*\lineheight[1]{\fontsize{\fsize}{#1\fsize}\selectfont}%
  \ifx\svgwidth\undefined%
    \setlength{\unitlength}{39.68503937bp}%
    \ifx\svgscale\undefined%
      \relax%
    \else%
      \setlength{\unitlength}{\unitlength * \real{\svgscale}}%
    \fi%
  \else%
    \setlength{\unitlength}{\svgwidth}%
  \fi%
  \global\let\svgwidth\undefined%
  \global\let\svgscale\undefined%
  \makeatother%
  \begin{picture}(1,0.42857143)%
    \lineheight{1}%
    \setlength\tabcolsep{0pt}%
    \put(0,0){\includegraphics[width=\unitlength,page=1]{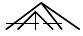}}%
  \end{picture}%
\endgroup%
},
        \centre{
\begingroup%
  \makeatletter%
  \providecommand\color[2][]{%
    \errmessage{(Inkscape) Color is used for the text in Inkscape, but the package 'color.sty' is not loaded}%
    \renewcommand\color[2][]{}%
  }%
  \providecommand\transparent[1]{%
    \errmessage{(Inkscape) Transparency is used (non-zero) for the text in Inkscape, but the package 'transparent.sty' is not loaded}%
    \renewcommand\transparent[1]{}%
  }%
  \providecommand\rotatebox[2]{#2}%
  \newcommand*\fsize{\dimexpr\f@size pt\relax}%
  \newcommand*\lineheight[1]{\fontsize{\fsize}{#1\fsize}\selectfont}%
  \ifx\svgwidth\undefined%
    \setlength{\unitlength}{39.68503937bp}%
    \ifx\svgscale\undefined%
      \relax%
    \else%
      \setlength{\unitlength}{\unitlength * \real{\svgscale}}%
    \fi%
  \else%
    \setlength{\unitlength}{\svgwidth}%
  \fi%
  \global\let\svgwidth\undefined%
  \global\let\svgscale\undefined%
  \makeatother%
  \begin{picture}(1,0.42857143)%
    \lineheight{1}%
    \setlength\tabcolsep{0pt}%
    \put(0,0){\includegraphics[width=\unitlength,page=1]{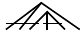}}%
  \end{picture}%
\endgroup%
}\},\\
        \mathfrak{C}^3_2&=\{\centre{
\begingroup%
  \makeatletter%
  \providecommand\color[2][]{%
    \errmessage{(Inkscape) Color is used for the text in Inkscape, but the package 'color.sty' is not loaded}%
    \renewcommand\color[2][]{}%
  }%
  \providecommand\transparent[1]{%
    \errmessage{(Inkscape) Transparency is used (non-zero) for the text in Inkscape, but the package 'transparent.sty' is not loaded}%
    \renewcommand\transparent[1]{}%
  }%
  \providecommand\rotatebox[2]{#2}%
  \newcommand*\fsize{\dimexpr\f@size pt\relax}%
  \newcommand*\lineheight[1]{\fontsize{\fsize}{#1\fsize}\selectfont}%
  \ifx\svgwidth\undefined%
    \setlength{\unitlength}{35.43307087bp}%
    \ifx\svgscale\undefined%
      \relax%
    \else%
      \setlength{\unitlength}{\unitlength * \real{\svgscale}}%
    \fi%
  \else%
    \setlength{\unitlength}{\svgwidth}%
  \fi%
  \global\let\svgwidth\undefined%
  \global\let\svgscale\undefined%
  \makeatother%
  \begin{picture}(1,0.48)%
    \lineheight{1}%
    \setlength\tabcolsep{0pt}%
    \put(0,0){\includegraphics[width=\unitlength,page=1]{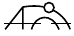}}%
  \end{picture}%
\endgroup%
},
        \centre{
\begingroup%
  \makeatletter%
  \providecommand\color[2][]{%
    \errmessage{(Inkscape) Color is used for the text in Inkscape, but the package 'color.sty' is not loaded}%
    \renewcommand\color[2][]{}%
  }%
  \providecommand\transparent[1]{%
    \errmessage{(Inkscape) Transparency is used (non-zero) for the text in Inkscape, but the package 'transparent.sty' is not loaded}%
    \renewcommand\transparent[1]{}%
  }%
  \providecommand\rotatebox[2]{#2}%
  \newcommand*\fsize{\dimexpr\f@size pt\relax}%
  \newcommand*\lineheight[1]{\fontsize{\fsize}{#1\fsize}\selectfont}%
  \ifx\svgwidth\undefined%
    \setlength{\unitlength}{35.43307087bp}%
    \ifx\svgscale\undefined%
      \relax%
    \else%
      \setlength{\unitlength}{\unitlength * \real{\svgscale}}%
    \fi%
  \else%
    \setlength{\unitlength}{\svgwidth}%
  \fi%
  \global\let\svgwidth\undefined%
  \global\let\svgscale\undefined%
  \makeatother%
  \begin{picture}(1,0.48)%
    \lineheight{1}%
    \setlength\tabcolsep{0pt}%
    \put(0,0){\includegraphics[width=\unitlength,page=1]{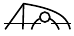}}%
  \end{picture}%
\endgroup%
},
        \centre{
\begingroup%
  \makeatletter%
  \providecommand\color[2][]{%
    \errmessage{(Inkscape) Color is used for the text in Inkscape, but the package 'color.sty' is not loaded}%
    \renewcommand\color[2][]{}%
  }%
  \providecommand\transparent[1]{%
    \errmessage{(Inkscape) Transparency is used (non-zero) for the text in Inkscape, but the package 'transparent.sty' is not loaded}%
    \renewcommand\transparent[1]{}%
  }%
  \providecommand\rotatebox[2]{#2}%
  \newcommand*\fsize{\dimexpr\f@size pt\relax}%
  \newcommand*\lineheight[1]{\fontsize{\fsize}{#1\fsize}\selectfont}%
  \ifx\svgwidth\undefined%
    \setlength{\unitlength}{35.43307087bp}%
    \ifx\svgscale\undefined%
      \relax%
    \else%
      \setlength{\unitlength}{\unitlength * \real{\svgscale}}%
    \fi%
  \else%
    \setlength{\unitlength}{\svgwidth}%
  \fi%
  \global\let\svgwidth\undefined%
  \global\let\svgscale\undefined%
  \makeatother%
  \begin{picture}(1,0.48)%
    \lineheight{1}%
    \setlength\tabcolsep{0pt}%
    \put(0,0){\includegraphics[width=\unitlength,page=1]{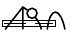}}%
  \end{picture}%
\endgroup%
},
        \centre{
\begingroup%
  \makeatletter%
  \providecommand\color[2][]{%
    \errmessage{(Inkscape) Color is used for the text in Inkscape, but the package 'color.sty' is not loaded}%
    \renewcommand\color[2][]{}%
  }%
  \providecommand\transparent[1]{%
    \errmessage{(Inkscape) Transparency is used (non-zero) for the text in Inkscape, but the package 'transparent.sty' is not loaded}%
    \renewcommand\transparent[1]{}%
  }%
  \providecommand\rotatebox[2]{#2}%
  \newcommand*\fsize{\dimexpr\f@size pt\relax}%
  \newcommand*\lineheight[1]{\fontsize{\fsize}{#1\fsize}\selectfont}%
  \ifx\svgwidth\undefined%
    \setlength{\unitlength}{35.43307087bp}%
    \ifx\svgscale\undefined%
      \relax%
    \else%
      \setlength{\unitlength}{\unitlength * \real{\svgscale}}%
    \fi%
  \else%
    \setlength{\unitlength}{\svgwidth}%
  \fi%
  \global\let\svgwidth\undefined%
  \global\let\svgscale\undefined%
  \makeatother%
  \begin{picture}(1,0.48)%
    \lineheight{1}%
    \setlength\tabcolsep{0pt}%
    \put(0,0){\includegraphics[width=\unitlength,page=1]{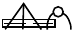}}%
  \end{picture}%
\endgroup%
}
        \} ,\\
        \mathfrak{C}^3_1&=\{\centre{},
        \centre{
\begingroup%
  \makeatletter%
  \providecommand\color[2][]{%
    \errmessage{(Inkscape) Color is used for the text in Inkscape, but the package 'color.sty' is not loaded}%
    \renewcommand\color[2][]{}%
  }%
  \providecommand\transparent[1]{%
    \errmessage{(Inkscape) Transparency is used (non-zero) for the text in Inkscape, but the package 'transparent.sty' is not loaded}%
    \renewcommand\transparent[1]{}%
  }%
  \providecommand\rotatebox[2]{#2}%
  \newcommand*\fsize{\dimexpr\f@size pt\relax}%
  \newcommand*\lineheight[1]{\fontsize{\fsize}{#1\fsize}\selectfont}%
  \ifx\svgwidth\undefined%
    \setlength{\unitlength}{42.51968504bp}%
    \ifx\svgscale\undefined%
      \relax%
    \else%
      \setlength{\unitlength}{\unitlength * \real{\svgscale}}%
    \fi%
  \else%
    \setlength{\unitlength}{\svgwidth}%
  \fi%
  \global\let\svgwidth\undefined%
  \global\let\svgscale\undefined%
  \makeatother%
  \begin{picture}(1,0.4)%
    \lineheight{1}%
    \setlength\tabcolsep{0pt}%
    \put(0,0){\includegraphics[width=\unitlength,page=1]{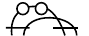}}%
  \end{picture}%
\endgroup%
},
        \centre{
\begingroup%
  \makeatletter%
  \providecommand\color[2][]{%
    \errmessage{(Inkscape) Color is used for the text in Inkscape, but the package 'color.sty' is not loaded}%
    \renewcommand\color[2][]{}%
  }%
  \providecommand\transparent[1]{%
    \errmessage{(Inkscape) Transparency is used (non-zero) for the text in Inkscape, but the package 'transparent.sty' is not loaded}%
    \renewcommand\transparent[1]{}%
  }%
  \providecommand\rotatebox[2]{#2}%
  \newcommand*\fsize{\dimexpr\f@size pt\relax}%
  \newcommand*\lineheight[1]{\fontsize{\fsize}{#1\fsize}\selectfont}%
  \ifx\svgwidth\undefined%
    \setlength{\unitlength}{42.51968504bp}%
    \ifx\svgscale\undefined%
      \relax%
    \else%
      \setlength{\unitlength}{\unitlength * \real{\svgscale}}%
    \fi%
  \else%
    \setlength{\unitlength}{\svgwidth}%
  \fi%
  \global\let\svgwidth\undefined%
  \global\let\svgscale\undefined%
  \makeatother%
  \begin{picture}(1,0.4)%
    \lineheight{1}%
    \setlength\tabcolsep{0pt}%
    \put(0,0){\includegraphics[width=\unitlength,page=1]{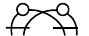}}%
  \end{picture}%
\endgroup%
}\} ,\\
        \mathfrak{C}^3_0&=\{\centre{}\}.
        \end{split}
    \end{gather*}
    Therefore, we have
     \begin{gather}\label{Tor3A4}
         \Tor_r^{\catLie}(S_{1^3}[3]^{\vee},\beta(A_4))\cong\begin{cases}
             \k & (r=4)\\
             0 & (\text{otherwise}).
         \end{cases}
    \end{gather}

      For $t=4$, the chain complex $C^4(A_4)_{\bullet}$ is
    \begin{gather*}
        \cdots\to 0\to \k^{\oplus 5}\xrightarrow{d^4_4} \k^{\oplus 10}\xrightarrow{d^4_3} \k^{\oplus 7}\xrightarrow{d^4_2} \k^{\oplus 2}\to 0,
    \end{gather*}
    where
    \begin{gather*} 
    \begin{split}
        d^4_4&= \begin{pmatrix}
            1&0&0&0&0\\
            0&0&0&0&0\\
            0&0&1&0&0\\
            0&-2/3&0&0&0\\
            1/6&0&0&0&0\\
            1/6&0&-1&0&0\\
            -2/3&4/3&0&0&0\\
            0&0&1/3&0&0\\
            0&0&0&4&0\\
            0&0&0&0&4
        \end{pmatrix},\\
        d^4_3&= \begin{pmatrix}
            1/6&0&0&0&-1&0&0&0&0&0\\
            -1/3&0&0&-1&0&0&-1/2&0&0&0\\
            0&-1&0&0&0&0&0&0&0&0\\
            1/6&0&-1&0&0&-1&0&0&0&0\\
            0&0&1/3&0&0&0&0&-1&0&0\\
            0&0&-1/3&1/3&2/3&0&1/6&1&0&0\\
            0&0&0&0&-1/3&1/3&0&1&0&0
        \end{pmatrix},\\
        d^4_2&= \begin{pmatrix}
            2/3&1/3&0&0&1&1&0\\
            1/3&0&0&-1/3&-1&0&-1
        \end{pmatrix}
    \end{split}
    \end{gather*}
    with respect to 
    the bases $\mathfrak{C}^4_r$ of $C^4(A_4)_r$ with $1\le r\le 4$.
    Here, we have
    \begin{gather*}
    \begin{split}
        \mathfrak{C}^4_4&=\{\centre{
\begingroup%
  \makeatletter%
  \providecommand\color[2][]{%
    \errmessage{(Inkscape) Color is used for the text in Inkscape, but the package 'color.sty' is not loaded}%
    \renewcommand\color[2][]{}%
  }%
  \providecommand\transparent[1]{%
    \errmessage{(Inkscape) Transparency is used (non-zero) for the text in Inkscape, but the package 'transparent.sty' is not loaded}%
    \renewcommand\transparent[1]{}%
  }%
  \providecommand\rotatebox[2]{#2}%
  \newcommand*\fsize{\dimexpr\f@size pt\relax}%
  \newcommand*\lineheight[1]{\fontsize{\fsize}{#1\fsize}\selectfont}%
  \ifx\svgwidth\undefined%
    \setlength{\unitlength}{51.02362205bp}%
    \ifx\svgscale\undefined%
      \relax%
    \else%
      \setlength{\unitlength}{\unitlength * \real{\svgscale}}%
    \fi%
  \else%
    \setlength{\unitlength}{\svgwidth}%
  \fi%
  \global\let\svgwidth\undefined%
  \global\let\svgscale\undefined%
  \makeatother%
  \begin{picture}(1,0.33333333)%
    \lineheight{1}%
    \setlength\tabcolsep{0pt}%
    \put(0,0){\includegraphics[width=\unitlength,page=1]{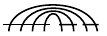}}%
  \end{picture}%
\endgroup%
},
        \centre{
\begingroup%
  \makeatletter%
  \providecommand\color[2][]{%
    \errmessage{(Inkscape) Color is used for the text in Inkscape, but the package 'color.sty' is not loaded}%
    \renewcommand\color[2][]{}%
  }%
  \providecommand\transparent[1]{%
    \errmessage{(Inkscape) Transparency is used (non-zero) for the text in Inkscape, but the package 'transparent.sty' is not loaded}%
    \renewcommand\transparent[1]{}%
  }%
  \providecommand\rotatebox[2]{#2}%
  \newcommand*\fsize{\dimexpr\f@size pt\relax}%
  \newcommand*\lineheight[1]{\fontsize{\fsize}{#1\fsize}\selectfont}%
  \ifx\svgwidth\undefined%
    \setlength{\unitlength}{51.02362205bp}%
    \ifx\svgscale\undefined%
      \relax%
    \else%
      \setlength{\unitlength}{\unitlength * \real{\svgscale}}%
    \fi%
  \else%
    \setlength{\unitlength}{\svgwidth}%
  \fi%
  \global\let\svgwidth\undefined%
  \global\let\svgscale\undefined%
  \makeatother%
  \begin{picture}(1,0.33333333)%
    \lineheight{1}%
    \setlength\tabcolsep{0pt}%
    \put(0,0){\includegraphics[width=\unitlength,page=1]{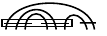}}%
  \end{picture}%
\endgroup%
},
        \centre{
\begingroup%
  \makeatletter%
  \providecommand\color[2][]{%
    \errmessage{(Inkscape) Color is used for the text in Inkscape, but the package 'color.sty' is not loaded}%
    \renewcommand\color[2][]{}%
  }%
  \providecommand\transparent[1]{%
    \errmessage{(Inkscape) Transparency is used (non-zero) for the text in Inkscape, but the package 'transparent.sty' is not loaded}%
    \renewcommand\transparent[1]{}%
  }%
  \providecommand\rotatebox[2]{#2}%
  \newcommand*\fsize{\dimexpr\f@size pt\relax}%
  \newcommand*\lineheight[1]{\fontsize{\fsize}{#1\fsize}\selectfont}%
  \ifx\svgwidth\undefined%
    \setlength{\unitlength}{51.02362205bp}%
    \ifx\svgscale\undefined%
      \relax%
    \else%
      \setlength{\unitlength}{\unitlength * \real{\svgscale}}%
    \fi%
  \else%
    \setlength{\unitlength}{\svgwidth}%
  \fi%
  \global\let\svgwidth\undefined%
  \global\let\svgscale\undefined%
  \makeatother%
  \begin{picture}(1,0.33333333)%
    \lineheight{1}%
    \setlength\tabcolsep{0pt}%
    \put(0,0){\includegraphics[width=\unitlength,page=1]{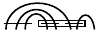}}%
  \end{picture}%
\endgroup%
},
        \centre{
\begingroup%
  \makeatletter%
  \providecommand\color[2][]{%
    \errmessage{(Inkscape) Color is used for the text in Inkscape, but the package 'color.sty' is not loaded}%
    \renewcommand\color[2][]{}%
  }%
  \providecommand\transparent[1]{%
    \errmessage{(Inkscape) Transparency is used (non-zero) for the text in Inkscape, but the package 'transparent.sty' is not loaded}%
    \renewcommand\transparent[1]{}%
  }%
  \providecommand\rotatebox[2]{#2}%
  \newcommand*\fsize{\dimexpr\f@size pt\relax}%
  \newcommand*\lineheight[1]{\fontsize{\fsize}{#1\fsize}\selectfont}%
  \ifx\svgwidth\undefined%
    \setlength{\unitlength}{51.02362205bp}%
    \ifx\svgscale\undefined%
      \relax%
    \else%
      \setlength{\unitlength}{\unitlength * \real{\svgscale}}%
    \fi%
  \else%
    \setlength{\unitlength}{\svgwidth}%
  \fi%
  \global\let\svgwidth\undefined%
  \global\let\svgscale\undefined%
  \makeatother%
  \begin{picture}(1,0.33333333)%
    \lineheight{1}%
    \setlength\tabcolsep{0pt}%
    \put(0,0){\includegraphics[width=\unitlength,page=1]{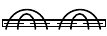}}%
  \end{picture}%
\endgroup%
},
        \centre{
\begingroup%
  \makeatletter%
  \providecommand\color[2][]{%
    \errmessage{(Inkscape) Color is used for the text in Inkscape, but the package 'color.sty' is not loaded}%
    \renewcommand\color[2][]{}%
  }%
  \providecommand\transparent[1]{%
    \errmessage{(Inkscape) Transparency is used (non-zero) for the text in Inkscape, but the package 'transparent.sty' is not loaded}%
    \renewcommand\transparent[1]{}%
  }%
  \providecommand\rotatebox[2]{#2}%
  \newcommand*\fsize{\dimexpr\f@size pt\relax}%
  \newcommand*\lineheight[1]{\fontsize{\fsize}{#1\fsize}\selectfont}%
  \ifx\svgwidth\undefined%
    \setlength{\unitlength}{51.02362205bp}%
    \ifx\svgscale\undefined%
      \relax%
    \else%
      \setlength{\unitlength}{\unitlength * \real{\svgscale}}%
    \fi%
  \else%
    \setlength{\unitlength}{\svgwidth}%
  \fi%
  \global\let\svgwidth\undefined%
  \global\let\svgscale\undefined%
  \makeatother%
  \begin{picture}(1,0.33333333)%
    \lineheight{1}%
    \setlength\tabcolsep{0pt}%
    \put(0,0){\includegraphics[width=\unitlength,page=1]{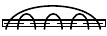}}%
  \end{picture}%
\endgroup%
}
        \} ,\\
        \mathfrak{C}^4_3&=\{\centre{
\begingroup%
  \makeatletter%
  \providecommand\color[2][]{%
    \errmessage{(Inkscape) Color is used for the text in Inkscape, but the package 'color.sty' is not loaded}%
    \renewcommand\color[2][]{}%
  }%
  \providecommand\transparent[1]{%
    \errmessage{(Inkscape) Transparency is used (non-zero) for the text in Inkscape, but the package 'transparent.sty' is not loaded}%
    \renewcommand\transparent[1]{}%
  }%
  \providecommand\rotatebox[2]{#2}%
  \newcommand*\fsize{\dimexpr\f@size pt\relax}%
  \newcommand*\lineheight[1]{\fontsize{\fsize}{#1\fsize}\selectfont}%
  \ifx\svgwidth\undefined%
    \setlength{\unitlength}{45.35433071bp}%
    \ifx\svgscale\undefined%
      \relax%
    \else%
      \setlength{\unitlength}{\unitlength * \real{\svgscale}}%
    \fi%
  \else%
    \setlength{\unitlength}{\svgwidth}%
  \fi%
  \global\let\svgwidth\undefined%
  \global\let\svgscale\undefined%
  \makeatother%
  \begin{picture}(1,0.375)%
    \lineheight{1}%
    \setlength\tabcolsep{0pt}%
    \put(0,0){\includegraphics[width=\unitlength,page=1]{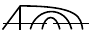}}%
  \end{picture}%
\endgroup%
},
        \centre{
\begingroup%
  \makeatletter%
  \providecommand\color[2][]{%
    \errmessage{(Inkscape) Color is used for the text in Inkscape, but the package 'color.sty' is not loaded}%
    \renewcommand\color[2][]{}%
  }%
  \providecommand\transparent[1]{%
    \errmessage{(Inkscape) Transparency is used (non-zero) for the text in Inkscape, but the package 'transparent.sty' is not loaded}%
    \renewcommand\transparent[1]{}%
  }%
  \providecommand\rotatebox[2]{#2}%
  \newcommand*\fsize{\dimexpr\f@size pt\relax}%
  \newcommand*\lineheight[1]{\fontsize{\fsize}{#1\fsize}\selectfont}%
  \ifx\svgwidth\undefined%
    \setlength{\unitlength}{45.35433071bp}%
    \ifx\svgscale\undefined%
      \relax%
    \else%
      \setlength{\unitlength}{\unitlength * \real{\svgscale}}%
    \fi%
  \else%
    \setlength{\unitlength}{\svgwidth}%
  \fi%
  \global\let\svgwidth\undefined%
  \global\let\svgscale\undefined%
  \makeatother%
  \begin{picture}(1,0.375)%
    \lineheight{1}%
    \setlength\tabcolsep{0pt}%
    \put(0,0){\includegraphics[width=\unitlength,page=1]{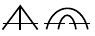}}%
  \end{picture}%
\endgroup%
},
        \centre{
\begingroup%
  \makeatletter%
  \providecommand\color[2][]{%
    \errmessage{(Inkscape) Color is used for the text in Inkscape, but the package 'color.sty' is not loaded}%
    \renewcommand\color[2][]{}%
  }%
  \providecommand\transparent[1]{%
    \errmessage{(Inkscape) Transparency is used (non-zero) for the text in Inkscape, but the package 'transparent.sty' is not loaded}%
    \renewcommand\transparent[1]{}%
  }%
  \providecommand\rotatebox[2]{#2}%
  \newcommand*\fsize{\dimexpr\f@size pt\relax}%
  \newcommand*\lineheight[1]{\fontsize{\fsize}{#1\fsize}\selectfont}%
  \ifx\svgwidth\undefined%
    \setlength{\unitlength}{45.35433071bp}%
    \ifx\svgscale\undefined%
      \relax%
    \else%
      \setlength{\unitlength}{\unitlength * \real{\svgscale}}%
    \fi%
  \else%
    \setlength{\unitlength}{\svgwidth}%
  \fi%
  \global\let\svgwidth\undefined%
  \global\let\svgscale\undefined%
  \makeatother%
  \begin{picture}(1,0.375)%
    \lineheight{1}%
    \setlength\tabcolsep{0pt}%
    \put(0,0){\includegraphics[width=\unitlength,page=1]{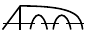}}%
  \end{picture}%
\endgroup%
},
        \centre{
\begingroup%
  \makeatletter%
  \providecommand\color[2][]{%
    \errmessage{(Inkscape) Color is used for the text in Inkscape, but the package 'color.sty' is not loaded}%
    \renewcommand\color[2][]{}%
  }%
  \providecommand\transparent[1]{%
    \errmessage{(Inkscape) Transparency is used (non-zero) for the text in Inkscape, but the package 'transparent.sty' is not loaded}%
    \renewcommand\transparent[1]{}%
  }%
  \providecommand\rotatebox[2]{#2}%
  \newcommand*\fsize{\dimexpr\f@size pt\relax}%
  \newcommand*\lineheight[1]{\fontsize{\fsize}{#1\fsize}\selectfont}%
  \ifx\svgwidth\undefined%
    \setlength{\unitlength}{45.35433071bp}%
    \ifx\svgscale\undefined%
      \relax%
    \else%
      \setlength{\unitlength}{\unitlength * \real{\svgscale}}%
    \fi%
  \else%
    \setlength{\unitlength}{\svgwidth}%
  \fi%
  \global\let\svgwidth\undefined%
  \global\let\svgscale\undefined%
  \makeatother%
  \begin{picture}(1,0.375)%
    \lineheight{1}%
    \setlength\tabcolsep{0pt}%
    \put(0,0){\includegraphics[width=\unitlength,page=1]{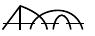}}%
  \end{picture}%
\endgroup%
},
        \centre{
\begingroup%
  \makeatletter%
  \providecommand\color[2][]{%
    \errmessage{(Inkscape) Color is used for the text in Inkscape, but the package 'color.sty' is not loaded}%
    \renewcommand\color[2][]{}%
  }%
  \providecommand\transparent[1]{%
    \errmessage{(Inkscape) Transparency is used (non-zero) for the text in Inkscape, but the package 'transparent.sty' is not loaded}%
    \renewcommand\transparent[1]{}%
  }%
  \providecommand\rotatebox[2]{#2}%
  \newcommand*\fsize{\dimexpr\f@size pt\relax}%
  \newcommand*\lineheight[1]{\fontsize{\fsize}{#1\fsize}\selectfont}%
  \ifx\svgwidth\undefined%
    \setlength{\unitlength}{45.35433071bp}%
    \ifx\svgscale\undefined%
      \relax%
    \else%
      \setlength{\unitlength}{\unitlength * \real{\svgscale}}%
    \fi%
  \else%
    \setlength{\unitlength}{\svgwidth}%
  \fi%
  \global\let\svgwidth\undefined%
  \global\let\svgscale\undefined%
  \makeatother%
  \begin{picture}(1,0.375)%
    \lineheight{1}%
    \setlength\tabcolsep{0pt}%
    \put(0,0){\includegraphics[width=\unitlength,page=1]{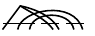}}%
  \end{picture}%
\endgroup%
},\\
        &\quad\;\;\;
        \centre{
\begingroup%
  \makeatletter%
  \providecommand\color[2][]{%
    \errmessage{(Inkscape) Color is used for the text in Inkscape, but the package 'color.sty' is not loaded}%
    \renewcommand\color[2][]{}%
  }%
  \providecommand\transparent[1]{%
    \errmessage{(Inkscape) Transparency is used (non-zero) for the text in Inkscape, but the package 'transparent.sty' is not loaded}%
    \renewcommand\transparent[1]{}%
  }%
  \providecommand\rotatebox[2]{#2}%
  \newcommand*\fsize{\dimexpr\f@size pt\relax}%
  \newcommand*\lineheight[1]{\fontsize{\fsize}{#1\fsize}\selectfont}%
  \ifx\svgwidth\undefined%
    \setlength{\unitlength}{45.35433071bp}%
    \ifx\svgscale\undefined%
      \relax%
    \else%
      \setlength{\unitlength}{\unitlength * \real{\svgscale}}%
    \fi%
  \else%
    \setlength{\unitlength}{\svgwidth}%
  \fi%
  \global\let\svgwidth\undefined%
  \global\let\svgscale\undefined%
  \makeatother%
  \begin{picture}(1,0.375)%
    \lineheight{1}%
    \setlength\tabcolsep{0pt}%
    \put(0,0){\includegraphics[width=\unitlength,page=1]{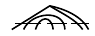}}%
  \end{picture}%
\endgroup%
},
        \centre{
\begingroup%
  \makeatletter%
  \providecommand\color[2][]{%
    \errmessage{(Inkscape) Color is used for the text in Inkscape, but the package 'color.sty' is not loaded}%
    \renewcommand\color[2][]{}%
  }%
  \providecommand\transparent[1]{%
    \errmessage{(Inkscape) Transparency is used (non-zero) for the text in Inkscape, but the package 'transparent.sty' is not loaded}%
    \renewcommand\transparent[1]{}%
  }%
  \providecommand\rotatebox[2]{#2}%
  \newcommand*\fsize{\dimexpr\f@size pt\relax}%
  \newcommand*\lineheight[1]{\fontsize{\fsize}{#1\fsize}\selectfont}%
  \ifx\svgwidth\undefined%
    \setlength{\unitlength}{45.35433071bp}%
    \ifx\svgscale\undefined%
      \relax%
    \else%
      \setlength{\unitlength}{\unitlength * \real{\svgscale}}%
    \fi%
  \else%
    \setlength{\unitlength}{\svgwidth}%
  \fi%
  \global\let\svgwidth\undefined%
  \global\let\svgscale\undefined%
  \makeatother%
  \begin{picture}(1,0.375)%
    \lineheight{1}%
    \setlength\tabcolsep{0pt}%
    \put(0,0){\includegraphics[width=\unitlength,page=1]{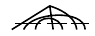}}%
  \end{picture}%
\endgroup%
},
        \centre{
\begingroup%
  \makeatletter%
  \providecommand\color[2][]{%
    \errmessage{(Inkscape) Color is used for the text in Inkscape, but the package 'color.sty' is not loaded}%
    \renewcommand\color[2][]{}%
  }%
  \providecommand\transparent[1]{%
    \errmessage{(Inkscape) Transparency is used (non-zero) for the text in Inkscape, but the package 'transparent.sty' is not loaded}%
    \renewcommand\transparent[1]{}%
  }%
  \providecommand\rotatebox[2]{#2}%
  \newcommand*\fsize{\dimexpr\f@size pt\relax}%
  \newcommand*\lineheight[1]{\fontsize{\fsize}{#1\fsize}\selectfont}%
  \ifx\svgwidth\undefined%
    \setlength{\unitlength}{45.35433071bp}%
    \ifx\svgscale\undefined%
      \relax%
    \else%
      \setlength{\unitlength}{\unitlength * \real{\svgscale}}%
    \fi%
  \else%
    \setlength{\unitlength}{\svgwidth}%
  \fi%
  \global\let\svgwidth\undefined%
  \global\let\svgscale\undefined%
  \makeatother%
  \begin{picture}(1,0.375)%
    \lineheight{1}%
    \setlength\tabcolsep{0pt}%
    \put(0,0){\includegraphics[width=\unitlength,page=1]{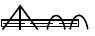}}%
  \end{picture}%
\endgroup%
},
        \centre{
\begingroup%
  \makeatletter%
  \providecommand\color[2][]{%
    \errmessage{(Inkscape) Color is used for the text in Inkscape, but the package 'color.sty' is not loaded}%
    \renewcommand\color[2][]{}%
  }%
  \providecommand\transparent[1]{%
    \errmessage{(Inkscape) Transparency is used (non-zero) for the text in Inkscape, but the package 'transparent.sty' is not loaded}%
    \renewcommand\transparent[1]{}%
  }%
  \providecommand\rotatebox[2]{#2}%
  \newcommand*\fsize{\dimexpr\f@size pt\relax}%
  \newcommand*\lineheight[1]{\fontsize{\fsize}{#1\fsize}\selectfont}%
  \ifx\svgwidth\undefined%
    \setlength{\unitlength}{45.35433071bp}%
    \ifx\svgscale\undefined%
      \relax%
    \else%
      \setlength{\unitlength}{\unitlength * \real{\svgscale}}%
    \fi%
  \else%
    \setlength{\unitlength}{\svgwidth}%
  \fi%
  \global\let\svgwidth\undefined%
  \global\let\svgscale\undefined%
  \makeatother%
  \begin{picture}(1,0.375)%
    \lineheight{1}%
    \setlength\tabcolsep{0pt}%
    \put(0,0){\includegraphics[width=\unitlength,page=1]{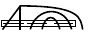}}%
  \end{picture}%
\endgroup%
},
        \centre{
\begingroup%
  \makeatletter%
  \providecommand\color[2][]{%
    \errmessage{(Inkscape) Color is used for the text in Inkscape, but the package 'color.sty' is not loaded}%
    \renewcommand\color[2][]{}%
  }%
  \providecommand\transparent[1]{%
    \errmessage{(Inkscape) Transparency is used (non-zero) for the text in Inkscape, but the package 'transparent.sty' is not loaded}%
    \renewcommand\transparent[1]{}%
  }%
  \providecommand\rotatebox[2]{#2}%
  \newcommand*\fsize{\dimexpr\f@size pt\relax}%
  \newcommand*\lineheight[1]{\fontsize{\fsize}{#1\fsize}\selectfont}%
  \ifx\svgwidth\undefined%
    \setlength{\unitlength}{45.35433071bp}%
    \ifx\svgscale\undefined%
      \relax%
    \else%
      \setlength{\unitlength}{\unitlength * \real{\svgscale}}%
    \fi%
  \else%
    \setlength{\unitlength}{\svgwidth}%
  \fi%
  \global\let\svgwidth\undefined%
  \global\let\svgscale\undefined%
  \makeatother%
  \begin{picture}(1,0.375)%
    \lineheight{1}%
    \setlength\tabcolsep{0pt}%
    \put(0,0){\includegraphics[width=\unitlength,page=1]{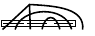}}%
  \end{picture}%
\endgroup%
}
        \},\\
        \mathfrak{C}^4_2&=\{
        \centre{
\begingroup%
  \makeatletter%
  \providecommand\color[2][]{%
    \errmessage{(Inkscape) Color is used for the text in Inkscape, but the package 'color.sty' is not loaded}%
    \renewcommand\color[2][]{}%
  }%
  \providecommand\transparent[1]{%
    \errmessage{(Inkscape) Transparency is used (non-zero) for the text in Inkscape, but the package 'transparent.sty' is not loaded}%
    \renewcommand\transparent[1]{}%
  }%
  \providecommand\rotatebox[2]{#2}%
  \newcommand*\fsize{\dimexpr\f@size pt\relax}%
  \newcommand*\lineheight[1]{\fontsize{\fsize}{#1\fsize}\selectfont}%
  \ifx\svgwidth\undefined%
    \setlength{\unitlength}{35.43307087bp}%
    \ifx\svgscale\undefined%
      \relax%
    \else%
      \setlength{\unitlength}{\unitlength * \real{\svgscale}}%
    \fi%
  \else%
    \setlength{\unitlength}{\svgwidth}%
  \fi%
  \global\let\svgwidth\undefined%
  \global\let\svgscale\undefined%
  \makeatother%
  \begin{picture}(1,0.48)%
    \lineheight{1}%
    \setlength\tabcolsep{0pt}%
    \put(0,0){\includegraphics[width=\unitlength,page=1]{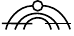}}%
  \end{picture}%
\endgroup%
},
        \centre{
\begingroup%
  \makeatletter%
  \providecommand\color[2][]{%
    \errmessage{(Inkscape) Color is used for the text in Inkscape, but the package 'color.sty' is not loaded}%
    \renewcommand\color[2][]{}%
  }%
  \providecommand\transparent[1]{%
    \errmessage{(Inkscape) Transparency is used (non-zero) for the text in Inkscape, but the package 'transparent.sty' is not loaded}%
    \renewcommand\transparent[1]{}%
  }%
  \providecommand\rotatebox[2]{#2}%
  \newcommand*\fsize{\dimexpr\f@size pt\relax}%
  \newcommand*\lineheight[1]{\fontsize{\fsize}{#1\fsize}\selectfont}%
  \ifx\svgwidth\undefined%
    \setlength{\unitlength}{39.68503937bp}%
    \ifx\svgscale\undefined%
      \relax%
    \else%
      \setlength{\unitlength}{\unitlength * \real{\svgscale}}%
    \fi%
  \else%
    \setlength{\unitlength}{\svgwidth}%
  \fi%
  \global\let\svgwidth\undefined%
  \global\let\svgscale\undefined%
  \makeatother%
  \begin{picture}(1,0.42857143)%
    \lineheight{1}%
    \setlength\tabcolsep{0pt}%
    \put(0,0){\includegraphics[width=\unitlength,page=1]{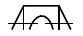}}%
  \end{picture}%
\endgroup%
},
        \centre{
\begingroup%
  \makeatletter%
  \providecommand\color[2][]{%
    \errmessage{(Inkscape) Color is used for the text in Inkscape, but the package 'color.sty' is not loaded}%
    \renewcommand\color[2][]{}%
  }%
  \providecommand\transparent[1]{%
    \errmessage{(Inkscape) Transparency is used (non-zero) for the text in Inkscape, but the package 'transparent.sty' is not loaded}%
    \renewcommand\transparent[1]{}%
  }%
  \providecommand\rotatebox[2]{#2}%
  \newcommand*\fsize{\dimexpr\f@size pt\relax}%
  \newcommand*\lineheight[1]{\fontsize{\fsize}{#1\fsize}\selectfont}%
  \ifx\svgwidth\undefined%
    \setlength{\unitlength}{39.68503937bp}%
    \ifx\svgscale\undefined%
      \relax%
    \else%
      \setlength{\unitlength}{\unitlength * \real{\svgscale}}%
    \fi%
  \else%
    \setlength{\unitlength}{\svgwidth}%
  \fi%
  \global\let\svgwidth\undefined%
  \global\let\svgscale\undefined%
  \makeatother%
  \begin{picture}(1,0.42857143)%
    \lineheight{1}%
    \setlength\tabcolsep{0pt}%
    \put(0,0){\includegraphics[width=\unitlength,page=1]{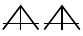}}%
  \end{picture}%
\endgroup%
},
        \centre{
\begingroup%
  \makeatletter%
  \providecommand\color[2][]{%
    \errmessage{(Inkscape) Color is used for the text in Inkscape, but the package 'color.sty' is not loaded}%
    \renewcommand\color[2][]{}%
  }%
  \providecommand\transparent[1]{%
    \errmessage{(Inkscape) Transparency is used (non-zero) for the text in Inkscape, but the package 'transparent.sty' is not loaded}%
    \renewcommand\transparent[1]{}%
  }%
  \providecommand\rotatebox[2]{#2}%
  \newcommand*\fsize{\dimexpr\f@size pt\relax}%
  \newcommand*\lineheight[1]{\fontsize{\fsize}{#1\fsize}\selectfont}%
  \ifx\svgwidth\undefined%
    \setlength{\unitlength}{39.68503937bp}%
    \ifx\svgscale\undefined%
      \relax%
    \else%
      \setlength{\unitlength}{\unitlength * \real{\svgscale}}%
    \fi%
  \else%
    \setlength{\unitlength}{\svgwidth}%
  \fi%
  \global\let\svgwidth\undefined%
  \global\let\svgscale\undefined%
  \makeatother%
  \begin{picture}(1,0.42857143)%
    \lineheight{1}%
    \setlength\tabcolsep{0pt}%
    \put(0,0){\includegraphics[width=\unitlength,page=1]{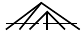}}%
  \end{picture}%
\endgroup%
},
        \centre{
\begingroup%
  \makeatletter%
  \providecommand\color[2][]{%
    \errmessage{(Inkscape) Color is used for the text in Inkscape, but the package 'color.sty' is not loaded}%
    \renewcommand\color[2][]{}%
  }%
  \providecommand\transparent[1]{%
    \errmessage{(Inkscape) Transparency is used (non-zero) for the text in Inkscape, but the package 'transparent.sty' is not loaded}%
    \renewcommand\transparent[1]{}%
  }%
  \providecommand\rotatebox[2]{#2}%
  \newcommand*\fsize{\dimexpr\f@size pt\relax}%
  \newcommand*\lineheight[1]{\fontsize{\fsize}{#1\fsize}\selectfont}%
  \ifx\svgwidth\undefined%
    \setlength{\unitlength}{35.43307087bp}%
    \ifx\svgscale\undefined%
      \relax%
    \else%
      \setlength{\unitlength}{\unitlength * \real{\svgscale}}%
    \fi%
  \else%
    \setlength{\unitlength}{\svgwidth}%
  \fi%
  \global\let\svgwidth\undefined%
  \global\let\svgscale\undefined%
  \makeatother%
  \begin{picture}(1,0.48)%
    \lineheight{1}%
    \setlength\tabcolsep{0pt}%
    \put(0,0){\includegraphics[width=\unitlength,page=1]{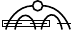}}%
  \end{picture}%
\endgroup%
},\\
        &\quad\;\;\;
        \centre{
\begingroup%
  \makeatletter%
  \providecommand\color[2][]{%
    \errmessage{(Inkscape) Color is used for the text in Inkscape, but the package 'color.sty' is not loaded}%
    \renewcommand\color[2][]{}%
  }%
  \providecommand\transparent[1]{%
    \errmessage{(Inkscape) Transparency is used (non-zero) for the text in Inkscape, but the package 'transparent.sty' is not loaded}%
    \renewcommand\transparent[1]{}%
  }%
  \providecommand\rotatebox[2]{#2}%
  \newcommand*\fsize{\dimexpr\f@size pt\relax}%
  \newcommand*\lineheight[1]{\fontsize{\fsize}{#1\fsize}\selectfont}%
  \ifx\svgwidth\undefined%
    \setlength{\unitlength}{39.68503937bp}%
    \ifx\svgscale\undefined%
      \relax%
    \else%
      \setlength{\unitlength}{\unitlength * \real{\svgscale}}%
    \fi%
  \else%
    \setlength{\unitlength}{\svgwidth}%
  \fi%
  \global\let\svgwidth\undefined%
  \global\let\svgscale\undefined%
  \makeatother%
  \begin{picture}(1,0.42857143)%
    \lineheight{1}%
    \setlength\tabcolsep{0pt}%
    \put(0,0){\includegraphics[width=\unitlength,page=1]{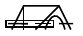}}%
  \end{picture}%
\endgroup%
},
        \centre{
\begingroup%
  \makeatletter%
  \providecommand\color[2][]{%
    \errmessage{(Inkscape) Color is used for the text in Inkscape, but the package 'color.sty' is not loaded}%
    \renewcommand\color[2][]{}%
  }%
  \providecommand\transparent[1]{%
    \errmessage{(Inkscape) Transparency is used (non-zero) for the text in Inkscape, but the package 'transparent.sty' is not loaded}%
    \renewcommand\transparent[1]{}%
  }%
  \providecommand\rotatebox[2]{#2}%
  \newcommand*\fsize{\dimexpr\f@size pt\relax}%
  \newcommand*\lineheight[1]{\fontsize{\fsize}{#1\fsize}\selectfont}%
  \ifx\svgwidth\undefined%
    \setlength{\unitlength}{39.68503937bp}%
    \ifx\svgscale\undefined%
      \relax%
    \else%
      \setlength{\unitlength}{\unitlength * \real{\svgscale}}%
    \fi%
  \else%
    \setlength{\unitlength}{\svgwidth}%
  \fi%
  \global\let\svgwidth\undefined%
  \global\let\svgscale\undefined%
  \makeatother%
  \begin{picture}(1,0.42857143)%
    \lineheight{1}%
    \setlength\tabcolsep{0pt}%
    \put(0,0){\includegraphics[width=\unitlength,page=1]{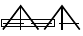}}%
  \end{picture}%
\endgroup%
}
        \} ,\\
        \mathfrak{C}^4_1&= \{
        \centre{
\begingroup%
  \makeatletter%
  \providecommand\color[2][]{%
    \errmessage{(Inkscape) Color is used for the text in Inkscape, but the package 'color.sty' is not loaded}%
    \renewcommand\color[2][]{}%
  }%
  \providecommand\transparent[1]{%
    \errmessage{(Inkscape) Transparency is used (non-zero) for the text in Inkscape, but the package 'transparent.sty' is not loaded}%
    \renewcommand\transparent[1]{}%
  }%
  \providecommand\rotatebox[2]{#2}%
  \newcommand*\fsize{\dimexpr\f@size pt\relax}%
  \newcommand*\lineheight[1]{\fontsize{\fsize}{#1\fsize}\selectfont}%
  \ifx\svgwidth\undefined%
    \setlength{\unitlength}{35.43307087bp}%
    \ifx\svgscale\undefined%
      \relax%
    \else%
      \setlength{\unitlength}{\unitlength * \real{\svgscale}}%
    \fi%
  \else%
    \setlength{\unitlength}{\svgwidth}%
  \fi%
  \global\let\svgwidth\undefined%
  \global\let\svgscale\undefined%
  \makeatother%
  \begin{picture}(1,0.48)%
    \lineheight{1}%
    \setlength\tabcolsep{0pt}%
    \put(0,0){\includegraphics[width=\unitlength,page=1]{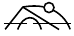}}%
  \end{picture}%
\endgroup%
},
        \centre{
\begingroup%
  \makeatletter%
  \providecommand\color[2][]{%
    \errmessage{(Inkscape) Color is used for the text in Inkscape, but the package 'color.sty' is not loaded}%
    \renewcommand\color[2][]{}%
  }%
  \providecommand\transparent[1]{%
    \errmessage{(Inkscape) Transparency is used (non-zero) for the text in Inkscape, but the package 'transparent.sty' is not loaded}%
    \renewcommand\transparent[1]{}%
  }%
  \providecommand\rotatebox[2]{#2}%
  \newcommand*\fsize{\dimexpr\f@size pt\relax}%
  \newcommand*\lineheight[1]{\fontsize{\fsize}{#1\fsize}\selectfont}%
  \ifx\svgwidth\undefined%
    \setlength{\unitlength}{35.43307087bp}%
    \ifx\svgscale\undefined%
      \relax%
    \else%
      \setlength{\unitlength}{\unitlength * \real{\svgscale}}%
    \fi%
  \else%
    \setlength{\unitlength}{\svgwidth}%
  \fi%
  \global\let\svgwidth\undefined%
  \global\let\svgscale\undefined%
  \makeatother%
  \begin{picture}(1,0.48)%
    \lineheight{1}%
    \setlength\tabcolsep{0pt}%
    \put(0,0){\includegraphics[width=\unitlength,page=1]{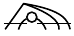}}%
  \end{picture}%
\endgroup%
}\}.
    \end{split}
    \end{gather*}
    Therefore, we have
     \begin{gather}\label{Tor4A4}
         \Tor_*^{\catLie}(S_{1^4}[4]^{\vee},\beta(A_4))=0.
    \end{gather}

    For $t=5$, the chain complex $C^5(A_4)_{\bullet}$ is
    \begin{gather*}
        \cdots\to 0\to \k^{\oplus 4}\xrightarrow{d^5_3} \k^{\oplus 5}\xrightarrow{d^5_2} \k\to 0,
    \end{gather*}
    where
    \begin{gather*} 
        d^5_3=\begin{pmatrix}
            1&-1&0&0\\
            0&0&0&1/3\\
            0&1/3&2/3&0\\
            0&0&0&2/3\\
            0&-2/3&1/3&0
        \end{pmatrix},\quad
        d^5_2=\begin{pmatrix}
            0&2&0&-1&0
        \end{pmatrix}
    \end{gather*}
     with respect to 
     the bases $\mathfrak{C}^5_r$ of $C^5(A_4)_r$ with $1\le r\le 3$.
    Here, we have
    \begin{gather*}
    \begin{split}
        \mathfrak{C}^5_3&=\{\centre{
\begingroup%
  \makeatletter%
  \providecommand\color[2][]{%
    \errmessage{(Inkscape) Color is used for the text in Inkscape, but the package 'color.sty' is not loaded}%
    \renewcommand\color[2][]{}%
  }%
  \providecommand\transparent[1]{%
    \errmessage{(Inkscape) Transparency is used (non-zero) for the text in Inkscape, but the package 'transparent.sty' is not loaded}%
    \renewcommand\transparent[1]{}%
  }%
  \providecommand\rotatebox[2]{#2}%
  \newcommand*\fsize{\dimexpr\f@size pt\relax}%
  \newcommand*\lineheight[1]{\fontsize{\fsize}{#1\fsize}\selectfont}%
  \ifx\svgwidth\undefined%
    \setlength{\unitlength}{51.02362205bp}%
    \ifx\svgscale\undefined%
      \relax%
    \else%
      \setlength{\unitlength}{\unitlength * \real{\svgscale}}%
    \fi%
  \else%
    \setlength{\unitlength}{\svgwidth}%
  \fi%
  \global\let\svgwidth\undefined%
  \global\let\svgscale\undefined%
  \makeatother%
  \begin{picture}(1,0.33333333)%
    \lineheight{1}%
    \setlength\tabcolsep{0pt}%
    \put(0,0){\includegraphics[width=\unitlength,page=1]{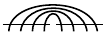}}%
  \end{picture}%
\endgroup%
},
        \centre{
\begingroup%
  \makeatletter%
  \providecommand\color[2][]{%
    \errmessage{(Inkscape) Color is used for the text in Inkscape, but the package 'color.sty' is not loaded}%
    \renewcommand\color[2][]{}%
  }%
  \providecommand\transparent[1]{%
    \errmessage{(Inkscape) Transparency is used (non-zero) for the text in Inkscape, but the package 'transparent.sty' is not loaded}%
    \renewcommand\transparent[1]{}%
  }%
  \providecommand\rotatebox[2]{#2}%
  \newcommand*\fsize{\dimexpr\f@size pt\relax}%
  \newcommand*\lineheight[1]{\fontsize{\fsize}{#1\fsize}\selectfont}%
  \ifx\svgwidth\undefined%
    \setlength{\unitlength}{51.02362205bp}%
    \ifx\svgscale\undefined%
      \relax%
    \else%
      \setlength{\unitlength}{\unitlength * \real{\svgscale}}%
    \fi%
  \else%
    \setlength{\unitlength}{\svgwidth}%
  \fi%
  \global\let\svgwidth\undefined%
  \global\let\svgscale\undefined%
  \makeatother%
  \begin{picture}(1,0.33333333)%
    \lineheight{1}%
    \setlength\tabcolsep{0pt}%
    \put(0,0){\includegraphics[width=\unitlength,page=1]{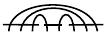}}%
  \end{picture}%
\endgroup%
},
        \centre{
\begingroup%
  \makeatletter%
  \providecommand\color[2][]{%
    \errmessage{(Inkscape) Color is used for the text in Inkscape, but the package 'color.sty' is not loaded}%
    \renewcommand\color[2][]{}%
  }%
  \providecommand\transparent[1]{%
    \errmessage{(Inkscape) Transparency is used (non-zero) for the text in Inkscape, but the package 'transparent.sty' is not loaded}%
    \renewcommand\transparent[1]{}%
  }%
  \providecommand\rotatebox[2]{#2}%
  \newcommand*\fsize{\dimexpr\f@size pt\relax}%
  \newcommand*\lineheight[1]{\fontsize{\fsize}{#1\fsize}\selectfont}%
  \ifx\svgwidth\undefined%
    \setlength{\unitlength}{51.02362205bp}%
    \ifx\svgscale\undefined%
      \relax%
    \else%
      \setlength{\unitlength}{\unitlength * \real{\svgscale}}%
    \fi%
  \else%
    \setlength{\unitlength}{\svgwidth}%
  \fi%
  \global\let\svgwidth\undefined%
  \global\let\svgscale\undefined%
  \makeatother%
  \begin{picture}(1,0.33333333)%
    \lineheight{1}%
    \setlength\tabcolsep{0pt}%
    \put(0,0){\includegraphics[width=\unitlength,page=1]{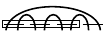}}%
  \end{picture}%
\endgroup%
},
        \centre{
\begingroup%
  \makeatletter%
  \providecommand\color[2][]{%
    \errmessage{(Inkscape) Color is used for the text in Inkscape, but the package 'color.sty' is not loaded}%
    \renewcommand\color[2][]{}%
  }%
  \providecommand\transparent[1]{%
    \errmessage{(Inkscape) Transparency is used (non-zero) for the text in Inkscape, but the package 'transparent.sty' is not loaded}%
    \renewcommand\transparent[1]{}%
  }%
  \providecommand\rotatebox[2]{#2}%
  \newcommand*\fsize{\dimexpr\f@size pt\relax}%
  \newcommand*\lineheight[1]{\fontsize{\fsize}{#1\fsize}\selectfont}%
  \ifx\svgwidth\undefined%
    \setlength{\unitlength}{51.02362205bp}%
    \ifx\svgscale\undefined%
      \relax%
    \else%
      \setlength{\unitlength}{\unitlength * \real{\svgscale}}%
    \fi%
  \else%
    \setlength{\unitlength}{\svgwidth}%
  \fi%
  \global\let\svgwidth\undefined%
  \global\let\svgscale\undefined%
  \makeatother%
  \begin{picture}(1,0.33333333)%
    \lineheight{1}%
    \setlength\tabcolsep{0pt}%
    \put(0,0){\includegraphics[width=\unitlength,page=1]{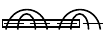}}%
  \end{picture}%
\endgroup%
}
        \} ,\\
        \mathfrak{C}^5_2&=\{
        \centre{
\begingroup%
  \makeatletter%
  \providecommand\color[2][]{%
    \errmessage{(Inkscape) Color is used for the text in Inkscape, but the package 'color.sty' is not loaded}%
    \renewcommand\color[2][]{}%
  }%
  \providecommand\transparent[1]{%
    \errmessage{(Inkscape) Transparency is used (non-zero) for the text in Inkscape, but the package 'transparent.sty' is not loaded}%
    \renewcommand\transparent[1]{}%
  }%
  \providecommand\rotatebox[2]{#2}%
  \newcommand*\fsize{\dimexpr\f@size pt\relax}%
  \newcommand*\lineheight[1]{\fontsize{\fsize}{#1\fsize}\selectfont}%
  \ifx\svgwidth\undefined%
    \setlength{\unitlength}{45.35433071bp}%
    \ifx\svgscale\undefined%
      \relax%
    \else%
      \setlength{\unitlength}{\unitlength * \real{\svgscale}}%
    \fi%
  \else%
    \setlength{\unitlength}{\svgwidth}%
  \fi%
  \global\let\svgwidth\undefined%
  \global\let\svgscale\undefined%
  \makeatother%
  \begin{picture}(1,0.375)%
    \lineheight{1}%
    \setlength\tabcolsep{0pt}%
    \put(0,0){\includegraphics[width=\unitlength,page=1]{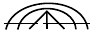}}%
  \end{picture}%
\endgroup%
},
        \centre{
\begingroup%
  \makeatletter%
  \providecommand\color[2][]{%
    \errmessage{(Inkscape) Color is used for the text in Inkscape, but the package 'color.sty' is not loaded}%
    \renewcommand\color[2][]{}%
  }%
  \providecommand\transparent[1]{%
    \errmessage{(Inkscape) Transparency is used (non-zero) for the text in Inkscape, but the package 'transparent.sty' is not loaded}%
    \renewcommand\transparent[1]{}%
  }%
  \providecommand\rotatebox[2]{#2}%
  \newcommand*\fsize{\dimexpr\f@size pt\relax}%
  \newcommand*\lineheight[1]{\fontsize{\fsize}{#1\fsize}\selectfont}%
  \ifx\svgwidth\undefined%
    \setlength{\unitlength}{45.35433071bp}%
    \ifx\svgscale\undefined%
      \relax%
    \else%
      \setlength{\unitlength}{\unitlength * \real{\svgscale}}%
    \fi%
  \else%
    \setlength{\unitlength}{\svgwidth}%
  \fi%
  \global\let\svgwidth\undefined%
  \global\let\svgscale\undefined%
  \makeatother%
  \begin{picture}(1,0.375)%
    \lineheight{1}%
    \setlength\tabcolsep{0pt}%
    \put(0,0){\includegraphics[width=\unitlength,page=1]{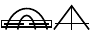}}%
  \end{picture}%
\endgroup%
},
        \centre{
\begingroup%
  \makeatletter%
  \providecommand\color[2][]{%
    \errmessage{(Inkscape) Color is used for the text in Inkscape, but the package 'color.sty' is not loaded}%
    \renewcommand\color[2][]{}%
  }%
  \providecommand\transparent[1]{%
    \errmessage{(Inkscape) Transparency is used (non-zero) for the text in Inkscape, but the package 'transparent.sty' is not loaded}%
    \renewcommand\transparent[1]{}%
  }%
  \providecommand\rotatebox[2]{#2}%
  \newcommand*\fsize{\dimexpr\f@size pt\relax}%
  \newcommand*\lineheight[1]{\fontsize{\fsize}{#1\fsize}\selectfont}%
  \ifx\svgwidth\undefined%
    \setlength{\unitlength}{45.35433071bp}%
    \ifx\svgscale\undefined%
      \relax%
    \else%
      \setlength{\unitlength}{\unitlength * \real{\svgscale}}%
    \fi%
  \else%
    \setlength{\unitlength}{\svgwidth}%
  \fi%
  \global\let\svgwidth\undefined%
  \global\let\svgscale\undefined%
  \makeatother%
  \begin{picture}(1,0.375)%
    \lineheight{1}%
    \setlength\tabcolsep{0pt}%
    \put(0,0){\includegraphics[width=\unitlength,page=1]{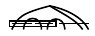}}%
  \end{picture}%
\endgroup%
},
        \centre{
\begingroup%
  \makeatletter%
  \providecommand\color[2][]{%
    \errmessage{(Inkscape) Color is used for the text in Inkscape, but the package 'color.sty' is not loaded}%
    \renewcommand\color[2][]{}%
  }%
  \providecommand\transparent[1]{%
    \errmessage{(Inkscape) Transparency is used (non-zero) for the text in Inkscape, but the package 'transparent.sty' is not loaded}%
    \renewcommand\transparent[1]{}%
  }%
  \providecommand\rotatebox[2]{#2}%
  \newcommand*\fsize{\dimexpr\f@size pt\relax}%
  \newcommand*\lineheight[1]{\fontsize{\fsize}{#1\fsize}\selectfont}%
  \ifx\svgwidth\undefined%
    \setlength{\unitlength}{45.35433071bp}%
    \ifx\svgscale\undefined%
      \relax%
    \else%
      \setlength{\unitlength}{\unitlength * \real{\svgscale}}%
    \fi%
  \else%
    \setlength{\unitlength}{\svgwidth}%
  \fi%
  \global\let\svgwidth\undefined%
  \global\let\svgscale\undefined%
  \makeatother%
  \begin{picture}(1,0.375)%
    \lineheight{1}%
    \setlength\tabcolsep{0pt}%
    \put(0,0){\includegraphics[width=\unitlength,page=1]{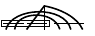}}%
  \end{picture}%
\endgroup%
},
        \centre{
\begingroup%
  \makeatletter%
  \providecommand\color[2][]{%
    \errmessage{(Inkscape) Color is used for the text in Inkscape, but the package 'color.sty' is not loaded}%
    \renewcommand\color[2][]{}%
  }%
  \providecommand\transparent[1]{%
    \errmessage{(Inkscape) Transparency is used (non-zero) for the text in Inkscape, but the package 'transparent.sty' is not loaded}%
    \renewcommand\transparent[1]{}%
  }%
  \providecommand\rotatebox[2]{#2}%
  \newcommand*\fsize{\dimexpr\f@size pt\relax}%
  \newcommand*\lineheight[1]{\fontsize{\fsize}{#1\fsize}\selectfont}%
  \ifx\svgwidth\undefined%
    \setlength{\unitlength}{45.35433071bp}%
    \ifx\svgscale\undefined%
      \relax%
    \else%
      \setlength{\unitlength}{\unitlength * \real{\svgscale}}%
    \fi%
  \else%
    \setlength{\unitlength}{\svgwidth}%
  \fi%
  \global\let\svgwidth\undefined%
  \global\let\svgscale\undefined%
  \makeatother%
  \begin{picture}(1,0.375)%
    \lineheight{1}%
    \setlength\tabcolsep{0pt}%
    \put(0,0){\includegraphics[width=\unitlength,page=1]{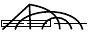}}%
  \end{picture}%
\endgroup%
}
        \} ,\\
        \mathfrak{C}^5_1&= \{\centre{
\begingroup%
  \makeatletter%
  \providecommand\color[2][]{%
    \errmessage{(Inkscape) Color is used for the text in Inkscape, but the package 'color.sty' is not loaded}%
    \renewcommand\color[2][]{}%
  }%
  \providecommand\transparent[1]{%
    \errmessage{(Inkscape) Transparency is used (non-zero) for the text in Inkscape, but the package 'transparent.sty' is not loaded}%
    \renewcommand\transparent[1]{}%
  }%
  \providecommand\rotatebox[2]{#2}%
  \newcommand*\fsize{\dimexpr\f@size pt\relax}%
  \newcommand*\lineheight[1]{\fontsize{\fsize}{#1\fsize}\selectfont}%
  \ifx\svgwidth\undefined%
    \setlength{\unitlength}{39.68503937bp}%
    \ifx\svgscale\undefined%
      \relax%
    \else%
      \setlength{\unitlength}{\unitlength * \real{\svgscale}}%
    \fi%
  \else%
    \setlength{\unitlength}{\svgwidth}%
  \fi%
  \global\let\svgwidth\undefined%
  \global\let\svgscale\undefined%
  \makeatother%
  \begin{picture}(1,0.42857143)%
    \lineheight{1}%
    \setlength\tabcolsep{0pt}%
    \put(0,0){\includegraphics[width=\unitlength,page=1]{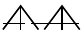}}%
  \end{picture}%
\endgroup%
}\}.
    \end{split}
    \end{gather*}
    Therefore, we have
     \begin{gather}\label{Tor5A4}
         \Tor_*^{\catLie}(S_{1^5}[5]^{\vee},\beta(A_4))=0.
    \end{gather}

     For $t=6$, the chain complex $C^6(A_4)_{\bullet}$ is
    \begin{gather*}
        \cdots\to 0\to \k\xrightarrow[\cong]{d^6_2} \k\to 0.
    \end{gather*}
    Therefore, we have
     \begin{gather}\label{Tor6A4}
         \Tor_*^{\catLie}(S_{1^6}[6]^{\vee},\beta(A_4))=0.
    \end{gather}

    For $t=7,8$, the chain groups are trivial, and thus the statement follows from \eqref{HandTorforAd}, \eqref{Tor0Ad}, \eqref{Tor1A4}, \eqref{Tor2A4}, \eqref{Tor3A4}, \eqref{Tor4A4}, \eqref{Tor5A4} and \eqref{Tor6A4}.
\end{proof}

\subsection{The structure of $\Tor^{\catLie}_*(S_1[1]^{\vee},\beta(A))$}\label{subsectiont=1}

Here, we study
the structure of the bigraded vector space 
\begin{gather*}
    \Tor^{\catLie}_*(S_1[1]^{\vee},\beta(A))=\bigoplus_{r\ge 0}\bigoplus_{d\ge 0} \Tor^{\catLie}_r(S_1[1]^{\vee},\beta(A_d)),
\end{gather*} 
where elements of $\Tor^{\catLie}_r(S_1[1]^{\vee},\beta(A_d))$ are said to have degree $r$ and weight $d$.

For $i\ge 1,d\ge 0$, let $J^c_d(i)$ denote the space of connected open Jacobi diagrams with $i$ univalent vertices colored by $1,\cdots, i$, of degree $d$, which we shall call the weight.
Let $V=\bigoplus_{i\ge 1}\bigoplus_{d\ge 0} V_{i,d}$ be the bigraded vector space with 
\begin{gather*}
    V_{i,d}:=J^c_d(i)^{\sgn}
    =\{\,v\in J^c_d(i)\mid \sigma\cdot v=\sgn(\sigma)v\ \text{for all }\sigma\in\gpS_i\,\},
\end{gather*}
where elements of $V_{i,d}$ are said to have degree $i$ and weight $d$.
Let $\Sym^{>0}(V)$ be the graded-symmetric (non-unital) algebra freely generated by $V$ with respect to the degree. Then $\Sym^{>0}(V)=\bigoplus_{i\ge 1}\bigoplus_{d\ge 0} \Sym^{>0}(V)_{i,d}$ is bigraded, and for $x\in V_{i,d}, y\in V_{i',d'}$, we have 
\begin{gather*}
    xy=(-1)^{i i'}yx\in \Sym^{>0}(V)_{i+i',d+d'}.
\end{gather*}
Note that the weight does not affect the sign.

Set $g_{i,d}=\dim_{\k}V_{i,d}$.
It follows from the computation by Bar-Natan in \cite{Bar-Natan} that for $d\le 7$, we have $g_{i,d}=0$ unless $i=3$ or $(i,d)=(7,7)$, and $g_{3,2}=g_{3,3}=g_{3,4}=1$, $g_{3,5}=g_{3,6}=2$, $g_{3,7}=3$, and $g_{7,7}=1$.
It is easy to see that $g_{3,d}\ge 1$ for $d\ge 2$.

\begin{proposition}\label{LambdaTort=1}
We have a canonical linear isomorphism
\begin{gather*}
    \iota: \Sym^{>0}(V) \xrightarrow{\cong} \Tor^{\catLie}_*(S_1[1]^{\vee},\beta(A)),
\end{gather*}    
which decreases degree by $1$ and preserves the weight.
\end{proposition}

\begin{proof}
    For each $r\ge 0,d\ge 0$, we claim that 
    \begin{gather}\label{Tort=1}
    \Tor^{\catLie}_{r}(S_1[1]^{\vee},\beta(A_d))\cong C^1(A_d)_{r}.
    \end{gather}

    Indeed, for $r=0$, since $C^1(A_d)_{0}\cong J_d(1)\cong 0$, we have $\Tor^{\catLie}_{0}(S_1[1]^{\vee},\beta(A_d))=0=C^1(A_d)_{0}$.
    For $r\ge 1$, since we have $C^1(A_d)_{r}\cong S_{1^{r+1}}\otimes_{\k[\gpS_{r+1}]} J_d(r+1)$, any element of $C^1(A_d)_{r}$ is a linear combination of elements of the form $\centre{
\begingroup%
  \makeatletter%
  \providecommand\color[2][]{%
    \errmessage{(Inkscape) Color is used for the text in Inkscape, but the package 'color.sty' is not loaded}%
    \renewcommand\color[2][]{}%
  }%
  \providecommand\transparent[1]{%
    \errmessage{(Inkscape) Transparency is used (non-zero) for the text in Inkscape, but the package 'transparent.sty' is not loaded}%
    \renewcommand\transparent[1]{}%
  }%
  \providecommand\rotatebox[2]{#2}%
  \newcommand*\fsize{\dimexpr\f@size pt\relax}%
  \newcommand*\lineheight[1]{\fontsize{\fsize}{#1\fsize}\selectfont}%
  \ifx\svgwidth\undefined%
    \setlength{\unitlength}{45.35433071bp}%
    \ifx\svgscale\undefined%
      \relax%
    \else%
      \setlength{\unitlength}{\unitlength * \real{\svgscale}}%
    \fi%
  \else%
    \setlength{\unitlength}{\svgwidth}%
  \fi%
  \global\let\svgwidth\undefined%
  \global\let\svgscale\undefined%
  \makeatother%
  \begin{picture}(1,0.5625)%
    \lineheight{1}%
    \setlength\tabcolsep{0pt}%
    \put(0,0){\includegraphics[width=\unitlength,page=1]{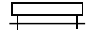}}%
    \put(0.45014,0.42569341){\makebox(0,0)[lt]{\lineheight{1.25}\smash{\begin{tabular}[t]{l}\footnotesize{$x$}\end{tabular}}}}%
    \put(0,0){\includegraphics[width=\unitlength,page=2]{x.pdf}}%
    \put(0.29939604,0.00803727){\makebox(0,0)[lt]{\lineheight{1.25}\smash{\begin{tabular}[t]{l}\footnotesize{$r+1$}\end{tabular}}}}%
  \end{picture}%
\endgroup%
}$ with $x$ an open Jacobi diagram of degree $d$ with $r+1$ univalent vertices.
    We have
    \begin{gather*}
        d(x)=\centre{
\begingroup%
  \makeatletter%
  \providecommand\color[2][]{%
    \errmessage{(Inkscape) Color is used for the text in Inkscape, but the package 'color.sty' is not loaded}%
    \renewcommand\color[2][]{}%
  }%
  \providecommand\transparent[1]{%
    \errmessage{(Inkscape) Transparency is used (non-zero) for the text in Inkscape, but the package 'transparent.sty' is not loaded}%
    \renewcommand\transparent[1]{}%
  }%
  \providecommand\rotatebox[2]{#2}%
  \newcommand*\fsize{\dimexpr\f@size pt\relax}%
  \newcommand*\lineheight[1]{\fontsize{\fsize}{#1\fsize}\selectfont}%
  \ifx\svgwidth\undefined%
    \setlength{\unitlength}{45.35433071bp}%
    \ifx\svgscale\undefined%
      \relax%
    \else%
      \setlength{\unitlength}{\unitlength * \real{\svgscale}}%
    \fi%
  \else%
    \setlength{\unitlength}{\svgwidth}%
  \fi%
  \global\let\svgwidth\undefined%
  \global\let\svgscale\undefined%
  \makeatother%
  \begin{picture}(1,0.75)%
    \lineheight{1}%
    \setlength\tabcolsep{0pt}%
    \put(0,0){\includegraphics[width=\unitlength,page=1]{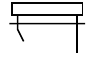}}%
    \put(0.45014,0.61319341){\makebox(0,0)[lt]{\lineheight{1.25}\smash{\begin{tabular}[t]{l}\footnotesize{$x$}\end{tabular}}}}%
    \put(0,0){\includegraphics[width=\unitlength,page=2]{dx.pdf}}%
    \put(0.48942724,-0.00721204){\makebox(0,0)[lt]{\lineheight{1.25}\smash{\begin{tabular}[t]{l}\footnotesize{$r$}\end{tabular}}}}%
    \put(0,0){\includegraphics[width=\unitlength,page=3]{dx.pdf}}%
  \end{picture}%
\endgroup%
}
        =\frac{1}{r}\centre{
\begingroup%
  \makeatletter%
  \providecommand\color[2][]{%
    \errmessage{(Inkscape) Color is used for the text in Inkscape, but the package 'color.sty' is not loaded}%
    \renewcommand\color[2][]{}%
  }%
  \providecommand\transparent[1]{%
    \errmessage{(Inkscape) Transparency is used (non-zero) for the text in Inkscape, but the package 'transparent.sty' is not loaded}%
    \renewcommand\transparent[1]{}%
  }%
  \providecommand\rotatebox[2]{#2}%
  \newcommand*\fsize{\dimexpr\f@size pt\relax}%
  \newcommand*\lineheight[1]{\fontsize{\fsize}{#1\fsize}\selectfont}%
  \ifx\svgwidth\undefined%
    \setlength{\unitlength}{45.35433071bp}%
    \ifx\svgscale\undefined%
      \relax%
    \else%
      \setlength{\unitlength}{\unitlength * \real{\svgscale}}%
    \fi%
  \else%
    \setlength{\unitlength}{\svgwidth}%
  \fi%
  \global\let\svgwidth\undefined%
  \global\let\svgscale\undefined%
  \makeatother%
  \begin{picture}(1,0.75)%
    \lineheight{1}%
    \setlength\tabcolsep{0pt}%
    \put(0,0){\includegraphics[width=\unitlength,page=1]{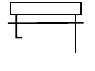}}%
    \put(0.43448558,0.61963166){\makebox(0,0)[lt]{\lineheight{1.25}\smash{\begin{tabular}[t]{l}\footnotesize{$x$}\end{tabular}}}}%
    \put(0,0){\includegraphics[width=\unitlength,page=2]{dxbox.pdf}}%
    \put(0.48743063,-0.00772864){\makebox(0,0)[lt]{\lineheight{1.25}\smash{\begin{tabular}[t]{l}\footnotesize{$r$}\end{tabular}}}}%
    \put(0,0){\includegraphics[width=\unitlength,page=3]{dxbox.pdf}}%
  \end{picture}%
\endgroup%
},
    \end{gather*}
   where $\centre{
\begingroup%
  \makeatletter%
  \providecommand\color[2][]{%
    \errmessage{(Inkscape) Color is used for the text in Inkscape, but the package 'color.sty' is not loaded}%
    \renewcommand\color[2][]{}%
  }%
  \providecommand\transparent[1]{%
    \errmessage{(Inkscape) Transparency is used (non-zero) for the text in Inkscape, but the package 'transparent.sty' is not loaded}%
    \renewcommand\transparent[1]{}%
  }%
  \providecommand\rotatebox[2]{#2}%
  \newcommand*\fsize{\dimexpr\f@size pt\relax}%
  \newcommand*\lineheight[1]{\fontsize{\fsize}{#1\fsize}\selectfont}%
  \ifx\svgwidth\undefined%
    \setlength{\unitlength}{45.35433071bp}%
    \ifx\svgscale\undefined%
      \relax%
    \else%
      \setlength{\unitlength}{\unitlength * \real{\svgscale}}%
    \fi%
  \else%
    \setlength{\unitlength}{\svgwidth}%
  \fi%
  \global\let\svgwidth\undefined%
  \global\let\svgscale\undefined%
  \makeatother%
  \begin{picture}(1,0.5625)%
    \lineheight{1}%
    \setlength\tabcolsep{0pt}%
    \put(0,0){\includegraphics[width=\unitlength,page=1]{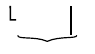}}%
    \put(0.45347899,-0.00536835){\makebox(0,0)[lt]{\lineheight{1.25}\smash{\begin{tabular}[t]{l}\footnotesize{$r$}\end{tabular}}}}%
    \put(0,0){\includegraphics[width=\unitlength,page=2]{box.pdf}}%
  \end{picture}%
\endgroup%
}=\sum_{j=1}^{r}\centre{
\begingroup%
  \makeatletter%
  \providecommand\color[2][]{%
    \errmessage{(Inkscape) Color is used for the text in Inkscape, but the package 'color.sty' is not loaded}%
    \renewcommand\color[2][]{}%
  }%
  \providecommand\transparent[1]{%
    \errmessage{(Inkscape) Transparency is used (non-zero) for the text in Inkscape, but the package 'transparent.sty' is not loaded}%
    \renewcommand\transparent[1]{}%
  }%
  \providecommand\rotatebox[2]{#2}%
  \newcommand*\fsize{\dimexpr\f@size pt\relax}%
  \newcommand*\lineheight[1]{\fontsize{\fsize}{#1\fsize}\selectfont}%
  \ifx\svgwidth\undefined%
    \setlength{\unitlength}{34.01574803bp}%
    \ifx\svgscale\undefined%
      \relax%
    \else%
      \setlength{\unitlength}{\unitlength * \real{\svgscale}}%
    \fi%
  \else%
    \setlength{\unitlength}{\svgwidth}%
  \fi%
  \global\let\svgwidth\undefined%
  \global\let\svgscale\undefined%
  \makeatother%
  \begin{picture}(1,0.75)%
    \lineheight{1}%
    \setlength\tabcolsep{0pt}%
    \put(0,0){\includegraphics[width=\unitlength,page=1]{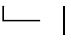}}%
    \put(0.50921182,0.02250799){\makebox(0,0)[lt]{\lineheight{1.25}\smash{\begin{tabular}[t]{l}\footnotesize{$j$}\end{tabular}}}}%
    \put(0,0){\includegraphics[width=\unitlength,page=2]{boxi.pdf}}%
  \end{picture}%
\endgroup%
}$, which is known as the \emph{box notation}.
   It follows from the AS and IHX relations that the box notation can be slid across trivalent vertices, and thus we have 
    \begin{gather*}
        \centre{}=0.
    \end{gather*}
    Therefore, we obtain $d(x)=0$ for any $x\in C^1(A_d)_{r}$, which implies \eqref{Tort=1}.
    
    We have a canonical linear map
    \begin{gather*}
        \iota_{i,d}: \Sym^{>0}(V)_{i,d}\to \Tor^{\catLie}_{i-1}(S_1[1]^{\vee},\beta(A_d)),
    \end{gather*}
    which is defined for $x_1\in V_{i_1,d_1},\cdots ,x_m\in V_{i_m,d_m}$ with $i_1+\cdots +i_m=i$, $d_1+\cdots+d_m=d$, $i_1,\cdots, i_m\ge 1, d_1,\cdots,d_m\ge 0$
    by
    \begin{gather*}
        \iota_{i,d}(x_1 \cdots  x_m)=\centre{
\begingroup%
  \makeatletter%
  \providecommand\color[2][]{%
    \errmessage{(Inkscape) Color is used for the text in Inkscape, but the package 'color.sty' is not loaded}%
    \renewcommand\color[2][]{}%
  }%
  \providecommand\transparent[1]{%
    \errmessage{(Inkscape) Transparency is used (non-zero) for the text in Inkscape, but the package 'transparent.sty' is not loaded}%
    \renewcommand\transparent[1]{}%
  }%
  \providecommand\rotatebox[2]{#2}%
  \newcommand*\fsize{\dimexpr\f@size pt\relax}%
  \newcommand*\lineheight[1]{\fontsize{\fsize}{#1\fsize}\selectfont}%
  \ifx\svgwidth\undefined%
    \setlength{\unitlength}{85.03937008bp}%
    \ifx\svgscale\undefined%
      \relax%
    \else%
      \setlength{\unitlength}{\unitlength * \real{\svgscale}}%
    \fi%
  \else%
    \setlength{\unitlength}{\svgwidth}%
  \fi%
  \global\let\svgwidth\undefined%
  \global\let\svgscale\undefined%
  \makeatother%
  \begin{picture}(1,0.3)%
    \lineheight{1}%
    \setlength\tabcolsep{0pt}%
    \put(0,0){\includegraphics[width=\unitlength,page=1]{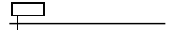}}%
    \put(0.09398258,0.22412305){\makebox(0,0)[lt]{\lineheight{1.25}\smash{\begin{tabular}[t]{l}\footnotesize{$x_1$}\end{tabular}}}}%
    \put(0,0){\includegraphics[width=\unitlength,page=2]{xconnected.pdf}}%
    \put(0.1130782,0.0075511){\makebox(0,0)[lt]{\lineheight{1.25}\smash{\begin{tabular}[t]{l}\footnotesize{$i_1$}\end{tabular}}}}%
    \put(0,0){\includegraphics[width=\unitlength,page=3]{xconnected.pdf}}%
    \put(0.7777153,0.22520278){\makebox(0,0)[lt]{\lineheight{1.25}\smash{\begin{tabular}[t]{l}\footnotesize{$x_m$}\end{tabular}}}}%
    \put(0,0){\includegraphics[width=\unitlength,page=4]{xconnected.pdf}}%
    \put(0.79548823,0.00900319){\makebox(0,0)[lt]{\lineheight{1.25}\smash{\begin{tabular}[t]{l}\footnotesize{$i_m$}\end{tabular}}}}%
  \end{picture}%
\endgroup%
}\in \Tor^{\catLie}_{i-1}(S_1[1]^{\vee},\beta(A_d))\cong C^1(A_d)_{i-1}.
    \end{gather*}
    The map $\iota_{i,d}$ is well defined since exchanging $x_j$ and $x_{j+1}$ in $C^1(A_d)_{i-1}$ yields the sign $(-1)^{i_j i_{j+1}}$ for $1\le j\le m-1$.
    Since any open Jacobi diagram is a disjoint union of connected open Jacobi diagrams, the element $\centre{
\begingroup%
  \makeatletter%
  \providecommand\color[2][]{%
    \errmessage{(Inkscape) Color is used for the text in Inkscape, but the package 'color.sty' is not loaded}%
    \renewcommand\color[2][]{}%
  }%
  \providecommand\transparent[1]{%
    \errmessage{(Inkscape) Transparency is used (non-zero) for the text in Inkscape, but the package 'transparent.sty' is not loaded}%
    \renewcommand\transparent[1]{}%
  }%
  \providecommand\rotatebox[2]{#2}%
  \newcommand*\fsize{\dimexpr\f@size pt\relax}%
  \newcommand*\lineheight[1]{\fontsize{\fsize}{#1\fsize}\selectfont}%
  \ifx\svgwidth\undefined%
    \setlength{\unitlength}{45.35433071bp}%
    \ifx\svgscale\undefined%
      \relax%
    \else%
      \setlength{\unitlength}{\unitlength * \real{\svgscale}}%
    \fi%
  \else%
    \setlength{\unitlength}{\svgwidth}%
  \fi%
  \global\let\svgwidth\undefined%
  \global\let\svgscale\undefined%
  \makeatother%
  \begin{picture}(1,0.5625)%
    \lineheight{1}%
    \setlength\tabcolsep{0pt}%
    \put(0,0){\includegraphics[width=\unitlength,page=1]{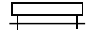}}%
    \put(0.45014,0.42569341){\makebox(0,0)[lt]{\lineheight{1.25}\smash{\begin{tabular}[t]{l}\footnotesize{$x$}\end{tabular}}}}%
    \put(0,0){\includegraphics[width=\unitlength,page=2]{xi.pdf}}%
    \put(0.45680258,0.01365894){\makebox(0,0)[lt]{\lineheight{1.25}\smash{\begin{tabular}[t]{l}\footnotesize{$i$}\end{tabular}}}}%
  \end{picture}%
\endgroup%
}$ of $C^1(A_d)_{i-1}$ is actually of the form $\centre{}$
    for some $x_1\in J_{d_1}^c(i_1)^{\sgn},\cdots, x_m\in J_{d_m}^c(i_m)^{\sgn}$ such that $i_1+\cdots +i_m=i$, $d_1+\cdots +d_m=d$.
    Here, $x$ determines $(x_1,\cdots, x_m)$ uniquely up to permutation, and the permutation exchanging $x_j$ and $x_{j+1}$ yields the sign $(-1)^{i_j i_{j+1}}$ for $1\le j\le m-1$. 
    Therefore, $x$ determines an element $x_1 \cdots x_m$ of $\Sym^{>0}(V)$, and this gives the inverse of the map $\iota_{i,d}$.
    Letting $\iota=\bigoplus_{i\ge 1,d\ge 0}\iota_{i,d}$ completes the proof.
\end{proof}

Let 
\begin{gather*} \varinjlim_{n}H_{*}(\Aut(F_n),A(n))=\bigoplus_{i\ge 0}\bigoplus_{d\ge 0}\varinjlim_{n}H_{i}(\Aut(F_n),A_d(n)). 
\end{gather*}
By combining Proposition~\ref{LambdaTort=1} with \eqref{HandTorforAd}, we obtain the following corollary.

\begin{corollary}\label{non-trivialityofH*AutAd}
    We have an injective morphism of bigraded vector spaces
    $$\Sym^{>0}(V)\hookrightarrow \varinjlim_{n}H_{*}(\Aut(F_n),A(n)).$$
    In particular, for $d\ge 2$, we have $$\varinjlim_{n}H_3(\Aut(F_n),A_d(n))\neq 0.$$
\end{corollary}

\begin{remark}
    The bigraded vector space $\varinjlim_{n}H_{*}(\Aut(F_n),A(n))$ admits a canonical algebra structure induced by the cross product
    \begin{gather*}
    \begin{split}
     H_{i}(\Aut(F_n),A_d(n))\times H_{j}(\Aut(F_{n'}),A_{d'}(n')) \to H_{i+j}(\Aut(F_n)\times \Aut(F_{n'}),A_d(n)\otimes A_{d'}(n')),
    \end{split}
    \end{gather*}
    the group homomorphism
    \begin{gather*}
        \Aut(F_n)\times \Aut(F_{n'})\to \Aut(F_{n+n'})
    \end{gather*}
    and the $\k$-linear map
    \begin{gather*}
    A_d(n)\otimes A_{d'}(n')\to A_{d+d'}(n+n')
    \end{gather*}
    defined by concatenation of Jacobi diagrams on oriented arcs.
    The injective morphism in Corollary~\ref{non-trivialityofH*AutAd} does not seem to be an algebra morphism with respect to this algebra structure.
\end{remark}

\appendix
\section{Unstable case: $n=2$}\label{appendixn=2}

In this appendix, we study the unstable case $n=2$ for $d=2$.
In this case, we have $\Out(F_2)=\GL(2,\Z)$.
Since the Outer space deformation retracts to a one-dimensional complex, the (twisted) cohomology of $\Out(F_2)$ vanishes in degrees $\ge 2$.
Moreover, thanks to the Eichler--Shimura isomorphism, the first cohomology of $\GL(2,\Z)$ with coefficients in polynomial representations is computed as follows.
(See \cite[Section 8.4]{Conant--Kassabov--Vogtmann}, for example.)

Let $S^{m}=\Sym^m(H_1(F_2,\k))$ be the $m$-th symmetric power of the standard representation $H_1(F_2,\k)\cong \k^{\oplus 2}$ of $\GL(2,\Z)$, and $D$ be the determinant representation of $\GL(2,\Z)$.
Then any irreducible polynomial representation $W$ of $\GL(2,\Z)$ is isomorphic to $S^m$ or $D\otimes S^m$ for some $m\ge 0$.

\begin{lemma}\label{EichlerSimura}
    Let $W$ be an irreducible polynomial representation of $\GL(2,\Z)$.
    Then we have 
    \begin{gather*}
         H^0(\GL(2,\Z), W)=W^{\GL(2,\Z)}\cong \begin{cases}
             \k & (W\cong \k),\\
             0 & (\text{otherwise}).
         \end{cases}
    \end{gather*}
    If $m$ is odd, then we have
    \begin{gather*}
        H^1(\GL(2,\Z), S^m)\cong H^1(\GL(2,\Z), D\otimes S^m)\cong 0.
    \end{gather*}
    If $m$ is even with $m\ge 4$, then we have 
    \begin{gather*}
    \begin{split}
         \dim_{\k} H^1(\GL(2,\Z), S^{m-2})&= s_m, \\
         \dim_{\k} H^1(\GL(2,\Z), D\otimes S^{m-2})&= s_m +1, 
    \end{split}
    \end{gather*}
    where 
    $$s_m=\begin{cases}
        \lfloor\frac{m}{12}\rfloor-1 & (m\equiv 2 \pmod{12})\\
        \lfloor\frac{m}{12}\rfloor & (\text{otherwise}).
    \end{cases}$$
    Moreover, we have 
    $\dim_{\k} H^1(\GL(2,\Z), \k)= \dim_{\k} H^1(\GL(2,\Z), D)=0$.
\end{lemma}

In what follows, we compute the homology of $\Aut(F_2)$ with coefficients in $A_2(2)$.

\begin{theorem}\label{n=2d=2}
   We have
   \begin{gather*}
        H_i(\Aut(F_2),A_2(2))\cong \begin{cases}
            \k & (i=0),\\
            0 & (i\neq 0).
        \end{cases}
    \end{gather*}
\end{theorem}

\begin{proof}
    By \cite[Theorem 7.9]{Katada1}, we have $A_2(2)^{\#}\cong \k\oplus S^2\oplus S^4$ as $\GL(2,\Z)$-representations.
    Therefore, by Lemma~\ref{EichlerSimura}, we obtain 
    \begin{gather*}
    \begin{split}
          H_*(\Out(F_2),A_2(2))^{\#}
          &\cong H^*(\Out(F_2),A_2(2)^{\#})\\
          &\cong H^*(\GL(2,\Z),\k\oplus S^2\oplus S^4)\\
          &\cong \begin{cases}
              \k & (*=0),\\
              0 & (*\neq 0).
          \end{cases}
    \end{split}
    \end{gather*}
    The Hochschild--Serre spectral sequence associated to the short exact sequence 
    \begin{gather*}
        1\to \Inn(F_2)\to \Aut(F_2)\to \Out(F_2)\to 1
    \end{gather*}
    is 
    \begin{gather*}
        E_2^{p,q}=H^p(\Out(F_2),H^q(\Inn(F_2),A_2(2)^{\#}))\Rightarrow H^{p+q}(\Aut(F_2),A_2(2)^{\#}).
    \end{gather*}
    Here, we have $H^q(\Inn(F_2),A_2(2)^{\#})\cong H^q(F_2,\k)\otimes A_2(2)^{\#}$.
    Since $H^1(F_2,\k)\otimes A_2(2)^{\#}$ is a direct sum of some copies of $S^m$ and $D\otimes S^m$ with odd $m$, we have 
    \begin{gather*}
        E_2^{p,q}\cong \begin{cases}
            \k & (p=q=0),\\
            0& (\text{otherwise}).
        \end{cases}
    \end{gather*}
    Therefore we obtain 
    \begin{gather*}
        H^i(\Aut(F_2),A_2(2)^{\#})\cong \begin{cases}
            \k & (i=0),\\
            0 & (i\neq 0),
        \end{cases}
    \end{gather*}
    which completes the proof.
\end{proof}

\bibliographystyle{plain}
\bibliography{reference}

\end{document}